\pdfoutput=1
\documentclass[11pt]{article}
\usepackage[T1]{fontenc}
\usepackage{lmodern,amsmath,amssymb,amsthm,mathtools,booktabs,array,graphicx,microtype}
\usepackage[a4paper,margin=27mm]{geometry}
\usepackage[hidelinks]{hyperref}
\usepackage{pgfplots}
\usepackage{pdflscape}
\usepgfplotslibrary{groupplots}
\usetikzlibrary{patterns}
\pgfplotsset{compat=1.18}
\allowdisplaybreaks
\newcommand{\R}{\mathbb R}
\newcommand{\C}{\mathbb C}
\newcommand{\eps}{\varepsilon}
\newcommand{\Id}{I}
\newcommand{\dd}{\,\mathrm d}
\DeclareMathOperator{\diag}{diag}
\DeclareMathOperator{\tr}{tr}

\DeclareMathOperator{\Res}{Res}
\newtheorem{theorem}{Theorem}[section]
\newtheorem{proposition}[theorem]{Proposition}
\newtheorem{lemma}[theorem]{Lemma}
\newtheorem{corollary}[theorem]{Corollary}
\theoremstyle{remark}
\newtheorem{remark}[theorem]{Remark}
\numberwithin{equation}{section}
\hypersetup{pdftitle={Floquet asymptotics near Newtonian collision and exterior-power pairings},pdfauthor={Xijun Hu and Li Wu},pdflang=en}
\author{Xijun Hu\thanks{Partially supported by the National Natural Science
Foundation of China (Grant No.~12521001) and the Taishan Scholars Climbing
Program of Shandong Province (Grant No.~TSPD20240802).}
\and Li Wu\thanks{Partially supported by the National Natural Science
Foundation of China (Grant No.~12171281).}}
\date{}
\newif\ifcomplexversion

\let\standardbibliography\thebibliography
\renewcommand{\thebibliography}[1]{\standardbibliography{#1}\small\setlength{\itemsep}{0pt}\setlength{\parskip}{0pt}\linespread{0.89}\selectfont}

\title{Floquet asymptotics near Newtonian collision\\ and exterior-power pairings}
\complexversiontrue
\begin{document}
\maketitle
\begin{abstract}
We determine the exact near-collision ($e\uparrow1$) asymptotics of
four-dimensional Newtonian Floquet multipliers across the
Mart\'inez--Sam\`a--Sim\'o (MSS) domain, the equal-stiffness diagonal
$a=b\ge-1/8$, and both algebraic connection-zero parabolas, and develop an
exterior-power collision pairing in arbitrary finite dimension $d$. A
convergent singular-family connection resolves both parabolas completely
(including critical contacts, transparent points, and their intersection) and
proves that the elliptic Lagrange triangle at $\beta=6$ has complex-conjugate
stability parameters with purely imaginary leading terms of order
$(1-e)^{-\sqrt3}$ and an explicit Gamma amplitude. For
$y''+2Jy'=(1-e\cos t)^{-1}Ry$ in $\R^d$ ($R=R^T$, $J=-J^T$) with period
monodromy $M_e$, the leading degree-$k$ exterior trace of a separated upper
group of growing indicial directions is governed by an explicit Green pairing
$E_k(R)$; in full degree $k=d$ with all eigenvalues of $R$ above $-1/8$ and
$\det R\ne0$, the leading coefficient vanishes if and only if the singular
collision Friedrichs operator has a zero eigenvalue. For the canonical planar
gyroscope $J$, whenever $\lambda_{\max}(R)>-1/8$, the spectral radius of $M_e$
diverges as $e\uparrow1$ outside an explicit relatively closed null set in
stiffness space. For collision-free planar Newtonian central configurations of
$N\ge3$ positive masses, at least $N-2$ essential stiffness eigenvalues exceed
$1$, yielding a one-point real-analytic generic instability criterion with no
lower bound on unselected eigenvalues, explicit algebraic criteria for complete
hyperbolicity, and generic near-collision complete hyperbolicity on the
nondegenerate strictly convex four-body component containing the equal-mass
square. All proofs are purely analytic.
\end{abstract}

\section*{Introduction}
We study the near-collision ($e\uparrow1$) behavior of the period monodromy
$M_e$ for the four-dimensional Newtonian linear system
\[
 Y''+2JY'=\frac{\Lambda}{1-e\cos t}Y,\qquad
 J=\begin{pmatrix}0&1\\-1&0\end{pmatrix},\qquad
 \Lambda=\diag(a,b),\qquad 0\le e<1.
\]
The physical reduction of planar $N$-body elliptic relative equilibria
\cite{MeyerSchmidt,HuOu2016} motivates its general higher-dimensional
counterpart $y''+2Jy'=(1-e\cos t)^{-1}Ry$, which we study for arbitrary real
matrices $R=R^T$ and $J=-J^T$ on $\R^d$. As $e\uparrow1$, the denominator
develops a collision singularity at $t=0\bmod2\pi$; setting $\eps=1-e$ and
$h=\sqrt\eps$ couples an inner layer $t\asymp h$ to the limiting collision
equation at $e=1$. In four state dimensions ($d=2$), the symplectic monodromy
eigenvalues occur in reciprocal pairs whose sums $t_j=\rho_j+\rho_j^{-1}$
($j=1,2$) are the stability parameters $\mathrm{tr}_j$ of Mart\'inez, Sam\`a,
and Sim\'o (MSS) \cite{MSSdiagram,MSS2006}, namely the roots of $x^2-Sx+P=0$
with $S=\tr M_e$ and $P=\tr(\wedge^2 M_e)-2$.

The central analytic obstruction in near-collision Floquet theory is that when
a leading connection coefficient vanishes, substituting zero into a generic
asymptotic formula leaves a remainder that may dominate the first surviving
term. This paper builds a self-contained analytic theory in three parts: an
exact four-dimensional classification resolving every cancellation curve and
special point in the Newtonian MSS diagram, an arbitrary-dimension
exterior-power pairing linking leading monodromy growth directly to the
singular collision Friedrichs operator, and generic as well as explicitly
checkable near-collision instability criteria for arbitrary planar $N$-body
central configurations.

\begin{figure}[htbp]
\centering
\includegraphics[width=\linewidth]{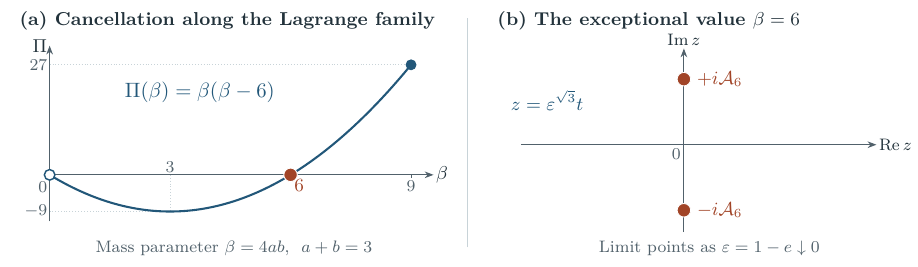}
\caption{For each fixed $0<\beta<6$, both reciprocal-pair sums
$t_j=\rho_j+\rho_j^{-1}$ tend to $-\infty$. For $6<\beta\le9$, both tend
to $+\infty$. At $\beta=6$ the first exterior pairing vanishes and the second
survives. The two sums have conjugate leading terms with
$\varepsilon^{\sqrt3}t_\pm\to\pm i\mathcal A_6$, where $\mathcal A_6=\sqrt{K(\sqrt3)}>0$.}
\label{fig:intro-lagrange-cancellation}
\end{figure}

\paragraph{The elliptic Lagrange family at $\beta=6$ and the four-dimensional asymptotic classification.}
In four dimensions, the elliptic Lagrange triangle has $a+b=3$ and mass
parameter $\beta=4ab\in(0,9]$, with the classical circular Gascheau--Routh
stability boundary at $\beta=1$ \cite{Gascheau1843,Routh1875} (since the
circular generator satisfies $s^4+s^2+\beta/4=0$). Danby \cite{Danby1964} and
Bennett \cite{Bennett1965} studied the elliptic restricted three-body problem,
Roberts \cite{Rob2002} analyzed the elliptic Lagrange triangle for three
massive bodies, Hu and Sun \cite{HS2010} introduced Maslov-type index methods
\cite{Long2002} to this system, and Hu, Long, and Sun proved qualitative
near-collision hyperbolicity at each fixed $\beta>0$
\cite[Theorem~1.7]{HLS2014}. Meanwhile, MSS \cite[\S7, Figure~6]{MSS2006} numerically observed a
complex-saddle region in the Newtonian diagram with critical value appearing at
$\beta=6$ and numerical evidence that their leading connection coefficient
$d_g$ vanishes there; Wang and Zhou \cite[Theorem~3.2 and Corollary~3.4]{WZ}
derived a discriminant factorization along the explicit Riccati arcs
$b_\pm(e)$ and gave a conditional local classification of the
hyperbolic--hyperbolic to complex-saddle transition; and \cite{HWcurves}
resolved the complete finite-eccentricity spectral and Jordan classification on
$(0,9)\times(0,1)$, where the explicit arcs satisfy
$b_\pm(e)=6\pm4\sqrt{3\eps}+O(\eps)$ as $\eps=1-e\downarrow0$, already fixing
the complex-saddle spectral type at fixed $\beta=6$ near collision. Here we
prove that at every fixed $\beta\ne6$ both stability parameters are eventually
real and diverge as $e\uparrow1$, whereas at the exceptional parameter
$\beta=6$ the leading trace pairing vanishes identically and is replaced by the
exact divergence rate and explicit Gamma amplitude
\[
 \eps^{\sqrt3}t_\pm\longrightarrow\pm i\mathcal A_6,
 \qquad \mathcal A_6=\sqrt{K(\sqrt3)}>0,
\]
given by \eqref{eq:Kd}; Figure~\ref{fig:intro-lagrange-cancellation}
illustrates the transition.

More generally, without any nonvanishing hypothesis on connection coefficients,
we determine the exact leading asymptotic laws for $\{t_1,t_2\}$ at every fixed
stiffness $(a,b)$ in the Newtonian MSS domain $\mathcal D_{\rm MSS}$ of
\eqref{eq:mss-domain}, on the equal-stiffness diagonal $a=b\ge-1/8$, and along
both algebraic connection-zero parabolas $\mathcal P_1,\mathcal P_3$ including
their critical contacts, transparent points, and mutual intersection
(Theorems~\ref{thm:generic}--\ref{thm:pi-three} and
Proposition~\ref{prop:diagonal}). Whereas local indicial exponents dictate
which powers and logarithms can occur, global connection coefficients and
symplectic pairings decide which terms survive: at the critical point of
$\mathcal P_1$ an exterior pairing eliminates the leading Jordan logarithm; at
the intersection of $\mathcal P_1$ and $\mathcal P_3$ the slower stability
parameter behaves like $-L^2/\pi^2$ with $L=\log(1/\eps)$ (while the faster
diverges as $\eps^{-1}$); and at the weak-component Hardy contact $C_3$ both
leading terms remain pure powers.

\paragraph{Exterior powers and the Friedrichs realization of the collision operator.}
In arbitrary finite dimension $d$, let $M_e$ denote the period monodromy
(symplectic in canonical coordinates), let $r_1\ge\cdots\ge r_d$ be the
eigenvalues of $R$, and set $\kappa_i=\sqrt{1/4+2r_i}$ and
$S_k=\sum_{i=1}^k\kappa_i$. For any separated upper group of $k$ growing
indicial directions ($r_k>-1/8$, and $r_k>r_{k+1}$ if $k<d$),
Theorem~\ref{ext:main} proves the exterior trace limit
\[
 (1-e)^{S_k}\operatorname{tr}\!\bigl(\textstyle\bigwedge^k M_e\bigr)
 \longrightarrow C_k = E_k(R)\prod_{i=1}^k(-2n_id_i),
\]
where $E_k(R)$ is an explicit Green pairing of collision solutions and each
inner Gamma product $n_id_i$ vanishes exactly at $r_i=0$. Whenever $C_k\ne0$,
at least $k$ reciprocal multiplier pairs escape (with
$|\mu_k(e)|\ge c_0(1-e)^{-\kappa_k}$ and
$\prod_{i=1}^k|\mu_i(e)|\sim|C_k|(1-e)^{-S_k}$), with no lower bound imposed on
the remaining eigenvalues $r_{k+1},\dots,r_d$ (even when lower eigenvalues fall
at or below $-1/8$, where complete hyperbolicity can fail). In full degree
$k=d$ with $r_d>-1/8$ and $\det R\ne0$, Corollary~\ref{ext:friedrichs}
identifies the vanishing of $C_d$ with a zero eigenvalue of the singular
collision Friedrichs realization (compare the collision-nondegeneracy condition
along the limiting orbit in Hu and Ou \cite{HuOu2016}):
\[
 C_d = 0 \quad\Longleftrightarrow\quad
 \text{the singular collision Friedrichs operator has a zero eigenvalue.}
\]
In particular, triviality of the Friedrichs kernel yields complete
hyperbolicity near collision with explicit lower escape rate
$(1-e)^{-\kappa_d}$ and full product rate $(1-e)^{-S_d}$, uniformly on compact
families.

\paragraph{Generic near-collision instability and planar $N$-body central configurations.}
Near-collision spectral instability is generic already in ambient stiffness
space. Fixing the canonical planar gyroscope $J$ ($J^2=-I_d$, $d=2m\ge2$),
Proposition~\ref{ext:generic} proves that on
$\mathcal M_+=\{R\in\operatorname{Sym}(\R^d):\lambda_{\max}(R)>-1/8\}$,
outside the explicit relatively closed Lebesgue-null set
\[
 Z=\mathcal M_+\setminus\{R\in\mathcal M_+:\ r_1>r_2,\ r_1\ne0,\ E_1(R)\ne0\},
\]
the spectral radius of $M_e$ diverges at least as $(1-e)^{-\kappa_1}$ as
$e\uparrow1$, so spectral instability holds near collision.

For any collision-free planar Newtonian central configuration of $N\ge3$
positive masses, reducing translations and homographic Kepler variations leaves
the essential shape space of dimension $d=2N-4$ with canonical planar rotation
$J$ ($J^2=-I_d$) and essential stiffness $R_{\mathrm{ess}}$. A rotational
Hessian argument of the type used by Pacella \cite{Pac87} and Moeckel
\cite{Moe90} yields, in our normalization, at least $N-2$ eigenvalues of
$R_{\mathrm{ess}}$ strictly above $1$ (in particular
$\lambda_{\max}(R_{\mathrm{ess}})>1>-1/8$). Corollaries~\ref{ext:nbody} and
\ref{ext:square-convex} extract three consequences from this lower bound.
First, because $E_k$ is real-analytic across internal eigenvalue crossings
(Proposition~\ref{ext:generic}(1)), on any connected real-analytic family of
planar central configurations admitting a fixed index $k$ with $r_k>0$
throughout and $r_k>r_{k+1}$ if $k<d$, verifying $E_k(R_{\mathrm{ess}})\ne0$ at
a single member implies escape of at least $k$ multiplier pairs (and complete
hyperbolicity when $k=d$) outside a proper closed real-analytic subset of
measure zero, with no lower bound on the unselected spectrum. Second, without ODE computation, complete hyperbolicity holds for every
$0\le e<1$ whenever $R_{\mathrm{ess}}\succeq I$ (extending the
strong-minimum criterion $R_{\mathrm{ess}}\succ I$ of
\cite[Theorem~1.4]{HuOu2016} to the equality boundary via the rotational
Hessian identity and supplying quantitative near-collision escape rates and
product asymptotics), and holds near collision whenever $R_{\mathrm{ess}}$
dominates a $J$-adapted $2\times2$ block lower bound
$\bigoplus_{j=1}^{N-2}\diag(a_j,b_j)$ with $a_j,b_j>0$ and
$\sqrt{1/4+2a_j}+\sqrt{1/4+2b_j}>3$ (in particular $a_j+b_j\ge3$). Third,
while Hu and Ou \cite{HuOu2013} proved hyperbolicity of the equal-mass square
for every $0\le e<1$, the square satisfies this block criterion directly,
yielding quantitative near-collision escape rates and product asymptotics for
all four multiplier pairs and propagating complete hyperbolicity generically
across the nondegenerate strictly convex four-body component containing the
square. Applications of
Theorem~\ref{ext:main} and Corollary~\ref{ext:friedrichs} to planar strictly
concave four-body families and to elliptic Maxwell rings are developed in
\cite{HWconcave} and \cite{HWmaxwell}.

\paragraph{Method of proof.}
In four dimensions, passing to complex corner coordinates $s=t$ and $x=h/t$
(so physical orbits lie on $sx=h$), balancing the outer scaling $t^{1/2}$, and
constructing a convergent resonant normal form \cite{IY2008} retaining all
resonant and zero-rate Jordan blocks (compare \cite{Wasow1965} for asymptotic
ODE theory) brings the scaled half-period transport to the exact integrable form
\[
 F(h)=A(h)e^{B(h)\ell}h^{-D_s}C(h),\qquad
 \ell=\log(\delta^2/h),\qquad B(h)=N+O(h^2),
\]
with holomorphic factors $A,C$, diagonal indicial matrix $D_s$, and nilpotent
$N$ (Theorem~\ref{thm:singular-family}). Because truncation errors are bounded
before singular powers are restored, on the first zero curve
$a=d(d+1)/2$, $b=d(d-1)/2$ ($d>0$), where the leading trace pairing at rate
$k_s=d+1/2$ vanishes, retaining the full inner matrix $C(h)$ in
Proposition~\ref{prop:extraction-interface} produces an error $o(h^{-2d})$
strictly smaller than the surviving order-$h^{-2d}$ terms; combined with the
second exterior pairing, this determines both stability parameters (with
separate laws at $d\in\{1,3/2\}$ in Theorem~\ref{thm:pi-one}). In arbitrary
dimension $d$, lifting the balanced collision system to $\bigwedge^k\R^{2d}$
turns the top $k$-dimensional growing subspace into an algebraically simple
rank-one top eigendirection of the indicial generator: its convergent
Frobenius solution and exterior matching survive internal eigenvalue crossings
and integer resonances, giving both Theorem~\ref{ext:main} and the
real-analyticity of $E_k$ in Proposition~\ref{ext:generic}.

\paragraph{Organization.}
Sections~\ref{sec:results}--\ref{sec:outer} state the four-dimensional
classification, establish the reflection identities and scalar inner
connections, and derive the explicit outer reconstruction together with its
zero curves $\mathcal P_1$ and $\mathcal P_3$. Section~\ref{sec:complex-corner}
constructs the convergent singular-family connection and proves the remainder
estimates for extraction after a pairing vanishes; these yield the generic
asymptotics in Section~\ref{sec:complex-generic} and the first-curve replacement
laws in Section~\ref{sec:complex-pi-one}; the exact scalar factorizations for
$\mathcal P_3$ and the remaining exceptional points are proved in
Section~\ref{sec:exceptional}. Section~\ref{sec:geometry} summarizes the
parameter-plane geometry, the three-body Lagrange and Euler families, and the
comparison with collision operators (Table~\ref{tab:classification-summary}). Finally, Section~\ref{ext:section}
proves the arbitrary-dimension exterior-power theorem, the Friedrichs
equivalence, the ambient generic-instability proposition, and the planar
$N$-body criteria and square-component corollary.

\section{The equation and the main results}\label{sec:results}
Consider the real four-dimensional first-order system associated with
\begin{equation}\label{eq:main}
 Y''+2JY'=\frac{\Lambda}{q_e(t)}Y,\qquad
 J=\begin{pmatrix}0&1\\-1&0\end{pmatrix},\quad
 \Lambda=\diag(a,b),\quad q_e(t)=1-e\cos t,\quad 0\leq e<1.
\end{equation}
Its physical period is \(2\pi\), and we set \(\eps=1-e\), \(h=\sqrt{\eps}\),
and \(L=\log(1/\eps)\). All Floquet asymptotic statements below concern fixed
\(a,b\) as \(h\downarrow0\) and impose no ordering on $a,b$: a constant
oriented rotation exchanges them while preserving $J$, leaving the unordered
pair $\{t_1,t_2\}$ unchanged, and equal stiffness is included in the generic
formula whenever its hypotheses hold. No choice of self-adjoint domain at
\(e=1\) enters these Floquet statements, since their quantities are the
monodromy invariants of the regular equation for \(e<1\).

Let \(M_e\) be the period monodromy, whose multipliers occur in reciprocal
pairs, and define the two stability parameters \(t_1,t_2\) (with algebraic
multiplicity) by
\begin{equation}\label{eq:pair-polynomial}
 \det(zI-M_e)=(z^2-t_1z+1)(z^2-t_2z+1).
\end{equation}
Throughout the article, $t_j$ denotes the stability parameter written
$\mathrm{tr}_j$ in MSS, namely $t_j=\mathrm{tr}_j=\rho_j+\rho_j^{-1}$ for
one reciprocal pair of Floquet multipliers. Thus $\mathrm{tr}_1,\mathrm{tr}_2$
are two numbers whereas $S=\operatorname{tr}M_e=t_1+t_2$ is the trace of the
full $4\times4$ period matrix, and a scalar monodromy trace $T$ refers to a
specified $2\times2$ scalar period matrix. When the two components are labeled
strong and weak, $t_s,t_w$ merely relabel $t_1,t_2$ (specifically,
$\mathrm{tr}_1=t_s$ and $\mathrm{tr}_2=t_w$ in the mixed sector, where the
adjectives distinguish growth rates as $e\uparrow1$ rather than degrees of
instability). Equivalently, $t_1,t_2$ are the roots of
\begin{equation}\label{eq:invariant-quadratic}
 x^2-Sx+P=0,\qquad S=\tr M_e,\quad P=\tr(\wedge^2M_e)-2,
\end{equation}
a definition that remains valid at repeated multipliers without prescribing a
Jordan form.
\ifcomplexversion
In particular, $S=t_1+t_2$ and $P=t_1t_2$, because subtracting two in
\eqref{eq:invariant-quadratic} removes the two products $\rho_j\rho_j^{-1}=1$
within reciprocal pairs while the remaining four products sum to $t_1t_2$.
\fi

\subsection{A convergent connection for the singular family}
\label{subsec:family-theorem}
Our first theorem establishes the connection before requiring any leading
coefficient to be nonzero, and is therefore stated for every fixed real
$(a,b)$, even though the explicit stability classification below carries its
own parameter restrictions.

Let $D_s$ be the diagonal semisimple part in a Jordan decomposition of
\[
 A_0=\begin{pmatrix}-\Id/2&\Id\\2\Lambda&\Id/2\end{pmatrix},
\]
whose diagonal entries are the four rates $\pm\sqrt{1/4+2a}$ and
$\pm\sqrt{1/4+2b}$ counted with multiplicity; at a zero rate the nilpotent
Jordan part is retained separately, and complex powers below use the branch of
$\log h$ that is real for $h>0$. Define $F(h)$ as the half-period transport
\[
 F(h):
 \begin{pmatrix}h^{-1/2}Y(0)\\h^{1/2}Y'(0)\end{pmatrix}
 \longmapsto
 \begin{pmatrix}Y(\pi)\\Y'(\pi)\end{pmatrix},
\]
noting that $F(h)$ uses explicitly scaled initial coordinates and is not the
full-period monodromy $M_e$.

\begin{theorem}[Convergent singular-family connection]
\label{thm:singular-family}
For every fixed $(a,b)\in\R^2$, there exist a sufficiently small cutoff
$\delta>0$ and $4\times4$ matrices $A(h),B(h),C(h)$ holomorphic near $h=0$,
with $A(h)$ and $C(h)$ invertible there, such that for all sufficiently small
positive $h<\delta^2$,
\begin{equation}\label{eq:main-family-connection}
 F(h)=A(h)\exp\!\bigl(B(h)\ell\bigr)h^{-D_s}C(h),
 \qquad \ell=\log(\delta^2/h).
\end{equation}
This is an exact ordered product. Moreover, there exist constant matrices
$A_*,C_0,N$, with $N$ nilpotent, such that
\begin{equation}\label{eq:main-family-orders}
 A(h)=A_*+O(h^2),\qquad
 B(h)=N+O(h^2),\qquad C(h)=C_0+O(h),
\end{equation}
and, writing $L_h=1+|\log h|$, $Z(h)=A(h)\exp(B(h)\ell)$, and
$Z_0(h)=A_*\exp(N\ell)$, one has for some finite integer $m$,
\begin{equation}\label{eq:main-family-error}
 Z(h)-Z_0(h)=O(h^2L_h^m),\qquad
 \wedge^2Z(h)-\wedge^2Z_0(h)=O(h^2L_h^m).
\end{equation}
Integer resonances and zero-rate Jordan blocks are permitted; the cutoff,
analytic neighborhoods, constants, and integer $m$ may depend on $(a,b)$, and
no joint uniformity across distinct stiffness pairs is asserted.
\end{theorem}

Section~\ref{sec:complex-corner} proves the convergent normalization, the
regular-chart joins, and the error estimates. Here convergence refers to the
analytic factors, while $F(h)$ retains its singular powers and logarithms and
$B(h)$ need not be nilpotent for $h\ne0$; because the estimates precede
multiplication by $h^{-D_s}C(h)$, they are not unweighted errors for $F(h)$.
Proposition~\ref{prop:extraction-interface} restores those factors in order
and states the thresholds required after a pairing vanishes.

\subsection{Newtonian specialization and comparison with the theorem of Mart\'inez, Sam\`a, and Sim\'o}
\label{subsec:mss-dictionary}
The Newtonian specialization of the four-dimensional system in
\cite[Theorem~1]{MSS2006} is \eqref{eq:main} under
\begin{align*}
 \alpha&=1,& U(z)&=z(-1+z/2),&g(t)&=q_e(t),\\
 (\lambda_1,\lambda_2)&=(a,b),&
 \delta_{\rm MSS}&=(1-e^2)/2=\eps(1-\eps/2),&
 \widehat\lambda&=-1/8,
\end{align*}
where their stability parameters coincide with our $t_j$ up to labeling and
their indicial parameters satisfy $\beta_j=\sqrt{1+8\lambda_j}=2k_j$. Their
Newtonian parameter range is
\begin{equation}\label{eq:mss-domain}
 \mathcal D_{\rm MSS}
 =\{a>b>-1/8,\ ab\ne0\}
  \cup\{a>-1/8>b,\ a\ne0\},
\end{equation}
on which, assuming nonvanishing of two connection coefficients $d_g,e_g$, MSS
obtain power growth in the real-rate sector and a growing strong parameter
paired with a bounded, logarithmically oscillating weak parameter in the mixed
sector.

Theorem~\ref{thm:generic} evaluates the leading constants explicitly, as well
as the offset, amplitude, and phase in the mixed sector with absolute $o(1)$
error for the bounded parameter; the small-parameter conversion preserves
these formulas because $\delta_{\rm MSS}^{-k}=\eps^{-k}(1+o(1))$ and
$\log(1/\delta_{\rm MSS})=L+o(1)$ at fixed $k$. In particular,
\[
 \log|t_j|=k_j\log(1/\delta_{\rm MSS})+\log|C_j|+o(1)
\]
recovers the real-sector growth rates, while the mixed-sector oscillation
frequency agrees with the connection formula \cite[\S4, equation~(33)]{MSS2006}
(where the rescaling factor $\Sigma^{2\beta_2}$ with
$\log\Sigma=-\tfrac14\log\delta_{\rm MSS}+O(1)$ and $\beta_2=2i\sigma$ gives
frequency $\sigma$).

For every fixed pair in $\mathcal D_{\rm MSS}$, our connection formulas give
either the generic law of Theorem~\ref{thm:generic} (when $\Pi\ne0$) or its
replacement on $\mathcal P_1$ or $\mathcal P_3$
(Theorems~\ref{thm:pi-one}--\ref{thm:pi-three}), covering the Newtonian range
without assuming nonvanishing of connection coefficients (without identifying
MSS's finite-section coefficients with our canonical zero curves or extending
to their other homogeneous potentials). At the level of proofs,
the difference occurs at extraction: whereas MSS use $d_g\ne0$ when comparing
transfer norms with the dominant contribution
\cite[\S4, after Lemma~4 and Remark~3]{MSS2006}, here the ordered connection
is exact and its invariant errors are absolute, allowing a vanishing Gram
entry to be removed as an identity before testing the error at the next
surviving scale (Proposition~\ref{prop:extraction-interface}).

Mart\'inez and Sam\`a later studied scalar singular-limit Hill equations and
interpreted nondegeneracy via heteroclinic connections \cite{MS2008}; their
scalar theorem assumes nondegeneracy and excludes stiffnesses $0$ and $-1/8$,
while the four-dimensional MSS theorem assumes strict ordering, whereas
Proposition~\ref{prop:diagonal} covers equal stiffness. Throughout, we use
classical Gauss and Gamma identities \cite{DLMF}.

\subsection{Explicit coefficients and the asymptotic classification}

Write \(\Delta=a-b\) and set
\begin{align}
 \Pi(a,b)&=\bigl[\Delta^2-a-b\bigr]
              \bigl[\Delta^2-9(a+b)+18\bigr],\label{eq:Pi}\\
 c_a(p)&=(\Delta+p)(\Delta+3p+3),\nonumber\\
 c_b(r)&=(-\Delta+r)(-\Delta+3r+3),\nonumber
\end{align}
along with the coefficient functions
\begin{equation}\label{eq:G}
 G(k)=32^k k^2
       \left[\frac{\Gamma(k)}{\Gamma(k+\tfrac12)}\right]^4
       \frac{k-\tfrac12}{k+\tfrac12},\qquad
 R(z)=\frac{(z-3)(z-1)}{(z+1)(z+3)},
\end{equation}
where complex values use real logarithms for positive constant bases.

\begin{theorem}[Explicit nondegenerate asymptotics]\label{thm:generic}
Suppose first that $a,b>-1/8$, $ab\ne0$, and $\Pi(a,b)\ne0$. For
$j\in\{a,b\}$, put $k_j=\sqrt{1/4+2j}$ and $p_j=1/2+k_j$; then the stability
parameters can be labeled so that
\begin{equation}\label{eq:generic-coeff}
 t_j=C_j\eps^{-k_j}(1+o(1)),\qquad
 C_j=G(k_j)\frac{c_j(1-p_j)}{c_j(p_j)},\qquad j\in\{a,b\},
\end{equation}
with both coefficients nonzero (when $a=b$, the two labels refer to the two
copies of the same stability parameter counted with multiplicity).

In the mixed sector, put $\lambda_s=\max\{a,b\}$ and $\lambda_w=\min\{a,b\}$,
assume $\lambda_w<-1/8<\lambda_s$ with $\lambda_s\ne0$, and define
\[
 k_s=\sqrt{1/4+2\lambda_s},\qquad
 \sigma=\sqrt{-1/4-2\lambda_w},\qquad p=1/2+k_s,\quad r=1/2+i\sigma,
\]
together with $c_s(z)=(\lambda_s-\lambda_w+z)(\lambda_s-\lambda_w+3z+3)$ and
$c_w(z)=(\lambda_w-\lambda_s+z)(\lambda_w-\lambda_s+3z+3)$. Then
\[
 t_s=G(k_s)\frac{c_s(1-p)}{c_s(p)}\eps^{-k_s}(1+o(1)),
\]
and the other stability parameter satisfies
\begin{equation}\label{eq:mixed}
 t_w=-2\operatorname{csch}^2(\pi\sigma)
      +2\operatorname{coth}^2(\pi\sigma)
        \cos(\sigma L+\arg A)+o(1),\qquad
 A=G(i\sigma)\frac{c_w(1-r)}{c_w(r)}.
\end{equation}
The error in \eqref{eq:mixed} is absolute, including at zeros of the leading
oscillation. All assertions hold for fixed parameters, allowing integer
differences of real indicial exponents.
\end{theorem}

For convenience, the proof may order distinct stiffnesses by calling the
larger one $a$ and writing $k_s=k_a$, $k_w=k_b$, $p=p_a$, $r=p_b$ (together
with $t_s=t_a$, $t_w=t_b$, $C_s=C_a$, $C_w=C_b$), which is merely a proof
convention and not a restriction on the theorem. Equal stiffness follows from
the exact scalar reduction in Proposition~\ref{prop:diagonal}, where at $a=b$
one has
\[
 G(k)\frac{c_a(1-p)}{c_a(p)}
 =G(k)\frac{(k-1/2)(k-3/2)}{(k+1/2)(k+3/2)}=C(k),
 \qquad p=1/2+k,
\]
so the same coefficient formula holds pointwise on the diagonal.

Without requiring unequal stiffnesses, the outer reconstruction identities
yield the two algebraic zero curves (indexed by the rate-difference/sum integer
$n\in\{1,3\}$ in \eqref{eq:zero-rate-factorization} below)
\[
 \mathcal P_1:\ (a-b)^2=a+b,\qquad
 \mathcal P_3:\ (a-b)^2=9(a+b)-18,
\]
which are derived directly from the equation in Proposition~\ref{prop:outer};
here \emph{outer degeneracy} refers to zeros of the explicitly normalized
connection pairings defined below.

\paragraph{Tangency of the zero curves to the critical lines.}
The geometry of $\mathcal P_1$ and $\mathcal P_3$ becomes transparent in
indicial-rate coordinates. For $n=1,3$, set
$\Pi_n=\Delta^2-n^2(a+b)+n^2(n^2-1)/4$, so that $\Pi=\Pi_1\Pi_3$. Using
$k_a^2=1/4+2a$ and $k_b^2=1/4+2b$, direct expansion gives the
branch-independent identity
\begin{equation}\label{eq:zero-rate-factorization}
 4\Pi_n=\bigl[(k_a-k_b)^2-n^2\bigr]
              \bigl[(k_a+k_b)^2-n^2\bigr],
\end{equation}
lifting the zero curves to the lines $k_a\pm k_b=\pm n$ in signed rate
coordinates, while completing the square on $\Pi_n=0$ yields
\begin{equation}\label{eq:zero-critical-squares}
 a+\frac18=\frac{(\Delta+n^2/2)^2}{2n^2},\qquad
 b+\frac18=\frac{(\Delta-n^2/2)^2}{2n^2}.
\end{equation}
Because both right-hand sides are nonnegative for real stiffnesses, each
parabola touches, without crossing, each critical line: its contact with
$b=-1/8$ is $((4n^2-1)/8,-1/8)$, with the reflected contact on $a=-1/8$,
where a signed weak rate passes through zero while $b=k_b^2/2-1/8$ turns
back. Consequently, the entire algebraic curve remains on the real-indicial
side despite containing a critical point. Note that local integer resonance
alone does not produce a connection zero (the global pairings of
Proposition~\ref{prop:outer} select $n=1,3$), and the replacement laws at the
contacts still require the direct proofs below rather than following from
the algebraic locus alone.

\begin{theorem}[Asymptotics along the first outer zero curve]\label{thm:pi-one}
Up to coordinate exchange, parametrize \(\mathcal P_1\) by
\[
 a=\frac{d(d+1)}2,\qquad b=\frac{d(d-1)}2,\qquad d\geq0.
\]
For every fixed \(d>0\) with \(d\notin\{1,\tfrac32\}\), including
\(d=\tfrac12\),
\begin{align}
 S&=o(h^{-2d}),&
 P&=K(d)h^{-4d}(1+o(1)),\label{eq:pi-one-invariants}\\
 K(d)&=\frac{2^{10d}}{d^4}
 \left[\frac{\Gamma(d+\tfrac12)}{\Gamma(d)}\right]^8
 \frac{d-1}{d+1}\left(\frac{2d-3}{2d+3}\right)^2,\label{eq:Kd}
\end{align}
so that \(t_\pm=\pm\sqrt{-K(d)}\,\eps^{-d}(1+o(1))\). For \(0<d<1\), the
stability parameters are real of opposite signs for all sufficiently small
\(\eps\), whereas for \(d>1\) with \(d\ne\tfrac32\), they form complex
conjugates with opposite purely imaginary leading terms. At the weak critical
point \(d=\tfrac12\),
\[
 K(\tfrac12)=-\frac{128}{3\pi^4},\qquad
 t_\pm=\pm\frac{8\sqrt6}{3\pi^2}\eps^{-1/2}(1+o(1)).
\]
The remaining fixed points satisfy:
\begin{center}
\begin{tabular}{cl}
\toprule
\(d\)&Stability parameters\\
\midrule
\(0\)&\(t_1=t_2=2\), and \(M_e=I\)\\
\(1\)&one parameter is identically \(2\);
 the other is \(-\dfrac{12\pi^2}{25\sqrt2}\eps^{-1/2}(1+o(1))\)\\[3pt]
\(\tfrac32\)&
\(-\dfrac{512}{45\pi^2}\eps^{-1}(1+o(1))\) and
\(-\dfrac{L^2}{\pi^2}(1+o(1))\)\\
\bottomrule
\end{tabular}
\end{center}
\end{theorem}

Here \(S=o(h^{-2d})\) does not entail \(S=0\), and the critical case
\(d=1/2\) is established directly from its Jordan block.

\begin{theorem}[Exact scalar factorization along the second outer zero curve]\label{thm:pi-three}
Up to coordinate exchange, parametrize \(\mathcal P_3\) by \(v\geq0\) via
\[
 a=\frac{(v+1)(v+2)}2,\qquad
 b=\frac{(v-1)(v-2)}2,\qquad
 \mu_\pm=\frac{v(v\pm1)}2.
\]
For every \(e<1\), the characteristic polynomial of \(M_e\) equals the product
of the characteristic polynomials of the two scalar equations
\begin{equation}\label{eq:scalar-main}
 w''=\left(\frac{\mu_\pm}{q_e(t)}-1\right)w,
\end{equation}
including at \(v=0,2\), where the intertwining map in the proof loses rank.
Setting \(k_+=v+\tfrac12\) and \(k_-=\lvert v-\tfrac12\rvert\), the
corresponding stability parameter is
\[
 T=C(k)\eps^{-k}(1+o(1)),\qquad
 C(k)=32^k k^2
 \left[\frac{\Gamma(k)}{\Gamma(k+\tfrac12)}\right]^4
 \frac{(k-\tfrac12)^2(k-\tfrac32)}
      {(k+\tfrac12)^2(k+\tfrac32)}
\]
whenever \(k>0\) and \(k\notin\{\tfrac12,\tfrac32\}\), whereas for \(k=0\)
it is \(-L^2/\pi^2(1+o(1))\) and for \(k\in\{\tfrac12,\tfrac32\}\) it is
identically \(2\) for every \(e<1\).
\end{theorem}

At the intersection \((a,b)=(15/8,3/8)\) (\(d=3/2\), \(v=1/2\)), the two
theorems agree; together with coordinate exchange, they classify every real
point on \(\mathcal P_1\cup\mathcal P_3\).

\begin{proposition}[Equal stiffness and coordinate exchange]\label{prop:diagonal}
For every $0\le e<1$, the systems at $(a,b)$ and $(b,a)$ share the same
monodromy characteristic polynomial, so every result above remains valid in
the exchanged half-plane and the labels of the two stability parameters are
immaterial.

On the diagonal $a=b$, let $T_a(e)$ be the monodromy trace of
\[
 w''=\left(\frac{a}{q_e(t)}-1\right)w.
\]
Then, for every $0\le e<1$,
\[
 \det(zI-M_e)=(z^2-T_a(e)z+1)^2,\qquad t_1=t_2=T_a(e).
\]
For each fixed $a=b>-1/8$, setting $k=\sqrt{1/4+2a}$, one has for
$a\notin\{0,1\}$ that
\[
 t_1=t_2=C(k)\eps^{-k}(1+o(1)),
\]
where $C(k)$ is the scalar coefficient of Theorem~\ref{thm:pi-three}, which
is negative for $-1/8<a<1$ ($a\ne0$) and positive for $a>1$. At $a=b=-1/8$,
\[
 t_1=t_2=-\frac{L^2}{\pi^2}(1+o(1)),
\]
while at $a=b=0$ and $a=b=1$ both parameters equal $2$ for every $e<1$. The
exact scalar reduction itself holds for all $a=b\in\R$.
\end{proposition}

\begin{proof}
The constant rotation $\widetilde Y=JY$ preserves $J$ and exchanges the
diagonal entries of $\Lambda$, conjugating the period monodromies. When
$a=b$, setting $Y=e^{-Jt}Z$ gives $Z''=(a/q_e-1)Z$ in both components via
an invertible $2\pi$-periodic first-order state change, so the characteristic
polynomial is the square of the scalar one. Formula~\eqref{eq:scalar-C-exceptional}
and Lemma~\ref{lem:scalar-critical-exceptional} below establish the stated
power and critical laws, while the only positive-$k$ zeros of $C(k)$ are
$k=1/2,3/2$ (namely $a=0,1$), where the scalar equation has an explicit
periodic solution as shown below; the sign assertions follow from the factor
$k-3/2$ in $C(k)$.
\end{proof}

\subsection{Proof outline}\label{subsec:proof-routes}
Sections~\ref{sec:core}--\ref{sec:outer} derive the reflection identity,
inner coefficients, and explicit outer pairings, while
Section~\ref{sec:complex-corner} constructs the convergent family connection
and Proposition~\ref{prop:extraction-interface} establishes the invariant
error thresholds. These results yield the generic asymptotics in
Section~\ref{sec:complex-generic} and, after component selection and Gram
cancellation, the first-curve laws in Section~\ref{sec:complex-pi-one},
whereas Section~\ref{sec:exceptional} supplies the exact scalar factors for
the second curve and the remaining exceptional points. All equation-specific
arguments are self-contained, requiring no external matching theorem for this
family.

\section{Exact reflection identities and scalar connections}\label{sec:core}
Set \(\Sigma=\diag(1,-1)\). On physical states \(W=(Y,Y')\), direct
differentiation using \eqref{eq:main} and \(\Lambda^T=\Lambda\) shows that the
nondegenerate skew form
\[
 \Omega((u,v),(y,z))=u^Tz-v^Ty+2u^TJy
\]
is conserved, so the monodromy is symplectic with respect to \(\Omega\). All
pairings over \(\C\) below are bilinear without complex conjugation.
\ifcomplexversion
Here ``symplectic'' simply means that the period map preserves \(\Omega\).
Letting \(\mathcal R=\diag(\Sigma,-\Sigma)\) denote time reflection on
states, the symmetric pairing \(\mathfrak b(u,v)=\Omega(u,\mathcal Rv)\)
combines reflection with the conserved form so that a half-period transfer
determines the full-period monodromy invariants, extending the half-period
reflection formula of \cite[Lemma~1]{MSS2006} to centered initial scaling and
its second exterior power (though \(\mathfrak b\) is not a positive inner
product); its induced pairing \(\mathfrak b_2\) on pairs of vectors is
the \(2\times 2\) determinant of the four \(\mathfrak b\)-pairings.
\fi

\begin{lemma}[Reflection and the physical normalization]\label{lem:reflection}
Let \(F(h)\) map the centered initial state
\[
 V_0=(h^{-1/2}Y(0),h^{1/2}Y'(0))
\]
to the physical midpoint state \((Y(\pi),Y'(\pi))\), and define the symmetric
form and initial inverse matrix by
\begin{align}
 \mathfrak b((u,v),(y,z))&=2u^TJ\Sigma y-u^T\Sigma z-v^T\Sigma y,\label{eq:B}\\
 G_h^{-1}&=\begin{pmatrix}0&-\Sigma\\-\Sigma&2hJ\Sigma\end{pmatrix}.
 \label{eq:G-inverse}
\end{align}
Then
\begin{align}
 S&=\tr\bigl(G_h^{-1}F(h)^T\mathfrak b F(h)\bigr),\label{eq:reflection}\\
 P+2&=\tr\bigl((\wedge^2G_h^{-1})(\wedge^2F(h))^T\mathfrak b_2
                    (\wedge^2F(h))\bigr),\nonumber
\end{align}
where \(\mathfrak b_2(u_1\wedge u_2,v_1\wedge v_2)=
\det(\mathfrak b(u_i,v_j))_{i,j=1}^2\).
\end{lemma}
\begin{proof}
Put \(q=\sqrt{q_e}\), \(\dd\tau=\dd t/q\), and
\[
 V=(q^{-1/2}Y,q^{1/2}Y'),\qquad
 K(q)=\begin{pmatrix}2qJ&I\\-I&0\end{pmatrix},
\]
so that the conserved form has matrix \(K(q)\) in \(V\)-coordinates. Since
\(\Sigma\Lambda=\Lambda\Sigma\) and \(\Sigma J=-J\Sigma\), time reversal at
a turning point acts by \(\mathcal R=\diag(\Sigma,-\Sigma)\). Letting
\(\widehat F(h)\) denote the transfer between centered states over \([0,\pi]\)
and setting \(q_a=\sqrt{2-h^2}\), reversal and conservation yield
\[
 M_e=\mathcal R\widehat F(h)^{-1}\mathcal R\widehat F(h)
     =G(h)^{-1}\widehat F(h)^TG(q_a)\widehat F(h),
 \qquad G(q)=K(q)\mathcal R,
\]
which represents the monodromy in centered initial coordinates and therefore
preserves \(S\) and \(P\) (compare the unscaled half-period reflection formula
of \cite[Lemma~1]{MSS2006}). Direct inversion gives \(G(h)^{-1}\) as in
\eqref{eq:G-inverse}, while for the midpoint change of coordinates
\(Q_a=\diag(q_a^{-1/2}I,q_a^{1/2}I)\) one has \(\widehat F(h)=Q_aF(h)\) and
\(Q_a^TG(q_a)Q_a=\mathfrak b\), proving the first identity in
\eqref{eq:reflection}. Taking exterior powers gives the second identity, and
symplectic reciprocity yields \eqref{eq:pair-polynomial} and
\eqref{eq:invariant-quadratic}.
\end{proof}

\ifcomplexversion
Rescaling $t=h\xi$ in \eqref{eq:main} turns the gyroscopic coupling into
$2hJY_\xi$, so at $h=0$ the two stiffness coordinates decouple into the
scalar equation below, whose coefficients $n(k)$ and $d(k)$ convert unit
position and velocity data at the origin into the amplitude of the power
solution toward the outer region.
\fi
\begin{lemma}[The scalar inner coefficients]\label{lem:inner}
For \(\lambda=(k^2-\tfrac14)/2\), the solutions of
\[
 f''(\xi)=\frac{\lambda}{1+\xi^2/2}f(\xi)
\]
with initial data \((1,0)\) and \((0,1)\) have coefficients of
\(\xi^{p_k}\) (\(p_k=\tfrac12+k\)) equal to
\begin{align}
 n(k)&=\frac{2^{-p_k/2}\sqrt\pi\,\Gamma(k)}
        {\Gamma((p_k-1)/2)\Gamma((p_k+1)/2)},\label{eq:inner-coeff}\\
 d(k)&=\frac{2^{(1-p_k)/2}\Gamma(3/2)\Gamma(k)}
        {\Gamma(p_k/2)\Gamma(1+p_k/2)}.\nonumber
\end{align}
For \(k>0\) these give the growing coefficients (even when a logarithm occurs at
subleading order), for \(k=\pm i\sigma\) they give the
corresponding nonreal-power coefficients, and for \(0<k<1\) replacing \(k\)
by \(-k\) gives the subordinate branch. At \(k=0\), the logarithmic
coefficients are \(2\rho_n\) and \(2\rho_d\), where
\[
 \rho_n=\Res_{k=0}n(k),\qquad
 \rho_d=\Res_{k=0}d(k),\qquad \rho_n\rho_d=-\frac1{4\pi}.
\]
All of these asymptotic statements admit termwise differentiation.
\end{lemma}
\begin{proof}
Substituting \(z=-\xi^2/2\) yields the two exact solutions
\[
 {}_2F_1(-p_k/2,(p_k-1)/2;1/2;z),\qquad
 \xi\,{}_2F_1((1-p_k)/2,p_k/2;3/2;z).
\]
For nonintegrally separated branches, the Gauss connection formula (continued
along the negative real axis) gives the coefficient of \((-z)^{-A}\) in
\({}_2F_1(A,B;C;z)\) at infinity as \(\Gamma(C)\Gamma(B-A)/[\Gamma(B)\Gamma(C-A)]\)
(with \(A,B\) interchanged for the other branch), which yields
\eqref{eq:inner-coeff}. For positive real \(k\), the Pfaff transformation
followed by Gauss summation at \(1\) (with excess \(k>0\)) confirms the
growing coefficient at positive integers \(k\) as well, where a solution with a
growing term may also contain a subleading \(\xi^{1-p_k}\log\xi\) term; the regular-singular expansions
at \(1/\xi=0\) justify the differentiated statements, and reciprocal Gamma
factors at poles are understood via their entire continuations.

As \(k\to0\), the poles in the two branch coefficients have opposite residues,
so the combination of \(\xi^{1/2+k}\) and \(\xi^{1/2-k}\) carries a
logarithmic coefficient equal to twice the residue:
\[
 2\rho_n=-\frac{2^{-1/4}\sqrt\pi}{2\Gamma(3/4)^2},
 \qquad
 2\rho_d=\frac{4\,2^{1/4}\sqrt\pi}{\Gamma(1/4)^2},
\]
and $\Gamma(1/4)\Gamma(3/4)=\pi\sqrt2$ \cite[Section~5.5]{DLMF} gives the
product. Both connection and summation identities follow from Euler's beta
integral on their initial domains and analytic continuation
\cite[Sections~15.4, 15.6, and~15.8]{DLMF}.
\end{proof}

\section{An explicit outer reconstruction and its zeros}\label{sec:outer}
\ifcomplexversion
Whereas local exponents describe a solution near zero, the reflection
formula requires its value at $\pi$, which the following reconstruction
computes explicitly. A canonical normalization sets the leading local
coefficient or vector to unity (or the stated vector), and when a single
pure-power column is obstructed by resonance, the relevant pair of columns
still retains a canonical exterior solution treated directly in the proof.
\fi
The limiting equation at \(e=1\) has collision denominator \(q_{\mathrm c}(t):=q_1(t)=1-\cos t\). Define the scalar
midpoint functions
\begin{equation}\label{eq:UV}
 U(p)=\frac{2^p\sqrt\pi\,\Gamma(p+\tfrac12)}
                    {\Gamma((p+1)/2)^2},\qquad
 V(p)=\frac{2^p\sqrt\pi\,\Gamma(p+\tfrac12)}
                    {\Gamma(p/2)^2},
\end{equation}
noting that vector-valued outer states will carry subscripts such as \(U_s\).

\begin{proposition}[Reconstruction, normalized pairings, and zero loci]
\label{prop:outer}
If \(u''=a u/q_{\mathrm c}\), then the vector
\begin{align}
 Y_1&=(\Delta^2+3\Delta+6a\cos t)u
            +2\sin t(3\cos t+2\Delta)u',\label{eq:intertwiner}\\
 Y_2&=6a\sin t\,u+2q_{\mathrm c}[3(\cos t+1)+\Delta]u'\nonumber
\end{align}
solves the coupled outer equation, and for \(v''=bv/q_{\mathrm c}\) a second
family of solutions is obtained by exchanging \(a,b\) (replacing \(u\) by
\(v\)) and sending \((Z_1,Z_2)\) to \((-Z_2,Z_1)\). In the input ordering
\((u,u',v,v')\) and output ordering \((Y_1,Y_2,Y_1',Y_2')\), the combined
four-dimensional state map has determinant \(-\Pi(a,b)^2\) and is therefore an
isomorphism whenever \(\Pi\ne0\).

For a physical exponent \(p(p-1)=2a\), the leading first-component
coefficient is \(c_a(p)\); dividing by it produces the canonically
normalized column whenever the individual column is nonresonant and
\(c_a(p)\ne0\), with physical midpoint
\begin{equation}\label{eq:midpoint-column}
 \frac1{c_a(p)}
 \begin{pmatrix}
  (\Delta^2+3\Delta-6a)U(p)\\
  4\Delta V(p)\\
  (\Delta^2-\Delta+6-6a)V(p)\\
  2a(\Delta-3)U(p)
 \end{pmatrix},
\end{equation}
where the denominator is nonzero for the strongest mode \(p=\tfrac12+k_s\)
in the sectors of Theorem~\ref{thm:generic}.

In the distinct-stiffness case, let \(U_s\) denote the normalized strong
midpoint state. For the bivector formula take \(\alpha=k_w\) when
\(k_s>k_w>0\), or \(\alpha=\pm i\sigma\) in the mixed sector; we also allow
\(\alpha=-k_w\) on the sum-one arc of \(\mathcal P_1\) with \(0<d<1/2\). Let
\(W_\alpha\) be the normalized midpoint bivector with leading directions
\(s+\) and \(w\alpha\), in that order. Setting \(r=\tfrac12+\alpha\),
\(\eta_s=1\), and \(\eta_w=-1\), the normalized pairings are
\begin{align}
 D:=\mathfrak b(U_s,U_s)&=-2\eta_s\frac{c_a(1-p)}{c_a(p)}U(p)V(p),
                  \label{eq:outer-gram}\\
 E_{\alpha\alpha}:=\mathfrak b_2(W_\alpha,W_\alpha)
      &=-4R(k_s+\alpha)^2U(p)V(p)U(r)V(r),\nonumber
\end{align}
and at a mixed weak pair \(r_\pm=\tfrac12\pm i\sigma\),
\begin{equation}\label{eq:mixed-outer}
 E_{+,-}=-\eta_wD\,[U(r_+)V(r_-)+V(r_+)U(r_-)]
         =-\eta_wD\,\frac{2\sigma}{\sinh(\pi\sigma)}.
\end{equation}
In the strictly positive distinct-rate sector, \(D=0\) precisely when
\(k_s-k_w\) or \(k_s+k_w\) equals \(1\) or \(3\), whereas \(E_{ww}=0\)
precisely when \(k_s+k_w\) equals \(1\) or \(3\); in the mixed sector, both
\(D\) and \(E_{++}\) are nonzero.
\end{proposition}
\begin{proof}
Writing the two coefficients in \eqref{eq:intertwiner} as vector functions
\(A(t),B_0(t)\) so that \(Y=Au+B_0u'\), and setting \(C=A'+aB_0/q_{\mathrm c}\) and
\(H=A+B_0'\), the residual coefficients of \(u\) and \(u'\) in the coupled
equation are \(C'+aH/q_{\mathrm c}+2JC-\Lambda A/q_{\mathrm c}\) and
\(C+H'+2JH-\Lambda B_0/q_{\mathrm c}\); substituting using \(q_{\mathrm c}'=\sin t\),
\(q_{\mathrm c}''=1-q_{\mathrm c}\), and \(\sin^2 t=2q_{\mathrm c}-q_{\mathrm c}^2\) makes both vanish. The
coefficient of \(t^p e_1\) is \(\Delta^2+3\Delta+6a+(6+4\Delta)p=(\Delta+p)(\Delta+3p+3)\),
the second component is \(O(t^{p+1})\), and differentiating at \(t=\pi\)
gives \eqref{eq:midpoint-column}.

For the scalar solution with \(u\sim t^p\), namely
\[
 u_p(t)=2^p\sin^p(t/2)\,
 {}_2F_1\!\left(p,p;p+\tfrac12;
                     \frac{1-\cos(t/2)}2\right),
\]
direct substitution verifies the equation and normalization, and applying
Gauss's second summation formula
\[
 {}_2F_1(A,B;(A+B+1)/2;1/2)
 =\frac{\sqrt\pi\,\Gamma((A+B+1)/2)}
        {\Gamma((A+1)/2)\Gamma((B+1)/2)}
\]
at \(A=B=p\) (and at \(A=B=p+1\) after differentiating) yields
\eqref{eq:UV}.

Put \(A_a=\Delta^2+3\Delta-6a\) and \(K_a=\Delta^2-\Delta+6-6a\), defining
\(A_b,K_b\) by interchanging \(a,b\). Direct multiplication of the physical
midpoint columns in \(\mathfrak b\) gives
\[
 \mathfrak b(U_{j,p},U_{j,p})
 =-2\eta_j\frac{c_j(1-p)}{c_j(p)}U(p)V(p),
\]
while the two scalar families are identically \(\mathfrak b\)-orthogonal for
arbitrary scalar midpoint data, since the two potentially nonzero residual
coefficients reduce to \(-32\Delta^2+4\Delta(K_b-K_a)=0\) and
\(-2A_aA_b-2b(\Delta+3)A_a+2a(\Delta-3)A_b=0\). Using \(p(p-1)=2a\) gives
\(c_a(p)c_a(1-p)=\Pi(a,b)\), and for \(r(r-1)=2b\) one also has
\[
 \frac{c_a(1-p)c_b(1-r)}{c_a(p)c_b(r)}
 =\left(\frac{(p+r-4)(p+r-2)}{(p+r)(p+r+2)}\right)^2,
\]
so taking the determinant of the two scalar pairings proves
\eqref{eq:outer-gram} wherever the individual normalized columns exist.

To justify continuation through resonances, write the outer equation in
balanced coordinates \(X=(t^{-1/2}Y,t^{1/2}Y')\) as
\[
 tX'=\mathcal A(t)X,\qquad
 \mathcal A(t)=
 \begin{pmatrix}-I/2&I\\t^2\Lambda/q_{\mathrm c}&I/2-2tJ\end{pmatrix},
\]
whose coefficient is analytic on \(\lvert t\rvert<2\pi\). In exterior degree
one or two, let \(\mathcal A_{[r]}\) denote the induced infinitesimal action.
For a chosen maximal-real-part exponent \(\gamma\) and normalized leading
vector \(f_0\), the Frobenius recursion
\[
 f_n=((\gamma+n)I-\mathcal A_{[r]}(0))^{-1}
                 \sum_{j=1}^n\mathcal A_{[r],j}f_{n-j},
 \qquad n\geq1,
\]
has invertible denominators of norm \(O(1/n)\), locally uniformly on the
indicated parameter sets. On each disk of radius less than \(2\pi\), choosing
an index large enough that the tail convolution constant divided by that index
is less than one and absorbing the finitely many preceding coefficients gives
a convergent majorant, establishing convergence, analytic parameter
dependence, and uniqueness of the normalized state. Continuation to \(t=\pi\)
is therefore valid across integer gaps, and since the resulting bivector
agrees with the wedge of individual columns on the nonresonant open set,
\eqref{eq:outer-gram} extends to it. (For the subtop bivector on the sum-one
part of \(\mathcal P_1\), the sole higher exterior weight differs by a number
in \((0,1)\), so the positive-degree recursion remains invertible, supplying
the signed-weak identity without introducing an individual column at a
resonance.)

The mixed cross identity follows from the same determinant computation and
Gamma reflection,
\[
 U(r)V(1-r)+V(r)U(1-r)
 =\frac{2(r-\tfrac12)}{\sin(\pi(r-\tfrac12))}.
\]
For two positive real rates,
\begin{align*}
 c_a(p)&=\tfrac14(p+r)(p-r+1)(p-r+3)(p+r+2),\\
 c_a(1-p)&=\tfrac14(p-r-3)(p-r-1)(p+r-4)(p+r-2),
\end{align*}
and all midpoint Gamma factors are nonzero for \(p,r>1/2\), proving the
real zero sets. In the mixed sector, \eqref{eq:zero-critical-squares}
implies \(\Pi\ne0\), so \(c_a(p)c_a(1-p)=\Pi\) rules out zeros of \(D\),
while \(k_s+i\sigma\notin\R\) gives \(R(k_s+i\sigma)\ne0\) and all
remaining Gamma factors in \(E_{++}\) are finite and nonzero. Finally,
evaluating the four-column state map at \(\pi\) in the input ordering
\((u,u',v,v')\) and output ordering \((Y_1,Y_2,Y_1',Y_2')\), using the
unnormalized form of \eqref{eq:midpoint-column} for arbitrary scalar data in
each component, yields determinant \(-\Pi^2\); because both scalar and coupled first-order
generators are traceless, the intertwining determinant is constant in \(t\),
proving the rank statement without continuing an invertible gauge onto
\(\Pi=0\).
\end{proof}

\begin{remark}[An exact null plane]\label{rem:null-plane}
On \(\mathcal P_1\) with \(0<d<1/2\), both positive individual outer columns
exist and satisfy
\[
 \mathfrak b(U_s,U_s)=\mathfrak b(U_w,U_w)=\mathfrak b(U_s,U_w)=0,
\]
because their normalization denominators are nonzero while
\(c_a(1-p)=c_b(1-r)=0\) and the cross pairing vanishes as proved above; thus
their span is a totally isotropic plane for \(\mathfrak b\).
\end{remark}

\subsection{The combined Gamma factors}
For later use, define
\[
 F_0(k)=\frac{2^{k-1}\Gamma(k)^2}
               {\Gamma(k-\tfrac12)\Gamma(k+\tfrac32)}.
\]
Substituting \eqref{eq:inner-coeff} and \eqref{eq:UV}, pairing the two
half-argument denominators, and applying the Gamma duplication and shift
identities (\(\Gamma(z)\Gamma(z+\tfrac12)=2^{1-2z}\sqrt\pi\,\Gamma(2z)\))
yields, by continuation for the nonzero signed rates used below,
\begin{equation}\label{eq:Gamma-products}
 2n(k)d(k)=F_0(k),\qquad
 4n(k)d(k)U(\tfrac12+k)V(\tfrac12+k)=G(k).
\end{equation}
For \(\sigma>0\), Gamma reflection and duplication similarly give
\begin{align}
 |F_0(i\sigma)|&=\frac{\coth(\pi\sigma)}{2\sigma},&
 |U(\tfrac12+i\sigma)V(\tfrac12+i\sigma)|
       &=\sigma\coth(\pi\sigma),\label{eq:mixed-Gamma}\\
 n(i\sigma)d(-i\sigma)+d(i\sigma)n(-i\sigma)
       &=-\frac1{2\sigma\sinh(\pi\sigma)}.\nonumber
\end{align}
In the mixed case, \(1-r=\overline r\) implies
\(\lvert c_b(1-r)/c_b(r)\rvert=1\), so \eqref{eq:outer-gram},
\eqref{eq:mixed-outer}, and \eqref{eq:Gamma-products}--\eqref{eq:mixed-Gamma}
reduce the invariant matching coefficients to \eqref{eq:generic-coeff} and
\eqref{eq:mixed}. On \(\mathcal P_1\), where the signed weak rate is
\(d-\tfrac12\), the same multiplication gives for \(d\ne\tfrac12\),
\begin{equation}\label{eq:K-Gamma}
 G(d+\tfrac12)G(d-\tfrac12)R(2d)^2=K(d),
\end{equation}
as seen by reducing all Gamma factors to \(\Gamma(d)\) and
\(\Gamma(d+\tfrac12)\) via the shift formula (leaving the rational factor
\(d^{-4}\frac{d-1}{d+1}(\frac{2d-3}{2d+3})^2\) times \(2^{10d}\), as in
\eqref{eq:Kd}; the removable singularity at \(d=1/2\) serves only as an
algebraic check, since the critical finite-\(h\) theorem is proved directly).

\section{An exact connection through the complex corner}
\label{sec:complex-corner}

We prove Theorem~\ref{thm:singular-family} by constructing the connection
matrix directly, after which the subsequent sections derive the
fixed-parameter asymptotics. Throughout this section,
\[
 J=\begin{pmatrix}0&1\\-1&0\end{pmatrix},\qquad
 \Lambda=\diag(a,b),\qquad
 q_e(t)=1-(1-h^2)\cos t,\qquad h=\sqrt{\eps}>0,
\]
and all transposes and pairings are complex bilinear (in particular, no
Hermitian adjoint is used when a weak exponent is imaginary). Constants,
radii of convergence, and exponents in logarithmic error bounds may depend on
the fixed pair $(a,b)$. We write $S(h)=\operatorname{tr}M_{1-h^2}$ and
$P(h)=\operatorname{tr}(\wedge^2M_{1-h^2})-2$, and denote the gauge matrix
by $\mathcal G(s,x)$, the resonant generator by $B(h)$, and the symmetric
reflection pairing by $\mathfrak b$.

\begin{figure}[htbp]
\centering
\includegraphics[width=0.68\linewidth]{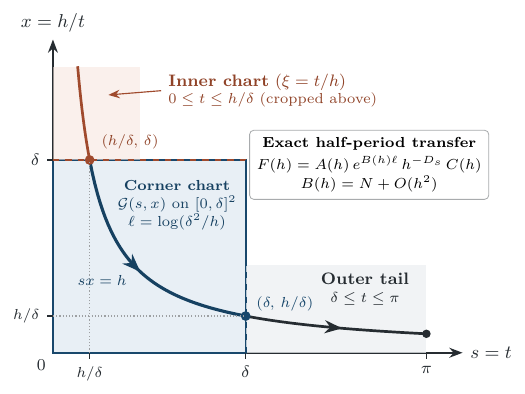}
\caption{Schematic real positive slice of the three-chart decomposition of the
half-period $[0,\pi]$ in corner coordinates $(s,x)=(t,h/t)$ (with the inner
end $x\to\infty$ cropped). Each physical orbit traces the hyperbola $sx=h$
from the inner chart $\xi=t/h\le\delta^{-1}$ through the corner chart with
analytic gauge $\mathcal G(s,x)$ on $[0,\delta]^2$ to the regular outer tail
$\delta\le t\le\pi$, yielding the exact ordered factorization
\eqref{eq:main-family-connection}.}
\label{fig:complex-corner}
\end{figure}

Fix a small $\delta>0$ and take $0<h<\delta^2$, so that three coordinate
descriptions cover the real half-period $[0,\pi]$ (illustrated in
Figure~\ref{fig:complex-corner}):
\begin{center}
\begin{tabular}{lll}
\toprule
Region & Coordinate & Physical interval\\
\midrule
Inner & $\xi=t/h$ & $0\le t\le h/\delta$\\
Corner & $s=t$, $x=h/t$ & $h/\delta\le t\le\delta$\\
Outer tail & $t$ & $\delta\le t\le\pi$\\
\bottomrule
\end{tabular}
\end{center}
On the corner $sx=h$ is constant, making differentiation with respect to
$\log t$ equal to $s\partial_s-x\partial_x$; complex coordinates produce a
convergent analytic change of basis on a neighborhood of the corner, while
the final transport follows the real path in the table.

In balanced coordinates $X=(t^{-1/2}Y,t^{1/2}Y')^T$, with powers of $t$ taken
on a fixed branch containing the positive real axis, the equation reads
\begin{equation}
 tX'=\begin{pmatrix}
 -\Id/2&\Id\\ t^2\Lambda/q_e(t)&\Id/2-2tJ
 \end{pmatrix}X,
 \label{eq:cc-balanced}
\end{equation}
whose limiting outer coefficient as $t\to0$ with $h=0$ has eigenvalues
$\pm k_a$ and $\pm k_b$, where $k_a^2=\tfrac14+2a$ and $k_b^2=\tfrac14+2b$.
For a nonzero rate $\alpha$ belonging to stiffness coordinate $j$, normalize
its eigenvector as
\begin{equation}
 v_{j,\alpha}=\begin{pmatrix}e_j\\(1/2+\alpha)e_j\end{pmatrix},
 \label{eq:cc-eigenvectors}
\end{equation}
whereas at a zero rate we use the Jordan chain $v_{j,0}=(e_j,e_j/2)^T$,
$v_{j,1}=(0,e_j)^T$. Choosing the resulting constant, block-adapted basis
matrix $T$, we obtain
\begin{equation}
 T^{-1}\begin{pmatrix}-\Id/2&\Id\\2\Lambda&\Id/2\end{pmatrix}T
       =D_s+J_0,
 \qquad [D_s,J_0]=0,
 \label{eq:cc-jordan}
\end{equation}
where $D_s=\diag(\alpha_1,\ldots,\alpha_4)$ is semisimple and $J_0$ is
nilpotent, retaining any weak zero rate as a Jordan block.

\subsection{A convergent resonant gauge}

We seek an analytic change of basis (a gauge) removing all nonresonant
couplings; at a resonance, the scalar divisor vanishes and the resonant block
is retained in $R$. Once $s^{D_s}$ is factored out, each retained monomial
becomes a power of $h=sx$, leaving a constant-matrix equation along every
fixed-$h$ path that integrates in closed form. The convergence argument below
establishes this change of basis as an actual analytic map, while the full
transfer retains the noninteger powers and logarithms of $h$.

\begin{proposition}[Exact corner connection]
\label{prop:cc-corner}
For every fixed $(a,b)$, there exists a complex bidisk on which an invertible
holomorphic matrix $\mathcal G(s,x)$ with $\mathcal G(0,0)=\Id$ transforms
\eqref{eq:cc-balanced}, via $T^{-1}X=\mathcal G(s,x)v$ at $t=s$ and $h=sx$,
into
\begin{equation}
 (s\partial_s-x\partial_x)v=(D_s+J_0+R(s,x))v,
 \label{eq:cc-normal}
\end{equation}
where every monomial $s^m x^n E_{ij}$ in $R$ satisfies
$m-n=\alpha_i-\alpha_j$ and both $\mathcal G$ and $R$ are even in $x$.
Setting $v=s^{D_s}w$ gives
\begin{equation}
 (s\partial_s-x\partial_x)w=B(h)w,
 \qquad B(h)=N+h^2B_2(h),
 \label{eq:cc-B}
\end{equation}
with $B_2$ holomorphic and $N$ nilpotent. Consequently, for a fixed
sufficiently small $\delta>0$, the exact corner transfer from
$(s,x)=(h/\delta,\delta)$ to $(\delta,h/\delta)$ is the ordered product
\begin{equation}
 \mathcal G(\delta,h/\delta)\delta^{D_s}
 \exp\!\bigl(B(h)\log(\delta^2/h)\bigr)
 (h/\delta)^{-D_s}\mathcal G(h/\delta,\delta)^{-1}.
 \label{eq:cc-neck}
\end{equation}
\end{proposition}

\begin{proof}
Put $\mathcal D=s\partial_s-x\partial_x$, and factor the denominator in
\eqref{eq:cc-balanced} as
\[
 q_e(s)=s^2f(s,x),\qquad
 f(s,x)=x^2+(1-s^2x^2)g(s),\qquad
 g(s)=\frac{1-\cos s}{s^2},\quad g(0)=\tfrac12.
\]
Since $f(0,0)=1/2$, we may choose a complex bidisk on which $|f-1/2|<1/4$, so
division by $f$ is holomorphic there. In the $T$-basis, the corner
coefficient
\begin{equation}
 A_c(s,x)=\begin{pmatrix}
 -\Id/2&\Id\\ \Lambda/f(s,x)&\Id/2-2sJ
 \end{pmatrix}
 \label{eq:cc-corner-coefficient}
\end{equation}
becomes $T^{-1}A_c(s,x)T=D_s+J_0+\mathcal V(s,x)$, where
$\mathcal V(0,0)=0$, $\mathcal V=O(s)+O(x^2)$, and $\mathcal V$ is even in $x$.

To obtain a convergent construction rather than a formal series, equip matrix
power series $F=\sum F_{mn}s^m x^n$ with the Banach algebra norm
\[
 \|F\|_r=\max_i\sum_{j,m,n}|(F_{mn})_{ij}|r^{m+n},
\]
so $\|\Id\|_r=1$. Define the semisimple defect of $s^m x^n E_{ij}$ to be
$d=m-n-\alpha_i+\alpha_j$, and let $\Pi_{\mathrm{res}}$ project onto the
terms of defect zero, so both $\Pi_{\mathrm{res}}$ and $1-\Pi_{\mathrm{res}}$
have norm at most one. On each defect block, the homological operator
$\mathcal L H=\mathcal D H-[D_s+J_0,H]$ acts as $d\Id-\operatorname{ad}J_0$;
because $\operatorname{ad}J_0$ preserves the defect and is nilpotent with
$(\operatorname{ad}J_0)^q=0$, for $d\ne0$ we have
\begin{equation}
 (d\Id-\operatorname{ad}J_0)^{-1}
       =\sum_{j=0}^{q-1}\frac{(\operatorname{ad}J_0)^j}{d^{j+1}}.
 \label{eq:cc-homological-inverse}
\end{equation}
Since there are only finitely many differences $\alpha_i-\alpha_j$, their
nonzero distances to the integers are bounded below by a positive constant,
and \eqref{eq:cc-homological-inverse} yields
\begin{equation}
 \|\mathcal L^{-1}(1-\Pi_{\mathrm{res}})\|\le M<\infty
 \label{eq:cc-inverse-bound}
\end{equation}
for the fixed parameters (including when one or both stiffness components
have a zero indicial rate).

Seek $\mathcal G=\Id+H$ with $\Pi_{\mathrm{res}}H=0$ and
$\Pi_{\mathrm{res}}R=R$, so that the gauge equation
$\mathcal LH=\mathcal V(\Id+H)-R-HR$ reduces, via defect additivity
($\Pi_{\mathrm{res}}(HR)=0$), to the system
\begin{align}
 R(H)&=\Pi_{\mathrm{res}}[\mathcal V(\Id+H)],\notag\\
 H&=\mathcal L^{-1}(1-\Pi_{\mathrm{res}})
       \{\mathcal V(\Id+H)-H R(H)\}.
 \label{eq:cc-contraction}
\end{align}
Enlarging $M$ if needed so that $M\ge1$, and shrinking $r$ so that
$\eta=M\|\mathcal V\|_r\le1/16$ (possible because $\mathcal V(0,0)=0$), the
right-hand side of \eqref{eq:cc-contraction} maps $\|H\|_r\le2\eta$ into
itself (with norm at most $\eta(1+2\eta)^2\le2\eta$) with Lipschitz constant
at most $\eta(2+4\eta)<1$. The contraction principle yields convergent series
for $H$ and $R$ with $H(0,0)=R(0,0)=0$, and the Neumann series ensures
invertibility of $\mathcal G$. Because $x\mapsto-x$ commutes with
$\mathcal L$, $\Pi_{\mathrm{res}}$, and the contraction map while
$\mathcal V$ is even in $x$, uniqueness makes $H$, $\mathcal G$, and $R$ even
in $x$.

Under $v=s^{D_s}w$, each resonant monomial satisfies
$s^{-D_s}s^mx^nE_{ij}s^{D_s}=h^nE_{ij}$, giving
\begin{equation}
 B(h)=J_0+\sum_{m-n=\alpha_i-\alpha_j}
                      (R_{mn})_{ij}h^nE_{ij}.
 \label{eq:cc-resonance-collection}
\end{equation}
For each fixed integer $\Delta=\alpha_i-\alpha_j=m-n$, the weight
$r^{m+n}=r^\Delta(r^2)^n$ shows that $B(h)$ is holomorphic for $|h|<r^2$
(since $n\ge0$, negative $\Delta$ produces no negative powers of $h$), and
evenness in $x$ implies $B(h)-B(0)=O(h^2)$. At $h=0$, every term of $R$
contributing to $B(0)$ has $n=0$ and $m=\alpha_i-\alpha_j>0$ (as $R(0,0)=0$)
and thus strictly raises the real part of the semisimple exponent by a
positive integer, whereas $J_0$ is nilpotent within equal-exponent blocks;
ordering blocks by real part and using a Jordan ordering within each block
makes $N=B(0)$ strictly triangular and hence nilpotent. Finally,
$\mathcal D h=0$ implies that \eqref{eq:cc-B} integrates directly on each
fixed-$h$ orbit to give \eqref{eq:cc-neck}.
\end{proof}

\begin{remark}[Corner connection at fixed stiffness]
Proposition~\ref{prop:cc-corner} is established at fixed $(a,b)$, allowing
integer resonances and critical Jordan blocks; uniformity of
\eqref{eq:cc-inverse-bound} across neighboring resonance loci is not required
here. The factors $h^{D_s}$ may contain fractional or complex powers of $h$.
The construction works directly with the full half-period transfer matrix.
\end{remark}

\subsection{The regular charts and the order of the full connection}

Let $F(h)$ map the centered initial state $V_0=(h^{-1/2}Y(0),h^{1/2}Y'(0))$
to $(Y(\pi),Y'(\pi))$. In the inner chart $t=hv$, writing $Y(hv)=h^{1/2}y(v)$
gives
\begin{equation}
 y_{vv}+2hJy_v=\frac{\Lambda y}{f_{\rm in}(h,v)},\qquad
 f_{\rm in}(h,v)=1+(1-h^2)\frac{1-\cos(hv)}{h^2},
 \quad f_{\rm in}(0,v)=1+\frac{v^2}{2}.
 \label{eq:cc-inner-chart}
\end{equation}
The quotient has a removable singularity at $h=0$, and its denominator stays
nonzero on a common complex $h$-disk uniformly over $0\le v\le1/\delta$, so
Picard iteration yields a holomorphic transfer from $(y(0),y_v(0))$ to
$v=1/\delta$. Composing with the fixed conversion
$(y,y_v)\mapsto(v^{-1/2}y,v^{1/2}y_v)$ to balanced coordinates and with
$T^{-1}$ defines the holomorphic inner transfer $H_{\rm in}(h)$ (with no
omitted $h^{1/2}$ endpoint factor).

On the outer tail $\delta\le t\le\pi$, the denominator at $h=0$ is bounded
away from zero, so the physical transfer is holomorphic in $h^2$; including
the fixed conversion from the $T$-basis balanced state at $\delta$ to the
physical state defines the transfer $T_{\rm tail}(h)$. Combining these with
\eqref{eq:cc-neck} gives the exact ordered factorization
\begin{align}
 F(h)&=A(h)\exp(B(h)\ell)h^{-D_s}C(h),
 &\ell&=\log(\delta^2/h),\label{eq:cc-full-factorization}\\
 A(h)&=T_{\rm tail}(h)\mathcal G(\delta,h/\delta)\delta^{D_s},
 &C(h)&=\delta^{D_s}\mathcal G(h/\delta,\delta)^{-1}H_{\rm in}(h),
 \label{eq:cc-AC}
\end{align}
where evenness in $x$ implies
\begin{equation}
 A(h)=A_*+O(h^2),\qquad C(h)=C_0+O(h)
 \label{eq:cc-AC-orders}
\end{equation}
(note that $C$ need not be even, and $\delta^{D_s}$ on the right of
\eqref{eq:cc-AC} does not in general commute past $\mathcal G^{-1}$). Reading
\eqref{eq:cc-full-factorization} from right to left, $C(h)$ converts initial
data into incoming modes, $h^{-D_s}$ supplies their power scales, the
exponential retains resonant mixing, and $A(h)$ transports the result to the
midpoint.

Because a relative error attached to a vanishing leading coefficient conveys
no information, we estimate the connection in coordinates from which the
large powers $h^{-D_s}$ have been removed; restoring those powers yields
explicit absolute error bounds for $S=\operatorname{tr}M_e$ and $P$ in
\eqref{eq:cc-trace-estimate} and \eqref{eq:cc-exterior-estimate} that can be
compared directly against the first surviving scale on a zero curve. Put
$L_h=1+|\log h|$.

\begin{lemma}[Absolute connection error]
\label{lem:cc-error}
For some fixed finite integer $m$,
\begin{align}
 Z(h)&:=A(h)\exp(B(h)\ell)
       =Z_0(h)+O(h^2L_h^m),
 &Z_0(h)&=A_*\exp(N\ell),\label{eq:cc-Z-error}\\
 \bigwedge\nolimits^2Z(h)
       &=\bigwedge\nolimits^2Z_0(h)+O(h^2L_h^m),
 \label{eq:cc-wedge-Z-error}
\end{align}
and the norms of $Z_0$ and its exterior square grow at most as a fixed power
of $L_h$.
\end{lemma}

\begin{proof}
If $N^\nu=0$, then $\exp(\pm Nu)$ is a polynomial in $u$ of degree at most
$\nu-1$. For $0\le u\le\ell$ (a positive interval for small $h$), the
matrix $V(u)=\exp(-Nu)\exp(B(h)u)$ solves
\[
 V'=h^2\exp(-Nu)B_2(h)\exp(Nu)V,
 \qquad V(0)=\Id,
\]
where the integral of the coefficient norm is $O(h^2L_h^{2\nu-1})=o(1)$.
Gronwall's inequality gives $V(\ell)-\Id=O(h^2L_h^{2\nu-1})$, and
multiplying by $\exp(N\ell)$ and applying \eqref{eq:cc-AC-orders} yields
\eqref{eq:cc-Z-error} (possibly after increasing $m$). Expanding the bilinear
exterior product before multiplying by $h^{-D_s}$ yields
\eqref{eq:cc-wedge-Z-error}.
\end{proof}

The outer $e=1$ fundamental matrix associated with the same gauge in physical
coordinates is
\begin{equation}
 \mathcal U(t)=
 \diag(t^{1/2}\Id,t^{-1/2}\Id)\,T \mathcal G(t,0)t^{D_s}\exp(N\log t).
 \label{eq:cc-outer-fundamental}
\end{equation}
Extending regularly to $\pi$ and setting $\mathcal U_\pi=\mathcal U(\pi)$,
the definitions of $T_{\rm tail}$ and $A_*$ give
\begin{equation}
 \mathcal U_\pi=A_*\exp(N\log\delta),\qquad
 Z_0(h)=\mathcal U_\pi\exp(N\tau),\qquad
 \tau=\log\delta-\log h,
 \label{eq:cc-outer-shift}
\end{equation}
retaining the fixed-section logarithm until the relevant contractions remove
it.

\subsection{The inner face and its descending resonances}

\begin{lemma}[Rows of the limiting inner connection]
\label{lem:cc-inner-face}
The matrix $C_0$ preserves the two stiffness blocks. For every positive
noncritical rate $k$, its highest row in that block is
\begin{equation}
 \ell_{j,k}=(n(k)e_j^T,d(k)e_j^T),
 \label{eq:cc-inner-row}
\end{equation}
with $n,d$ as in Lemma~\ref{lem:inner}, and the same holds for both rows
$k=\pm i\sigma$ in an oscillatory block; moreover, if both real rates of a
stiffness block have absolute value less than one, both signed rows are the
corresponding scalar rows without descending-resonance modification. At a
zero weak rate, the weak logarithmic row is
\begin{equation}
 \ell_1=2(\rho_n e_w^T,\rho_d e_w^T),\qquad
 \rho_n=\mathop{\rm Res}_{k=0}n(k),\quad
 \rho_d=\mathop{\rm Res}_{k=0}d(k),
 \label{eq:cc-critical-row}
\end{equation}
and a constant multiple of this row may be added to the weak constant row.
\end{lemma}

\begin{proof}
At $s=0$, the coefficient in \eqref{eq:cc-corner-coefficient} preserves the
two stiffness subspaces, and the constant basis, $D_s$, $J_0$, the
homological inverse, and the resonance projection all respect this splitting.
Restricting the fixed-point iteration to $s=0$ shows that $\mathcal G(0,x)$
and $R(0,x)$ preserve these blocks; since the limiting inner equation
\eqref{eq:cc-inner-chart} is likewise their direct sum, $C_0$ is
block-diagonal.

For the normalization, define the constant matrix
\begin{equation}
 M_{\rm in}=J_0+\sum_{n>0}R_{0n},
 \label{eq:cc-inner-M}
\end{equation}
where every nonzero entry of $R_{0n}$ has $\alpha_i-\alpha_j=-n$ with $n$
even, so these terms strictly lower the exponent and act within a single
stiffness block. Substituting $v=1/x$ in the face equation and shearing by
$v^{D_s}$ yields the exact fundamental matrix
\begin{equation}
 H_0(v)=\mathcal G(0,1/v)v^{D_s}\exp(M_{\rm in}\log v)L_{\rm in}
 \label{eq:cc-inner-fundamental}
\end{equation}
for a constant connection matrix $L_{\rm in}$ (since the factor $v^{-n}$ in
a face resonance is canceled by conjugating with $v^{D_s}$). Evaluating at
$v=1/\delta$ gives
\begin{equation}
 C_0=\exp(-M_{\rm in}\log\delta)L_{\rm in}.
 \label{eq:cc-Czero}
\end{equation}
The descending exponential leaves the highest noncritical row of each block
unchanged; since $\mathcal G(0,1/v)=\Id+O(v^{-2})$, its coefficient of the
growing scalar power coincides with the scalar Gauss connection coefficient,
proving \eqref{eq:cc-inner-row}.

For an imaginary pair, no nonzero even integer can equal $2i\sigma$, so its
block of $M_{\rm in}$ vanishes and the two scalar asymptotic coefficients
determine the two rows separately. When $0<k<1$, no descending even resonance
exists either, and the $O(v^{-2})$ correction to the growing scalar term is
subordinate even to $v^{-k}$, so both signed rows coincide with the scalar
Gauss coefficients. Finally, at a zero rate, the two scalar branches coalesce:
writing their leading coefficients as $n(k)v^k+n(-k)v^{-k}$ (and similarly
for $d$) yields logarithmic coefficients $2\rho_n$ and $2\rho_d$. Because
the weak block of $M_{\rm in}$ is $J_0$ with $J_0v_1=v_0$, \eqref{eq:cc-Czero}
modifies the constant row by $-\log\delta$ times the logarithmic row while
leaving the latter fixed, and any descending resonance in the strong block
remains confined to that block.
\end{proof}

\subsection{Contraction estimates}

Let $\Sigma=\diag(1,-1)$, denote the physical midpoint form of
Lemma~\ref{lem:reflection} by
\begin{equation}
 \mathfrak b((u,v),(y,z))
       =2u^TJ\Sigma y-u^T\Sigma z-v^T\Sigma y,
 \label{eq:cc-b-form}
\end{equation}
and let $\mathfrak b_2$ be its induced determinant form on bivectors. In
centered initial coordinates, the inverse form is
\begin{equation}
 C_{\rm init}(h)=
 \begin{pmatrix}0&-\Sigma\\-\Sigma&2hJ\Sigma\end{pmatrix}
       =C_{\rm init}(0)+hC_{\rm init,1},
 \label{eq:cc-initial-form}
\end{equation}
and setting
\begin{equation}
 \mathcal M(h)=C(h)C_{\rm init}(h)C(h)^T=\mathcal M_0+O(h)
 \label{eq:cc-K}
\end{equation}
gives a matrix whose leading part $\mathcal M_0$ is block-diagonal by
Lemma~\ref{lem:cc-inner-face}. Consequently, every off-diagonal block entry of
$\mathcal M(h)$ is $O(h)$, retaining the first inner coupling without
computing $C'(0)$.

Write $z_i^0$ for the columns of $Z_0$ and $\alpha_i$ for the weights in
$D_s$; for ordered pairs $I=(i,j)$ with $i<j$, set $\beta_I=\alpha_i+\alpha_j$,
$z_I^0=z_i^0\wedge z_j^0$, and $\mathcal M^{[2]}(h)=\bigwedge\nolimits^2\mathcal M(h)$,
together with $a_*=\max_i\Re\alpha_i$ and
$b_*=\max_{i<j}\Re(\alpha_i+\alpha_j)$. Lemmas~\ref{lem:reflection} and
\ref{lem:cc-error} yield the absolute identities with remainders
\begin{align}
 S(h)
  &=\sum_{i,j}h^{-\alpha_i-\alpha_j}
           \mathfrak b(z_i^0,z_j^0)\mathcal M_{ji}(h)
        +O(h^{2-2a_*}L_h^m),
 \label{eq:cc-trace-estimate}\\
 P(h)+2
  &=\sum_{I,J}h^{-\beta_I-\beta_J}
           \mathfrak b_2(z_I^0,z_J^0)\mathcal M^{[2]}_{JI}(h)
        +O(h^{2-2b_*}L_h^m),
 \label{eq:cc-exterior-estimate}
\end{align}
obtained by cyclically moving $C(h)$ next to the initial form while keeping
the diagonal weights outside $Z(h)$ (since all unweighted entries grow at
most polynomially in $L_h$, the entrywise error in the unweighted Gram matrix
is $O(h^2L_h^m)$, and the same argument in exterior degree two gives
\eqref{eq:cc-exterior-estimate}). Notice that these estimates hold for the
actual connection, including at scales where larger Gram terms cancel.

\begin{proposition}[Extraction after a vanishing pairing]
\label{prop:extraction-interface}
Using the normalized connection and inner rows constructed above, let
$T_1(h)$ and $T_2(h)$ denote the finite sums on the right-hand sides of
\eqref{eq:cc-trace-estimate} and \eqref{eq:cc-exterior-estimate}, respectively,
without their remainder terms. Then
\[
 S(h)=T_1(h)+O(h^{2-2a_*}L_h^m),\qquad
 P(h)+2=T_2(h)+O(h^{2-2b_*}L_h^m),
\]
and the incoming Gram matrix $\mathcal M(h)$ has zero off-diagonal blocks at
$h=0$, so those blocks are $O(h)$. If exact Gram identities and the retained
inner coefficients yield, for some real $\mu>0$ and nonzero constant $q$,
\[
 T_1(h)=o(h^{-\mu}),\qquad
 T_2(h)=q h^{-2\mu}+o(h^{-2\mu})
\]
together with the absolute error comparisons
\begin{equation}\label{eq:extraction-thresholds}
 h^{2-2a_*}L_h^m=o(h^{-\mu}),\qquad
 h^{2-2b_*}L_h^m=o(h^{-2\mu}),
\end{equation}
then $S=o(h^{-\mu})$, $P=q h^{-2\mu}(1+o(1))$, and the stability parameters
can be labeled so that
\[
 t_\pm=\pm\sqrt{-q}\,h^{-\mu}(1+o(1)).
\]
All assertions apply to the fixed-parameter system of
Theorem~\ref{thm:singular-family}; no claim is made that every vanishing
pairing satisfies these hypotheses.
\end{proposition}
\begin{proof}
The identities and block-diagonal property were proved in
\eqref{eq:cc-K}--\eqref{eq:cc-exterior-estimate}, and the error comparisons
yield the stated limits for $S$ and $P$ (the constant $2$ being negligible
for $\mu>0$). Because the scaled quadratic for $h^\mu t$ has coefficients
converging to those of $z^2+q$ with $q\ne0$, its two limiting roots are
distinct, giving the labeled asymptotics.
\end{proof}

On the first zero curve, we have $\mu=2d$, $a_*=d+1/2$, and $b_*=2d$ for
$d>1/2$ whereas $b_*=1$ for $0<d\le1/2$, so both comparisons in
\eqref{eq:extraction-thresholds} hold for every fixed $d>0$. It remains to
verify the hypotheses on $T_1,T_2$ and evaluate $q=K(d)\ne0$ away from
$d=1,3/2$, which Section~\ref{sec:complex-pi-one} carries out via a null
strong vector, a totally isotropic upper plane, or the critical Gram radical
according to the three regimes of $d$; at the exceptional values $d=1,3/2$,
where $q$ vanishes, Section~\ref{sec:exceptional} provides the separate laws.

\section{Generic fixed-parameter sectors from the exact connection}
\label{sec:complex-generic}
The equal-stiffness case of Theorem~\ref{thm:generic} follows from the exact
scalar argument given after its statement. In this section we order distinct
stiffnesses as $a>b$ and use the corresponding strong/weak notation, leaving
the opposite ordering to exchange symmetry. (Figure~\ref{fig:zero-curves}
distinguishes the need for a new extraction at every connection zero from
the resulting sign, reality, or logarithmic behavior obtained after that
calculation.)

We now derive the generic-sector asymptotics of Theorem~\ref{thm:generic}
from the exact connection, following the Newtonian dictionary of
Section~\ref{subsec:mss-dictionary} (compare \cite[Theorem~1]{MSS2006}).
Suppose $k_s>0$ is a strictly largest
real rate and either $0<k_w<k_s$ or $k_w=i\sigma$ with $\sigma>0$. Writing
$\eta_j=\Sigma_{jj}$ and, for a weak exponent $\alpha$,
\begin{align}
 H_s&=-2\eta_s n(k_s)d(k_s),\notag\\
 H_{\alpha\beta}
   &=-\eta_w\{n(\alpha)d(\beta)+d(\alpha)n(\beta)\},
 \label{eq:cc-H-coefficients}
\end{align}
let $U_s$ be the normalized outer strong state and $W_\alpha$ the normalized
outer bivector with leading modes $s+$ and $w\alpha$ as in
Proposition~\ref{prop:outer}, so that $D=\mathfrak b(U_s,U_s)$ and
$E_{\alpha\beta}=\mathfrak b_2(W_\alpha,W_\beta)$.

\begin{proposition}[Leading asymptotics in the generic sectors, including resonances]
\label{prop:cc-generic}
Suppose $H_sD\ne0$. In the two-real-rate sector, if
$H_{k_wk_w}E_{k_wk_w}/D\ne0$, then
\begin{align}
 t_s&=H_sD\,\eps^{-k_s}(1+o(1)),\notag\\
 t_w&=\frac{H_{k_wk_w}E_{k_wk_w}}{D}
                  \eps^{-k_w}(1+o(1)).
 \label{eq:cc-real-generic}
\end{align}
In the mixed sector, using subscripts $+$ and $-$ for $+i\sigma$ and
$-i\sigma$ and writing $L=\log(1/\eps)$, one has
\begin{align}
 t_s&=H_sD\,\eps^{-k_s}(1+o(1)),\notag\\
 t_w&=\frac{2H_{+-}E_{+-}}{D}
       +2\Re\left(\frac{H_{++}E_{++}}{D}e^{i\sigma L}\right)+o(1),
 \label{eq:cc-mixed-generic}
\end{align}
where the error in the second line is absolute, including at zeros of its
leading oscillation. These statements hold for fixed parameters and permit
integer indicial gaps.
\end{proposition}

\begin{proof}
In both sectors $J_0=0$. Since $N$ strictly raises the real part of an
exponent by a positive integer, it annihilates the strongest basis vector,
and the corresponding column of \eqref{eq:cc-outer-fundamental} is the
canonical strong outer solution (its positive-order Frobenius recurrences
being invertible by strict maximality of the real part). Identifying the
highest inner row via Lemma~\ref{lem:cc-inner-face}, equations
\eqref{eq:cc-full-factorization} and \eqref{eq:cc-Z-error} yield in matrix
norm
\begin{equation}
 h^{k_s}F(h)=U_s\ell_{s,k_s}+o(1),
 \label{eq:cc-generic-strong-transfer}
\end{equation}
since every other column has strictly smaller real weight whose fixed-degree
logarithmic factors cannot offset the power gap.

In exterior degree two, the induced infinitesimal action is the derivation
\[
 N^{\langle2\rangle}(u\wedge v)=Nu\wedge v+u\wedge Nv,
 \qquad
 \bigwedge\nolimits^2e^{N\tau}=e^{N^{\langle2\rangle}\tau}
\]
(not the matrix $\bigwedge^2N$). In the two-real-rate case, the top exterior
weight $k_s+k_w$ is simple and therefore annihilated by $N^{\langle2\rangle}$
(equivalently, any integer resonance sending the weaker positive vector to a
multiple of the strong vector drops out on wedging with the strong vector).
The resulting log-free outer bivector is $W_{k_w}$, whose leading vector and
convergent maximal-weight recurrence match the normalization in
Proposition~\ref{prop:outer}, whence
\begin{equation}
 h^{k_s+k_w}\bigwedge\nolimits^2F(h)
   =W_{k_w}
       (\ell_{s,k_s}\wedge\ell_{w,k_w})+o(1),
 \label{eq:cc-generic-real-exterior}
\end{equation}
where a column times a row denotes the corresponding rank-one map on
bivectors; because this uses the two unchanged highest rows of $C_0$,
descending inner resonances do not enter.

In the mixed sector, the two maximal-real-part exterior weights
$k_s\pm i\sigma$ share the same real part and do not differ by a nonzero
integer, so $N$ annihilates both weak vectors (since neither weak exponent
differs by an integer from any other eigenvalue, while any resonance between
the two real strong exponents leaves the two top wedges unaffected) and all
remaining exterior weights have real part at most zero. Consequently,
\begin{align}
 h^{k_s}\bigwedge\nolimits^2F(h)
   ={}&h^{-i\sigma}W_+
                  (\ell_{s,k_s}\wedge\ell_{w,i\sigma})\notag\\
     &+h^{i\sigma}W_-
                  (\ell_{s,k_s}\wedge\ell_{w,-i\sigma})+o(1),
 \label{eq:cc-generic-mixed-exterior}
\end{align}
where the remainder is an absolute matrix-norm error (taking no relative
error with respect to a possibly vanishing harmonic), since $h^{\pm i\sigma}$
have modulus one and all lower real weights vanish on multiplication by
$h^{k_s}$ despite their finite logarithmic factors. This proves the transfer
asymptotics at all permitted integer resonances.

Because the initial form is block-diagonal at $h=0$ with inner row
contractions $H_s$ and $H_{\alpha\beta}$ (giving exterior contraction
$H_sH_{\alpha\beta}$), squaring \eqref{eq:cc-generic-strong-transfer} via
Lemma~\ref{lem:reflection} yields $h^{2k_s}S(h)\to H_sD$, while
\eqref{eq:cc-generic-real-exterior} gives
$h^{2k_s+2k_w}P(h)\to H_sH_{k_wk_w}E_{k_wk_w}$ in the two-real-rate case.
In the mixed case, the unequal-mode terms contribute a constant and the
equal-mode terms are conjugates, yielding
\begin{equation}
 h^{2k_s}P(h)
  =H_s\{2H_{+-}E_{+-}
        +2\Re(H_{++}E_{++}e^{i\sigma L})\}+o(1),
 \label{eq:cc-mixed-invariant}
\end{equation}
with the subtracted constant $2$ negligible in each scaled exterior
identity. In both sectors $P/S^2\to0$, so the quadratic $x^2-Sx+P=0$ of
Lemma~\ref{lem:reflection} has one root $t_s=S(1+o(1))$ and a second root
$t_w=P/t_s$, proving \eqref{eq:cc-real-generic}; in the mixed sector, $P/S$
is bounded and dividing \eqref{eq:cc-mixed-invariant} yields the absolute
formula \eqref{eq:cc-mixed-generic}. (For the real coefficient system,
pairing conjugate terms makes all expressions real with positive
discriminant for sufficiently small $h$.)
\end{proof}

\section{The first exceptional parabola}
\label{sec:complex-pi-one}

We now prove Theorem~\ref{thm:pi-one} away from its separately treated
transparent and intersection points, writing
\begin{equation}
 a=\frac{d(d+1)}2,\qquad b=\frac{d(d-1)}2,\qquad d>0,
 \qquad d\notin\{1,3/2\}.
 \label{eq:cc-pi-one}
\end{equation}
The strong component is the first coordinate, and the two rate patterns are
$(k_s,k_w)=(1/2+d,\,1/2-d)$ for $0<d<1/2$ and $(d+1/2,\,d-1/2)$ for
$d>1/2$, while at $d=1/2$ the weights are $(1,0,0,-1)$ with a weak Jordan
block. Throughout this section, the outer identities of
Proposition~\ref{prop:outer} (including \eqref{eq:outer-gram}) are evaluated
at $e=1$, and finite-$h$ errors are supplied by
\eqref{eq:cc-trace-estimate} and \eqref{eq:cc-exterior-estimate}.

All three regimes share the goal $S=o(h^{-2d})$ together with a nonzero
leading term of order $h^{-4d}$ in $P$: for $d>1/2$, the top two-mode
weight $2d$ has nonvanishing pairing; for $0<d<1/2$, the top weight $1$
has vanishing pairings on its positive-mode plane, so the weight $2d$
involving the negative weak mode survives instead; and at $d=1/2$, the two
weak modes coalesce and the pairing of the exterior plane with its Jordan
direction governs whether logarithms survive. We also use the scalar
normalization identity
\begin{equation}
 4n(k)d(k)U(1/2+k)V(1/2+k)=G(k).
 \label{eq:cc-G-normalization}
\end{equation}
Indeed, for $p=1/2+k$, the product on the left simplifies to
\[
 \frac{2^{p+3/2}\pi^2 k^2\Gamma(k)^4}
 {\dfrac{p}{p-1}\{
       \Gamma(p/2)\Gamma((p+1)/2)\}^4},
\]
which becomes \eqref{eq:G} by the duplication identity
$\Gamma(p/2)\Gamma((p+1)/2)=2^{1-p}\sqrt\pi\Gamma(p)$ (interpreted via
meromorphic continuation at intermediate Gamma poles, with finite final
values in every application below).

\subsection{The difference-one interval}

Suppose $d>1/2$, so $k_s=k_w+1$, and order the weights as
$(k_s,k_w,-k_w,-k_s)$. Because $c_b(r)=0$ on this branch, the scalar-normalized
formula \eqref{eq:midpoint-column} is undefined for the weak mode; instead, we
define $U_s$ and $U_{w+}$ directly as the first two columns of the normalized
outer fundamental matrix $\mathcal U_\pi=\mathcal U(\pi)$ obtained by
continuing \eqref{eq:cc-outer-fundamental} regularly to $t=\pi$. Because $N$
raises weights and only one weight lies above $k_w$, the first two columns in
\eqref{eq:cc-outer-shift} have the form
\begin{equation}
 z_s^0=U_s,\qquad z_{w+}^0=U_{w+}+c\tau U_s
 \label{eq:cc-difference-columns}
\end{equation}
for a constant $c$ even when additional integer resonances occur (while
other columns may carry finite logarithmic terms retained in $O(L_h^m)$).
Any shift $U_{w+}\mapsto U_{w+}+\alpha U_s$ by a multiple of the strong column
leaves the exterior product $U_s\wedge U_{w+}$ used below unchanged.
Since $\mathfrak b(U_s,U_s)=0$, the strongest self-pair in
\eqref{eq:cc-trace-estimate} vanishes for the full coefficient
$\mathcal M_{ss}(h)$ including all Taylor corrections. Moreover, a
strong/weak pair of weight $k_s+k_w=2d$ and the strong/negative-weak pair of
weight $1$ each gain a factor $h$ from the off-diagonal block entry of
$\mathcal M(h)$, the strong/negative-strong pair has weight zero, and every
term avoiding the strong column has weight at most $2k_w$. Since
$1-2d=2-2k_s=-2k_w$, we obtain
\begin{align}
 S(h)
 &=O(h^{-2k_w}L_h^m)
   +O(h^{1-2d}L_h^m)+O(L_h^m)
   +O(h^{2-2k_s}L_h^m)\notag\\
 &=O(h^{-2k_w}L_h^m)=o(h^{-2d}).
 \label{eq:cc-difference-trace}
\end{align}

The top exterior weight $2d$ is simple, with column
$z_s^0\wedge z_{w+}^0=U_s\wedge U_{w+}$ free of logarithms; as in
Proposition~\ref{prop:cc-generic}, this is the canonical maximal outer
bivector even when a weaker individual column is resonant, and every other
exterior weight has a fixed positive gap below it. Lemma~\ref{lem:cc-inner-face}
identifies the two positive inner rows, \eqref{eq:cc-exterior-estimate} has
relative error $O(h^2L_h^m)$ at this scale, and the scalar and outer Gamma
contractions give
\begin{equation}
 h^{4d}P(h)\longrightarrow
 G(k_s)G(k_w)R(2d)^2,
 \qquad R(z)=\frac{(z-3)(z-1)}{(z+1)(z+3)},
 \label{eq:cc-difference-product}
\end{equation}
without needing normalized limits of every row of the full transfer matrix.

\subsection{The sum-one interval}

Suppose $0<d<1/2$, where the only positive integer gaps among the four
weights are the two inter-block gaps equal to $1$, so $N$ has only entries
$w-\to s+$ and $s-\to w+$ with $N^2=0$, leaving the upper columns unchanged.
By the exact outer identities, their span is totally null:
\begin{equation}
 \mathfrak b(U_s,U_s)=\mathfrak b(U_{w+},U_{w+})
                   =\mathfrak b(U_s,U_{w+})=0,
 \label{eq:cc-null-plane}
\end{equation}
so the greatest surviving weight in $S=\operatorname{tr}M_e$ is
$k_s-k_w=2d$, attained by a mixed-block pair whose coefficient in
$\mathcal M(h)$ is $O(h)$, while all remaining trace weights are
nonpositive. Hence
\begin{equation}
 S(h)
 =O(h^{1-2d}L_h^m)+O(L_h^m)+O(h^{2-2k_s}L_h^m)
 =O(L_h^m)=o(h^{-2d}).
 \label{eq:cc-sum-trace}
\end{equation}

Listing the exterior weights in decreasing order as
$1,2d,0,0,-2d,-1$, \eqref{eq:cc-null-plane} implies that the top wedge
$U_s\wedge U_{w+}$ pairs to zero with every wedge containing either upper
column, and its only potentially nonzero pairing (with the wedge of the two
lower columns) has total weight zero. Defining $U_{w-}$ directly as the corresponding column of the continued outer
fundamental matrix $\mathcal U_\pi$ from \eqref{eq:cc-outer-fundamental} (which
is determined up to multiples of $U_s$, leaving $U_s\wedge U_{w-}$ unchanged),
the largest total weight among all remaining pairs is $4d$, attained solely by
the self-pair of $W_-=U_s\wedge U_{w-}$, from which the logarithmic term in
$z_{w-}^0$ (a multiple of $U_s$) drops out. Because its only higher exterior
weight is $1$ with gap $1-2d\in(0,1)$, all positive-order Frobenius recurrences
for $W_-$ are invertible, and the signed-weak rational/Gamma identity of
Proposition~\ref{prop:outer} extends to it by continuation from off the
normalization-zero locus (without defining an individual lower column by
dividing by zero). Since $b_*=1$, the absolute error in
\eqref{eq:cc-exterior-estimate} is $O(L_h^m)=o(h^{-4d})$, and with no
descending inner resonances Lemma~\ref{lem:cc-inner-face} gives
\begin{equation}
 h^{4d}P(h)\longrightarrow
                  G(k_s)G(-k_w)R(2d)^2,
 \label{eq:cc-sum-product}
\end{equation}
which is nonzero and negative on $(0,1/2)$.

\subsection{The critical point}

At $d=1/2$, the weights are $(1,0,0,-1)$ with weak Jordan chain
$v_0=(e_w,e_w/2)^T$, $v_1=(0,e_w)^T$. Apart from $J_0v_1=v_0$, $N$ only
raises the semisimple weight, so there exist fixed polynomials $p_0,p_1$
such that
\begin{equation}
 z_s^0=U_s,\qquad
 z_0^0=U_0+p_0(\tau)U_s,\qquad
 z_1^0=U_1+\tau U_0+p_1(\tau)U_s,
 \label{eq:cc-critical-columns}
\end{equation}
while the final column carries at most finite logarithmic powers consistent
with weight $-1$. Because $\mathfrak b(U_s,U_s)=0$, the only remaining trace
terms of weight $1$ are strong/weak pairs with $O(h)$ coefficients in
$\mathcal M(h)$, and all other terms have weight at most $0$ with error
$O(L_h^m)$ in \eqref{eq:cc-trace-estimate}, giving
\begin{equation}
 S(h)=O(L_h^m)=o(h^{-1}).
 \label{eq:cc-critical-trace}
\end{equation}

To evaluate the fixed outer Gram matrix at $d=1/2$, put $W_0=U_s\wedge U_0$
and $W_1=U_s\wedge U_1$, so the top exterior columns in
\eqref{eq:cc-critical-columns} are $W_0$ and $W_1+\tau W_0$; we claim that
\begin{align}
 \mathfrak b_2(W_0,W_0)&=\mathfrak b_2(W_0,W_1)=0,\notag\\
 \mathfrak b_2(W_1,W_1)&=-\frac14
          U(3/2)V(3/2)U(1/2)V(1/2)=:q_*.
 \label{eq:cc-critical-Gram}
\end{align}
To prove \eqref{eq:cc-critical-Gram}, work directly on the outer equation at
$e=1$ with $d=1/2-\eta$ ($\eta>0$), and let $A_\eta,B_\eta$ be the
canonical bivectors of weights $1$ and $1-2\eta$. Writing
$A^{\langle2\rangle}(t,\eta)=\sum_{j\ge0}A_j(\eta)t^j$ for the balanced
exterior coefficient, the Frobenius recurrence for either exponent
$\gamma\in\{1,1-2\eta\}$ is
\[
 f_n=((\gamma+n)\Id-A_0(\eta))^{-1}\sum_{j=1}^n A_j(\eta)f_{n-j},
\]
where the inverse has norm $O(1/n)$ uniformly for small $\eta$ and $n\ge1$.
Inside a common coefficient disk $|t|\le r<R$, uniform boundedness of
$\sum_{j\ge1}\|A_j(\eta)\|R^j$ gives uniform bounds on $\|f_n(\eta)\|R^n$
by induction (absorbing finitely many initial terms after $O(1/n)$ dominates
the sum), so both series converge uniformly on $|t|\le r$ and depend
analytically on $\eta$, a property preserved by regular propagation to $\pi$.
Since $A_\eta,B_\eta\to W_0$ with leading weak eigenvectors differing by
$2\eta v_1$ and exponents differing by $2\eta$, we obtain
\begin{equation}
 \frac{A_\eta-B_\eta}{2\eta}\longrightarrow W_1
 \quad\hbox{up to a constant multiple of }W_0,
 \label{eq:cc-critical-difference-quotient}
\end{equation}
so both the leading generalized vector and $W_0\log t$ have coefficient one,
and the limit solves the homogeneous critical exterior equation (as $A_\eta$
and $B_\eta$ solve the same parameter-dependent equation and agree at
$\eta=0$, no parameter derivative enters). By the null plane and outer
formulas,
\begin{align*}
 \mathfrak b_2(A_\eta,A_\eta)
   &=\mathfrak b_2(A_\eta,B_\eta)=0,\\
 \mathfrak b_2(B_\eta,B_\eta)
   &=-4R(1-2\eta)^2
       U(3/2-\eta)V(3/2-\eta)U(1/2-\eta)V(1/2-\eta),
\end{align*}
and since $R(1-2\eta)=\eta/2+O(\eta^2)$, dividing by $4\eta^2$ establishes
\eqref{eq:cc-critical-Gram} (regardless of any $W_0$ shift in
\eqref{eq:cc-critical-difference-quotient}). Note that this computation uses
only fixed outer solutions, taking no limit of a finite-$h$ asymptotic
formula in $\eta$.

In the top exterior basis $(W_0,W_1)$, the Gram matrix is therefore
$Q=\diag(0,q_*)$ while the induced Jordan operator $N_c$ sends $W_1\mapsto W_0$
and $W_0\mapsto 0$, satisfying $QN_c=N_c^TQ=0$. Every $\tau$ term, including
the fixed $\log\delta$ shift, thus drops out of the top quadratic pairing,
and since all other exterior pairs have total weight at most $1$ while the
error in \eqref{eq:cc-exterior-estimate} is $O(L_h^m)$, only the strong
growing row $\ell_s=\ell_{s,1}$ and the weak logarithmic row $\ell_1$ of
Lemma~\ref{lem:cc-inner-face} contribute at order $h^{-2}$. Their initial
contractions are $\ell_s C_{\rm init}(0)\ell_s^T=-2n(1)d(1)$ and
$\ell_1 C_{\rm init}(0)\ell_1^T=8\rho_n\rho_d$ (with zero cross contraction),
so Lemma~\ref{lem:inner} and Proposition~\ref{prop:outer} give
\begin{align}
 h^2P(h)
 &\longrightarrow q_*[-2n(1)d(1)][8\rho_n\rho_d]\notag\\
 &=4n(1)d(1)\rho_n\rho_d
                    U(3/2)V(3/2)U(1/2)V(1/2)
   =-\frac{128}{3\pi^4},
 \label{eq:cc-critical-product}
\end{align}
using $\rho_n\rho_d=-1/(4\pi)$, $U(1/2)V(1/2)=1/\pi$, and
$4n(1)d(1)U(3/2)V(3/2)=G(1)=512/(3\pi^2)$. Here the descending strong
gap-two resonance affects only the negative strong row in
\eqref{eq:cc-Czero}, and the repeated weak root is retained explicitly
through its logarithmic row.

\subsection{The common coefficient and the reciprocal-pair sums}

On both open intervals, Gamma duplication and the shift identity simplify the
product coefficient $G(d+1/2)G(d-1/2)R(2d)^2$ to
\begin{equation}
 K(d)=32^{2d}
       \left[\frac{\Gamma(d+1/2)}{\Gamma(d)}\right]^8
       \left[\frac{d-3/2}{d^2(d+3/2)}\right]^2
       \frac{d-1}{d+1},
 \label{eq:cc-common-K}
\end{equation}
whose value at $d=1/2$ matches $-128/(3\pi^4)$ in
\eqref{eq:cc-critical-product} (an algebraic consistency check rather than the
proof of critical matching). Thus for every fixed $d>0$ with
$d\notin\{1,3/2\}$, we have established $S=o(h^{-2d})$ and
$P=K(d)h^{-4d}(1+o(1))$, whence Lemma~\ref{lem:reflection} gives
\begin{equation}
 t_\pm=\pm\sqrt{-K(d)}\,\eps^{-d}(1+o(1)).
 \label{eq:cc-pi-one-conclusion}
\end{equation}
For $0<d<1$, $K(d)<0$ makes the discriminant positive so $t_+,t_-$ are real
with opposite signs for small $h$, whereas for $d>1$ ($d\ne3/2$), $K(d)>0$
gives complex-conjugate stability parameters with opposite purely imaginary
leading terms; at $d=1/2$, \eqref{eq:cc-pi-one-conclusion} yields
$t_\pm=\pm\frac{8\sqrt6}{3\pi^2}\eps^{-1/2}(1+o(1))$, completing this part of
Theorem~\ref{thm:pi-one}.

\begin{remark}[Scope of the error bounds on the first outer zero curve]
The preceding estimates are pointwise in the parameter and retain an
unspecified power of $L_h$ wherever that suffices for the leading terms. Their sole analytic input is the convergent corner connection (with
$x$-evenness of the corner gauge yielding $O(h^2)$ outer corrections while
retaining $C(h)=C_0+O(h)$ in the inner factor) and Lemma~\ref{lem:cc-error}:
the global Gram cancellations come from the outer pairings rather than from
local resonance or any finite-$e$ decoupling.
\end{remark}

\section{Exact scalar factors and exceptional parameters}
\label{sec:exceptional}
\ifcomplexversion
On the second outer curve, the finite-$e$ characteristic polynomial factors
exactly into two scalar problems, while the transparent point on the first
curve admits a triangular reduction. We first prove the scalar asymptotics
required by these reductions and then establish the reductions in
Sections~\ref{subsec:pi-three-proof} and~\ref{subsec:pi-one-transparent-proof}
(these being special identities on the stated parameters rather than a
general scalar decomposition).
\fi

Throughout this section, $q_e(t)=1-e\cos t$ ($0\leq e<1$),
$h=\sqrt{\eps}=\sqrt{1-e}$, and $L=\log(1/\eps)$, with all limits taken at
fixed stiffness; Mart\'inez and Sam\`a \cite{MS2008} study the corresponding
scalar singular-limit family.

\subsection{A scalar matching lemma}

\begin{lemma}[Positive scalar exponent]\label{lem:scalar-positive-exceptional}
Let $\mu=(k^2-1/4)/2$ with $k>0$, put $p=1/2+k$, and fix $\omega\in\R$. Let
$N_h,D_h$ solve
\begin{equation}\label{eq:scalar-general-exceptional}
 w''=\left(\frac{\mu}{q_e(t)}-\omega^2\right)w,
 \qquad (N_h(0),N_h'(0))=(1,0),\quad
 (D_h(0),D_h'(0))=(0,1),
\end{equation}
and let $w_p$ be the solution of the limiting equation normalized by
$w_p(t)=t^p(1+O(t^2))$ at $t=0$. Then, locally in $C^1((0,\pi])$,
\begin{equation}\label{eq:scalar-positive-limit}
 h^p N_h\longrightarrow n(k)w_p,\qquad
 h^{p-1}D_h\longrightarrow d(k)w_p,
\end{equation}
where
\begin{align}\label{eq:scalar-inner-coeff-exceptional}
 n(k)&=\frac{2^{-p/2}\Gamma(1/2)\Gamma(k)}
 {\Gamma((p-1)/2)\Gamma((p+1)/2)},&
 d(k)&=\frac{2^{(1-p)/2}\Gamma(3/2)\Gamma(k)}
 {\Gamma(p/2)\Gamma(1+p/2)},
\end{align}
interpreting a zero reciprocal Gamma factor by continuity; the assertion is
an absolute normalized limit, including when $n(k)=0$.
\end{lemma}

\begin{proof}
Set $W_h(t)=\mu/(h^2+t^2/2)$. On $[0,\pi]$, we have $q_e(t)\asymp h^2+t^2$
and $|q_e(t)-h^2-t^2/2|\leq C(t^4+h^2t^2)$ uniformly for small $h$, so
$R_h(t)=\mu/q_e(t)-\omega^2-W_h(t)$ is uniformly bounded and converges
pointwise on $(0,\pi]$ to the bounded function
$R_0(t)=\mu/(1-\cos t)-2\mu/t^2-\omega^2$. In $x=t/h$, the comparison
equation $f''=\mu f/(1+x^2/2)$ has unit-data solutions
\[
 f_N(x)={}_2F_1\left(-\frac p2,\frac{p-1}2;\frac12;-\frac{x^2}2\right),
 \quad
 f_D(x)=x\,{}_2F_1\left(\frac{1-p}2,\frac p2;\frac32;-\frac{x^2}2\right),
\]
whose $x^p$ coefficients are given by \eqref{eq:scalar-inner-coeff-exceptional}
via the Gauss connection formula (including at resonant positive $k$, since
any subleading $x^{1-p}\log x$ is $o(x^p)$), yielding $x^{-p}f_N(x)\to n(k)$
and $x^{-p}f_D(x)\to d(k)$ together with differentiated expansions.

To bound the causal comparison Green kernel uniformly, substitute
$x^{1-p}\sum_{j\geq0}a_jx^{-2j}$ to obtain a recessive solution
$g(x)=x^{1-p}(1+O(x^{-2}))$ (the indicial denominator $2j(2j+2p-1)$ being
strictly positive and quadratic in $j$, giving a convergent majorant for large
$x$), and take $f(x)=g(x)\int^x g(u)^{-2}\,\dd u=O(x^p)$ by reduction of
order (since $2p-1=2k>0$, any resonant logarithm is lower order). Extending
both across finite intervals with nonzero constant Wronskian bounds the
Green kernel by $C(1+x)^p(1+y)^{1-p}$ for $0\leq y\leq x$ (using
$(y/x)^{2p-1}\leq1$ for $x\geq y\geq1$), which rescales to
\begin{equation}\label{eq:scalar-green-bound-exceptional}
 |K_h(t,s)|\leq C(h+t)^p(h+s)^{1-p},\qquad 0\leq s\leq t\leq\pi.
\end{equation}
Since the free terms obey $|h^pf_N(t/h)|+|h^pf_D(t/h)|\leq C(h+t)^p$,
putting $u_h=h^pN_h$ and $v_h=h^{p-1}D_h$ in variation of constants gives
\[
 u_h=h^pf_N(t/h)+\int_0^tK_h(t,s)R_h(s)u_h(s)\,\dd s
\]
(and similarly for $v_h$ with free term $h^pf_D(t/h)$); dividing by
$(h+t)^p$ reduces \eqref{eq:scalar-green-bound-exceptional} to the integrable
weight $C(h+s)$, so Gronwall's inequality yields
\begin{equation}\label{eq:scalar-normalized-bound-exceptional}
 |u_h(t)|+|v_h(t)|\leq C(h+t)^p.
\end{equation}

On compact subintervals of $(0,\pi]$, the equations and
\eqref{eq:scalar-normalized-bound-exceptional} provide $C^1$ compactness
(bounding first derivatives via an interior estimate, one-sided at $\pi$).
For fixed $t\geq s>0$, continuous dependence for the comparison initial-value
problem at $s$ gives
$K_h(t,s)\to K_0(t,s)=(t^ps^{1-p}-t^{1-p}s^p)/(2p-1)$, while the
contribution from $0\leq s\leq\delta<t$ to either Volterra equation is at
most $C(h+t)^p(h\delta+\delta^2)$ and vanishes as $h\to0$ followed by
$\delta\to0$. Every subsequential limit therefore solves
\[
 u=nt^p+\int_0^tK_0(t,s)R_0(s)u(s)\,\dd s,
 \qquad
 v=dt^p+\int_0^tK_0(t,s)R_0(s)v(s)\,\dd s,
\]
which have unique solutions in the class $|u(t)|+|v(t)|\leq Ct^p$ (dividing
the difference by $t^p$ leaves the integrable kernel $Cs$). Since the
solution with free term $t^p$ is $w_p$, convergence of the whole family and
\eqref{eq:scalar-positive-limit} follow.
\end{proof}

\subsection{The scalar factor with frequency one}

Consider
\begin{equation}\label{eq:scalar-frequency-one}
 w''=\left(\frac{\mu}{q_e}-1\right)w,
 \qquad \mu=\frac{k^2-1/4}{2},
\end{equation}
and denote its full-period trace by $T(k,e)$. For its physical half-period
matrix $F$, unit determinant and reflection with $R=\diag(1,-1)$ give
\begin{equation}\label{eq:scalar-reflection-exceptional}
 N^{\rm per}=RF^{-1}RF,
 \qquad T(k,e)=2+4N_h'(\pi)D_h(\pi)
\end{equation}
(equivalently, $N^{\rm per}=G^{-1}F^TGF$ with
$G=\left(\begin{smallmatrix}0&-1\\-1&0\end{smallmatrix}\right)$). At $e=1$,
setting $s=t/2$, the regular solution of \eqref{eq:scalar-frequency-one} is
\[
 w_p(t)=2^p\sin^p s\,
 {}_2F_1\left(p-2,p+2;p+\frac12;\frac{1-\cos s}{2}\right),
\]
satisfying $w_{p,ss}+[4-p(p-1)\csc^2s]w_p=0$ and $w_p(t)\sim t^p$, so
Gauss's second summation formula (applied to $w_p$ and $w_p'$) yields
\begin{align}\label{eq:frequency-one-midpoint}
 U_2(p)=w_p(\pi)
 &=\frac{2^p\sqrt\pi\,\Gamma(p+1/2)}
 {\Gamma((p-1)/2)\Gamma((p+3)/2)},\\
 V_2(p)=w_p'(\pi)
 &=\frac{2^p\sqrt\pi\,\Gamma(p+1/2)}
 {\Gamma((p-2)/2)\Gamma((p+2)/2)}.
\end{align}
For $k>0$, Lemma~\ref{lem:scalar-positive-exceptional} and
\eqref{eq:scalar-reflection-exceptional} imply
$h^{2k}T(k,e)\to 4n(k)d(k)U_2(p)V_2(p)=C(k)$, where Gamma recurrence and
duplication (or $U_2(p)/U(p)=(p-1)/(p+1)$ and $V_2(p)/V(p)=(p-2)/p$ together
with Proposition~\ref{prop:outer} and \eqref{eq:G}) simplify the product to
\begin{equation}\label{eq:scalar-C-exceptional}
 C(k)=32^k k^2\left[\frac{\Gamma(k)}{\Gamma(k+1/2)}\right]^4
 \frac{(k-1/2)^2(k-3/2)}{(k+1/2)^2(k+3/2)}.
\end{equation}
Because this Gamma product has no further zeros for $k>0$, we obtain
$T(k,e)=C(k)\eps^{-k}(1+o(1))$ for $k\notin\{1/2,3/2\}$. At $k=1/2$, $\mu=0$
and $w''=-w$ has identity period matrix; at $k=3/2$, $\mu=1$ and $w=q_e$
is a nonzero periodic solution (since $q_e''=1-q_e$), forcing both
multipliers to equal $1$ and $T(k,e)=2$ identically (without claiming
semisimplicity).

\begin{lemma}[The critical scalar trace]\label{lem:scalar-critical-exceptional}
For $k=0$ in \eqref{eq:scalar-frequency-one},
\[
 T(0,e)=-\frac{L^2}{\pi^2}(1+o(1)).
\]
\end{lemma}

\begin{proof}
Write $r(t)=\sqrt{q_e(t)}$, set $\tau(t)=\int_0^t r(u)^{-1}\,\dd u$, and put
$\mathcal T=\tau(\pi)$ and $c=1/\sqrt2$. The centered state
$Z=(r^{-1/2}w,r^{1/2}w')^T$ solves $\dd Z/\dd\tau=H_eZ$ with
\[
 H_e=\begin{pmatrix}-r_t/2&1\\-1/8-r^2&r_t/2\end{pmatrix},\qquad
 N=\begin{pmatrix}-c/2&1\\-1/8&c/2\end{pmatrix},
\]
where $N^2=0$ and $N\ne0$. From $|q_e-h^2-t^2/2|\leq C(t^4+h^2t^2)$ we have
$|r(t)^{-1}-(h^2+t^2/2)^{-1/2}|\leq Ct$, so integration gives
$c\mathcal T=\log(1/h)+O(1)$. Moreover, $0\leq r_t\leq c$,
$c^2-r_t^2=\tfrac14(r^2+(1-e^2)/r^2)$, and
$\int_0^{\mathcal T}(c-r_t)\,\dd\tau=c\mathcal T-\log(r(\pi)/h)=O(1)$;
integrating $\dd\log r/\dd\tau=r_t$ from either endpoint yields
$r\geq C^{-1}he^{c\tau}$ and $r\leq Ce^{-c(\mathcal T-\tau)}$, whence
($1-e^2\leq 2h^2$)
\begin{equation}\label{eq:critical-end-bound-exceptional}
 \|H_e(\tau)-N\|\leq
 C\left(e^{-2c\tau}+e^{-2c(\mathcal T-\tau)}\right).
\end{equation}

Let $\mathcal F_e(b,a)$ denote centered transfer, and define
$m=\mathcal T/2$, $I_e=e^{-Nm}\mathcal F_e(m,0)$, and
$O_e=\mathcal F_e(\mathcal T,m)e^{-Nm}$. Conjugating by
$e^{\pm N\tau}=\Id\pm N\tau$ costs at most $C(1+\tau)^2$, so on $[0,m]$ the
first term in \eqref{eq:critical-end-bound-exceptional} is integrably
dominated after conjugation while the second has integral
$O(\mathcal T^2e^{-c\mathcal T})=o(1)$. Since on compact inner
$\tau$-intervals the coefficients converge to those for $t=hx$ and
$\tau=\sqrt2\operatorname{arsinh}(x/\sqrt2)$, Gronwall's inequality gives
$I_e\to I_{\rm in}$, and the symmetric argument from the other endpoint with
$\rho=\mathcal T-\tau$ gives $O_e\to O_{\rm out}$ (constructing both limiting
wave matrices simultaneously). Hence
\[
 \mathcal F_e(\mathcal T,0)=O_e(\Id+\mathcal T N)I_e,\qquad
 \mathcal T^{-1}\mathcal F_e(\mathcal T,0)\longrightarrow O_{\rm out}NI_{\rm in}.
\]

By the repeated-exponent continuation of $f_N,f_D$ from
Lemma~\ref{lem:scalar-positive-exceptional},
\[
 f_N(x)=x^{1/2}\{n_{\log}\log x+O(1)\},\qquad
 f_D(x)=x^{1/2}\{d_{\log}\log x+O(1)\}
\]
with differentiated expansions, where $n_{\log}$ and $d_{\log}$ equal twice
the residues at $k=0$ of \eqref{eq:scalar-inner-coeff-exceptional} and
satisfy $n_{\log}d_{\log}=-1/\pi$ (a calculation on the fixed limiting inner
equation, involving no parameter exchange with finite-$h$ asymptotics). Setting
$v_*=(1,c/2)^T$ and $Q=\diag(2^{-1/4},2^{1/4})$, the relation
$x\sim e^{c\tau}/\sqrt2$ gives $NI_{\rm in}=c\,2^{1/4}v_*(n_{\log},d_{\log})$,
whereas the regular outer solution $w_{1/2}\sim t^{1/2}$ has limiting
centered state $2^{1/4}v_*$ (as $r_0(t)\sim t/\sqrt2$) and satisfies
$O_{\rm out}v_*=2^{-1/4}Q(U_2(1/2),V_2(1/2))^T$. Putting $\ell=\log(1/h)$,
we obtain
\[
 \ell^{-1}\mathcal F_e(\mathcal T,0)\longrightarrow
 Q\bigl(U_2(1/2),V_2(1/2)\bigr)^T(n_{\log},d_{\log}).
\]
Because $\diag(r^{-1/2},r^{1/2})$ preserves $G$ and
\eqref{eq:frequency-one-midpoint} with Gamma reflection gives
$U_2(1/2)V_2(1/2)=1/\pi$, the reflected quadratic contraction yields
$T(0,e)/\ell^2\to(-2/\pi)(2/\pi)=-4/\pi^2$, and $L=2\ell$ completes the
proof.
\end{proof}

\ifcomplexversion
This scalar critical calculation also clarifies the contrast with
$\mathcal P_1$: here the rescaled half-period transfer has a nonzero rank-one
limit with nonzero reflected quadratic pairing, producing a logarithmic
square in the trace, whereas at the weak critical point of $\mathcal P_1$
the top exterior pairing annihilates $W_0=N_cW_1$, so the logarithmic term drops out.
\fi
\subsection{The second parabola: exact finite-eccentricity factors}
\label{subsec:pi-three-proof}

To prove Theorem~\ref{thm:pi-three}, fix $v\geq0$ (distinct from the
first-parabola parameter $d$) and set $a=(v+1)(v+2)/2$, $b=(v-1)(v-2)/2$,
and $\mu_\pm=v(v\pm1)/2$. Whenever $u_\pm''=(\mu_\pm/q_e-1)u_\pm$, the
two maps
\begin{align}\label{eq:pi-three-maps-exceptional}
 Y^{(+)}&=\binom{v q_e'u_++2q_eu_+'}{(v+2)q_eu_+},&
 Y^{(-)}&=\binom{(v-2)q_eu_-}{-v q_e'u_-+2q_eu_-'}
\end{align}
produce solutions of the four-dimensional system: for $Y^{(+)}$, using
$q_e''=1-q_e$, $(v+2)\mu_+=av$, and $\mu_++1-2v=b$ gives
$(Y_1^{(+)})'=(v+2)[(v-q_e)u_++q_e'u_+']$,
$(Y_2^{(+)})'=(v+2)[q_e'u_++q_eu_+']$, and hence
$(Y_1^{(+)})''+2(Y_2^{(+)})'=(a/q_e)Y_1^{(+)}$ and
$(Y_2^{(+)})''-2(Y_1^{(+)})'=(b/q_e)Y_2^{(+)}$, while replacing $v$ by $-v$
and applying $(Z_1,Z_2)\mapsto(-Z_2,Z_1)$ gives $Y^{(-)}$.

Let $\mathcal A_e(t)$ be the $2\pi$-periodic state map from
$(u_+,u_+',u_-,u_-')$ to $(Y,Y')$ defined by
\eqref{eq:pi-three-maps-exceptional}. Evaluating its rows at $t=0$ with
$g=1-e$,
\[
 \begin{pmatrix}
 0&2g&(v-2)g&0\\
 (v+2)g&0&0&2g\\
 (v+2)(v-g)&0&0&(v-2)g\\
 0&(v+2)g&(v-2)(v+g)&0
 \end{pmatrix},
\]
and using constancy of the intertwining determinant (as both source and target
generators are traceless) gives
\begin{equation}\label{eq:pi-three-determinant-exceptional}
 \det\mathcal A_e=-v^2(v^2-4)(1-e^2)^2.
\end{equation}
For $v\notin\{0,2\}$, $\mathcal A_e$ is an invertible periodic gauge, so
\begin{equation}\label{eq:pi-three-characteristic-exceptional}
 \det(z\Id-M_e)
 =(z^2-T_+(e,v)z+1)(z^2-T_-(e,v)z+1),
\end{equation}
where $T_\pm$ are the scalar traces for $\mu_\pm$. Because the fundamental
matrices depend analytically on $v$ at fixed $e<1$,
\eqref{eq:pi-three-characteristic-exceptional} extends by continuity to
$v=0,2$ even where \eqref{eq:pi-three-maps-exceptional} drops rank. Combining
\eqref{eq:scalar-C-exceptional}, \eqref{eq:pi-three-characteristic-exceptional},
the two transparent scalar cases, and Lemma~\ref{lem:scalar-critical-exceptional}
yields all stated traces $T_\pm$, including $t_1=t_2=2$ at $v=0,1$.

\subsection{The first-parabola transparent point}
\label{subsec:pi-one-transparent-proof}

At $d=1$ on $\mathcal P_1$, we have $(a,b)=(1,0)$. For $Y=(y_1,y_2)^T$,
the second equation yields the conserved quantity $C_*=y_2'-2y_1$, and the
system reduces to
\begin{equation}\label{eq:transparent-triangular-exceptional}
 y_1''=\left(\frac1{q_e}-4\right)y_1-2C_*,
 \qquad y_2'=2y_1+C_*.
\end{equation}
In the ordered state $(C_*,y_1,y_1',y_2)$, the generator is block lower
triangular with diagonal blocks $0$, the homogeneous scalar generator
$w''=(1/q_e-4)w$, and $0$. Since the inhomogeneous forcing in
\eqref{eq:transparent-triangular-exceptional} leaves the diagonal
characteristic factors unchanged, if $T_h$ denotes that scalar full-period
trace then
\begin{equation}\label{eq:transparent-characteristic-exceptional}
 \det(z\Id-M_e)=(z-1)^2(z^2-T_hz+1),
\end{equation}
so one reciprocal-pair trace is identically $2$ (without claiming
semisimplicity).

Let $N_h,D_h$ be the scalar unit-data solutions, so reflection gives
$T_h=2+4N_h'(\pi)D_h(\pi)$. Because $w_0'(\pi)=0$, the leading matched term of
$N_h'(\pi)$ vanishes at $p=2$, and we determine $N_h'(\pi)$ via a Wronskian identity. Applying the proof
of Lemma~\ref{lem:scalar-positive-exceptional} with $\mu=1$ and $\omega=2$
(where the comparison equation $w''=w/(h^2+t^2/2)$ has unit-data solutions
$A_h(t)=1+t^2/(2h^2)$ and $B_h(t)=A_h(t)\int_0^t A_h(u)^{-2}\,\dd u$) gives
both
\begin{equation}\label{eq:transparent-weight-exceptional}
 |h^2N_h(t)|+|hD_h(t)|\leq C(h+t)^2
\end{equation}
and the locally $C^1$ limits
\begin{equation}\label{eq:transparent-leading-exceptional}
 h^2N_h\longrightarrow\frac12w_0,
 \qquad hD_h\longrightarrow\frac\pi{4\sqrt2}w_0
\end{equation}
(using $h^2A_h\to t^2/2$ and $\int_0^\infty(1+x^2/2)^{-2}\,\dd x=\pi/(2\sqrt2)$),
where the normalized regular outer solution is
\[
 w_0(t)=\frac25(1-\cos t)(3\cos t+2),
 \quad w_0(t)=t^2+O(t^4),
 \quad w_0(\pi)=-\frac45,\quad w_0'(\pi)=0,
\]
whence $hD_h(\pi)\to-\pi/(5\sqrt2)$. Setting $V_h=1/q_e-4$ and
$V_0=1/(1-\cos t)-4$, differentiating the Wronskian gives
\[
 \frac{\dd}{\dd t}(w_0N_h'-w_0'N_h)
 =(V_h-V_0)w_0N_h
 =-\frac{h^2\cos t\,w_0N_h}{(1-\cos t)q_e},
\]
and integrating from $0$ to $\pi$ (where the Wronskian vanishes at $t=0$ and
$w_0'(\pi)=0$) yields the finite-$h$ identity
\begin{equation}\label{eq:transparent-wronskian-exceptional}
 w_0(\pi)N_h'(\pi)
 =-\int_0^\pi\frac{\cos t\,w_0(t)[h^2N_h(t)]}
 {(1-\cos t)q_e(t)}\,\dd t.
\end{equation}
Because $w_0/(1-\cos t)$ is bounded, $q_e\asymp h^2+t^2$, and
\eqref{eq:transparent-weight-exceptional} bounds the integrand by
$C(h+t)^2/(h^2+t^2)\leq2C$, dominated convergence and
\eqref{eq:transparent-leading-exceptional} give
\[
 w_0(\pi)N_h'(\pi)\longrightarrow-\frac12\int_0^\pi\frac{\cos t\,w_0(t)^2}{(1-\cos t)^2}\,\dd t
 =-\frac12\cdot\frac4{25}\int_0^\pi(9\cos^3t+12\cos^2t+4\cos t)\,\dd t
 =-\frac{12\pi}{25}.
\]
Thus $N_h'(\pi)\to3\pi/5$, whence
$hT_h\to 4(3\pi/5)(-\pi/(5\sqrt2))=-12\pi^2/(25\sqrt2)$, proving the $d=1$
case of Theorem~\ref{thm:pi-one}.

Finally, at $d=0$ ($\Lambda=0$), we have $Y'(t)=e^{-2Jt}Y'(0)$, so
$Y'(2\pi)=Y'(0)$ and $Y(2\pi)-Y(0)=\int_0^{2\pi}e^{-2Jt}\,\dd t\,Y'(0)=0$,
giving $M_e=\Id$ and $t_1=t_2=2$. At $d=3/2$, $(a,b)=(15/8,3/8)$ coincides
with the $\mathcal P_3$ point $v=1/2$, whose scalar rates are $1$ and $0$
with $C(1)=-512/(45\pi^2)$, yielding the two stability parameters
$-512\eps^{-1}/(45\pi^2)(1+o(1))$ and $-L^2/\pi^2(1+o(1))$ directly without
taking parameter limits of noncritical asymptotics.

\section{Geometry and physical applications}\label{sec:geometry}
\subsection{Connection zeros and physical families}
\label{subsec:zero-geometry}
A connection zero cancels a leading pairing and forces extraction at a lower
scale, though the replacement can still be a pure power law (for instance,
on $\mathcal P_1$ with $d>1/2$, $d\notin\{1,3/2\}$, the generic
$\eps^{-(d+1/2)}$ term vanishes and both parameters scale as $\eps^{-d}$);
logarithms, nonreal parameters, and boundedness are distinct outcomes rather
than definitions of degeneracy. Similarly, the tangencies to $a=-1/8$ or
$b=-1/8$ in \eqref{eq:zero-critical-squares} show that local criticality and
a global connection zero coincide only at isolated contacts, not along an
entire critical line.

Figure~\ref{fig:zero-curves} illustrates the replacement behavior of
Theorems~\ref{thm:pi-one}--\ref{thm:pi-three}: on $\mathcal P_1$, the
parameters have opposite real signs for $0<d<1$ and form a nonreal conjugate
pair for $d>1$ away from $d=3/2$ (with no leading logarithm at $d=1/2$); on
$\mathcal P_3$, the sign $\operatorname{sgn}(k-3/2)$ gives two negative
parameters for $0<v<1$, opposite signs for $1<v<2$, and two positive
parameters for $v>2$ (with critical law at $v=1/2$ and transparent points at
$v=0,1,2$).

In the normalization of \cite[\S6, Table~1; \S7]{MSS2006}, the two physical
three-body families are
\begin{align*}
 \text{Lagrange:}\quad &a+b=3,\quad
 a=\frac{3+\sqrt{9-\beta}}2,\quad
 b=\frac{3-\sqrt{9-\beta}}2,\quad 0<\beta\le9,\\
 \text{Euler:}\quad &a=3+2\eta,\quad b=-\eta,\quad0<\eta<7,
\end{align*}
where $\eta$ is the collinear mass parameter (not $\delta_{\rm MSS}$). On
Lagrange, $\beta=4ab=9-(a-b)^2$ gives $\Pi_1=6-\beta$ and $\Pi_3=-\beta$,
leaving $B_6=((3+\sqrt3)/2,(3-\sqrt3)/2)$ as the sole positive-mass
connection zero, where
\[
 \eps^{\sqrt3}t_\pm\longrightarrow\pm i\sqrt{K(\sqrt3)},\qquad
 \sqrt{K(\sqrt3)}\simeq11.30722024.
\]
At $\beta=6$, our leading trace pairing vanishes, in agreement with the
numerical evidence in \cite[\S7]{MSS2006}. The finite-eccentricity
classification in \cite{HWcurves} (building on the Riccati arcs of
\cite{Tschauner1971,BKV2020,WZ}) already gives the complex-saddle type near
collision, whereas the present calculation supplies the exact
$(1-e)^{-\sqrt3}$ divergence rate and explicit Gamma amplitude directly from
outer pairings.

On the open Euler mass interval, we have $ab=-(3+2\eta)\eta<0$ (for the
global Maslov-type index analysis of elliptic Euler orbits, see
\cite{ZL2017}). Translating
$t$ by $\pi$ turns $1-e\cos t$ into $1+e\cos t$ and conjugates the period
return, so the periodic parity law \cite[Theorem~A]{HWmultiplicity} implies
that the number of positive real multipliers greater than one (counted with
algebraic multiplicity) is odd for every $0\le e<1$; since symplectic
reciprocity bounds that count by two in four state dimensions, exactly one
pair satisfies $t_j>2$, including at periodic resonances. Moreover,
$\Pi_1=9\eta^2+17\eta+6>0$ and $\Pi_3=9\eta(1+\eta)>0$ show that no
positive-mass Euler point lies on either zero curve. This also gives
$E_1=D=-2\Pi U(p)V(p)/c_a(p)^2\ne0$ at $E_c$: the strong rate is simple and
its midpoint column is regular there. Moreover, the common endpoint
$E_0=L_0=(3,0)$ is transparent ($t_1=t_2=2$), $L_9=(3/2,3/2)$ has $\Pi=27\ne0$
(with $t_1=t_2$ by equal stiffness, since $\Pi(a,a)=36a(a-1)$ vanishes only
at $O$ and $T_3$), and the far Euler endpoint $E_7=(17,-7)$ lies in the
mixed sector off both curves (note that $E_0=L_0$ and $E_7$ are excluded
mass-boundary limits whose limiting laws assert no uniformity in the mass
parameter).

\subsection{The leading-sign parameter diagram}
The shaded backgrounds in Figure~\ref{fig:zero-curves} indicate fixed-parameter
near-collision behavior. In the generic real-rate region
$\mathcal R=\{a,b>-1/8,\ ab\ne0,\ \Pi(a,b)\ne0\}$, both $t_j$ are real and
diverge (giving type HH for $e>e_0(a,b)$), with leading coefficients
(temporarily ordering $a\ge b$) given via Proposition~\ref{prop:outer} by
\[
 C_s=\frac{G(k_s)\Pi}{c_a(p)^2},\qquad
 C_w=\frac{G(k_w)\Pi}{c_b(r)^2},\qquad
 \operatorname{sgn}C_s=\operatorname{sgn}(a\Pi),\quad
 \operatorname{sgn}C_w=\operatorname{sgn}(b\Pi),
\]
where the denominators are nonzero in $\mathcal R$ and the diagonal is
covered by Proposition~\ref{prop:diagonal}. In the mixed-rate region
$\mathcal M=\{\min(a,b)<-1/8<\max(a,b),\ \max(a,b)\ne0\}$, $t_s$ diverges
while $t_w$ stays bounded and oscillates with $L=\log(1/\eps)$; setting
$u=\operatorname{csch}^2(\pi\sigma)>0$, its leading expression has range
$[-2-4u,2]$, and the absolute $o(1)$ error preserves intervals where
$t_w<-2$ (type HH) and $-2<t_w<2$ (type HE) arbitrarily close to collision
(with boundary phases $t_w=\pm2$ requiring further analysis, and the asymptotic
formula alone not implying an exact finite-$e$ upper bound of $2$; a nonreal conjugate pair of
stability parameters instead yields a complex hyperbolic quartet).

No uniform eccentricity threshold is asserted across either background: for
instance, at any sufficiently large fixed $e<1$, continuity produces an
interval around $\beta=6$ with nonreal Lagrange pair sums even though every
fixed $\beta\ne6$ eventually has real divergent pair sums. The hatched
region $\mathcal U=\{a,b\le-1/8\}$ lies outside the generic classification
apart from the diagonal critical point, and the axes, critical lines, and
colored zero curves are excluded from the background formulas. Finally,
reflection across $a=b$ preserves the unordered pair $\{t_1,t_2\}$ (so equal
stiffness is not a separate zero curve), and Table~\ref{tab:map-symbols}
summarizes the regional and spectral labels.

\begin{landscape}
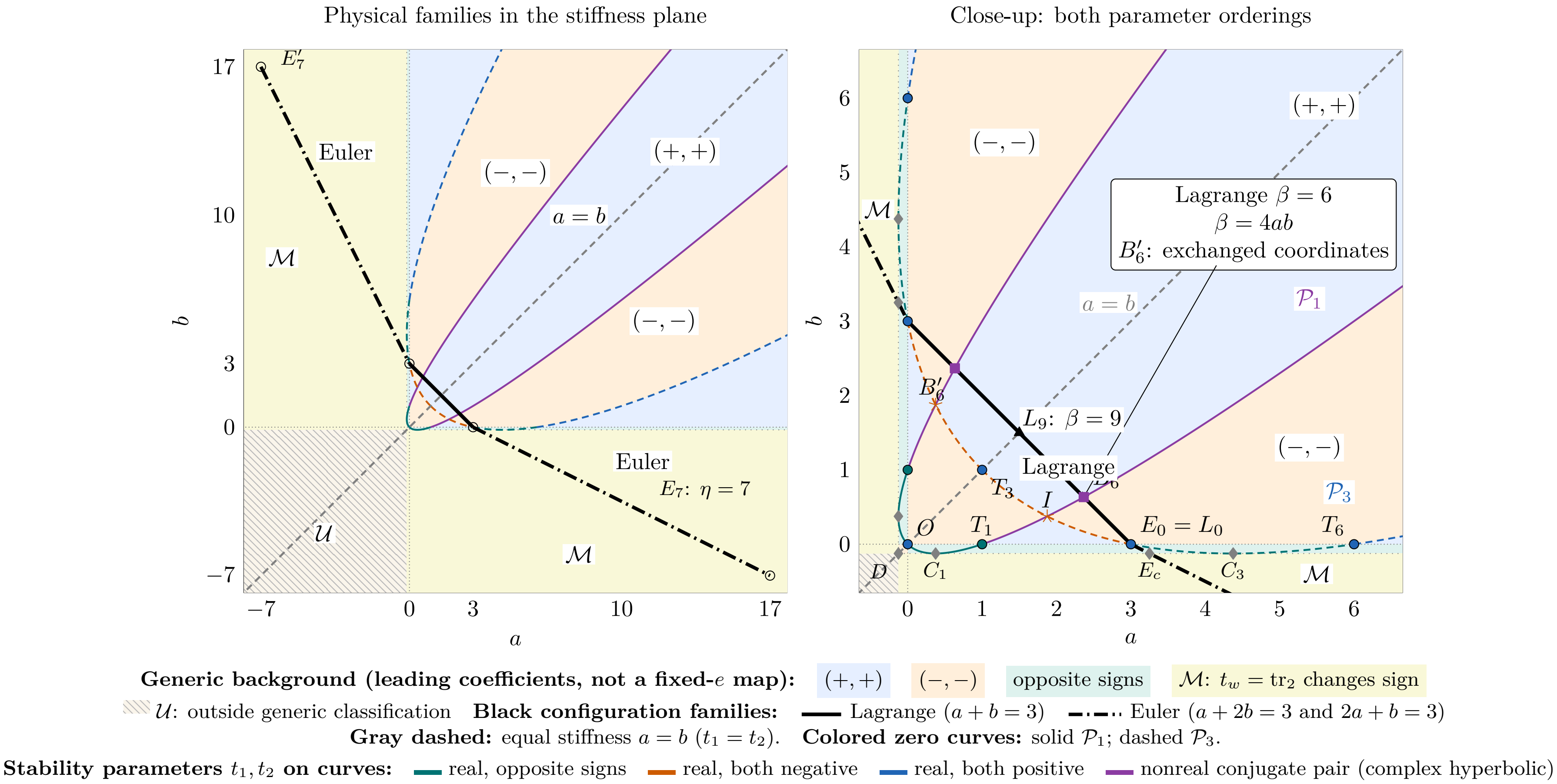
\begin{figure}[p]
\centering
\definecolor{fregionreal}{RGB}{230,239,255}
\definecolor{fregionnegative}{RGB}{255,239,219}
\definecolor{fregionopposite}{RGB}{222,242,238}
\definecolor{fregionmixed}{RGB}{249,248,216}
\definecolor{fregionduplicate}{RGB}{239,239,239}
\definecolor{fregionunknown}{RGB}{250,245,235}
\definecolor{fopposite}{RGB}{0,115,115}
\definecolor{fnegative}{RGB}{205,91,0}
\definecolor{fpositive}{RGB}{32,101,181}
\definecolor{fcomplex}{RGB}{139,60,162}
\pgfplotsset{
 fbase/.style={thick,no marks,samples=201},
 fopp/.style={fbase,color=fopposite},
 fneg/.style={fbase,color=fnegative,densely dashed},
 fpos/.style={fbase,color=fpositive,densely dashed},
 fcpx/.style={fbase,color=fcomplex},
}
\newcommand{\fregions}{%
 \path[fill=fregionunknown,draw=none] (axis cs:-40,-40) rectangle (axis cs:-.125,-.125);
 \path[pattern=north east lines,pattern color=gray!55] (axis cs:-40,-40) rectangle (axis cs:-.125,-.125);
 \path[fill=fregionreal,draw=none] (axis cs:-.125,-.125) rectangle (axis cs:30,30);
 \begin{scope}
 \clip (axis cs:0,0) -- (axis cs:30,0) -- (axis cs:30,30) -- cycle;
 \path[fill=fregionnegative,draw=none,even odd rule]
 plot[variable=\t,domain=0:30,samples=301] (axis cs:\t,{\t+.5-.5*sqrt(8*\t+1)}) --
 plot[variable=\t,domain=30:0,samples=301] (axis cs:\t,{\t+4.5-1.5*sqrt(8*\t+1)}) -- cycle;
 \end{scope}
 \begin{scope}
 \clip (axis cs:0,0) -- (axis cs:0,30) -- (axis cs:30,30) -- cycle;
 \path[fill=fregionnegative,draw=none,even odd rule]
 plot[variable=\t,domain=0:30,samples=301] (axis cs:{\t+.5-.5*sqrt(8*\t+1)},\t) --
 plot[variable=\t,domain=30:0,samples=301] (axis cs:{\t+4.5-1.5*sqrt(8*\t+1)},\t) -- cycle;
 \end{scope}
 \path[fill=fregionnegative,draw=none] (axis cs:-.125,-.125) rectangle (axis cs:0,0);
 \path[fill=fregionopposite,draw=none] (axis cs:0,-.125) rectangle (axis cs:30,0);
 \path[fill=fregionopposite,draw=none] (axis cs:-.125,0) rectangle (axis cs:0,30);
 \path[fill=fregionmixed,draw=none] (axis cs:-.125,-30) rectangle (axis cs:30,-.125);
 \path[fill=fregionmixed,draw=none] (axis cs:-30,-.125) rectangle (axis cs:-.125,30);
 \draw[gray,dotted] (axis cs:-.125,-.125) -- (axis cs:30,-.125);
 \draw[gray,dotted] (axis cs:-.125,-.125) -- (axis cs:-.125,30);
 \draw[gray,densely dotted] (axis cs:0,-30) -- (axis cs:0,30);
 \draw[gray,densely dotted] (axis cs:-30,0) -- (axis cs:30,0);
}
\newcommand{\fcurves}{%
 \addplot[fopp,domain=0:1] ({x*(x+1)/2},{x*(x-1)/2});
 \addplot[fcpx,domain=1:6] ({x*(x+1)/2},{x*(x-1)/2});
 \addplot[fneg,domain=0:1] ({(x+1)*(x+2)/2},{(x-1)*(x-2)/2});
 \addplot[fopp,densely dashed,domain=1:2] ({(x+1)*(x+2)/2},{(x-1)*(x-2)/2});
 \addplot[fpos,domain=2:6] ({(x+1)*(x+2)/2},{(x-1)*(x-2)/2});
 \addplot[fopp,domain=0:1] ({x*(x-1)/2},{x*(x+1)/2});
 \addplot[fcpx,domain=1:6] ({x*(x-1)/2},{x*(x+1)/2});
 \addplot[fneg,domain=0:1] ({(x-1)*(x-2)/2},{(x+1)*(x+2)/2});
 \addplot[fopp,densely dashed,domain=1:2] ({(x-1)*(x-2)/2},{(x+1)*(x+2)/2});
 \addplot[fpos,domain=2:6] ({(x-1)*(x-2)/2},{(x+1)*(x+2)/2});
 \addplot[gray,line width=.9pt,densely dashed,domain=-30:30] {x};
 \addplot[black,line width=1.6pt,domain=0:3] {3-x};
 \addplot[black,line width=1.5pt,dash pattern=on 6pt off 2pt on 1pt off 2pt,domain=3:17] {(3-x)/2};
 \addplot[black,line width=1.5pt,dash pattern=on 6pt off 2pt on 1pt off 2pt,domain=-7:0] {3-2*x};
}
\begin{tikzpicture}
\begin{groupplot}[
 group style={group size=2 by 1,horizontal sep=1.1cm},
 width=.405\linewidth,height=.405\linewidth,axis equal image,
 xlabel={$a$},ylabel={$b$},
 tick label style={font=\small},label style={font=\small},
 title style={font=\small},
 grid=major,grid style={gray!15},clip=true,
 every axis plot/.append style={line join=round},
]
\nextgroupplot[title={Physical families in the stiffness plane},xmin=-7.8,xmax=17.8,ymin=-7.8,ymax=17.8,
 xtick={-7,0,3,10,17},ytick={-7,0,3,10,17}]
\fregions
\fcurves
\node[font=\small,fill=white,inner sep=1pt] at (axis cs:13,13) {$(+,+)$};
\node[font=\small,fill=white,inner sep=1pt] at (axis cs:12,5) {$(-,-)$};
\node[font=\small,fill=white,inner sep=1pt] at (axis cs:5,12) {$(-,-)$};
\node[font=\small,fill=white,inner sep=1pt] at (axis cs:8,-6) {$\mathcal M$};
\node[font=\small,fill=white,inner sep=1pt] at (axis cs:-6,8) {$\mathcal M$};
\node[font=\small,fill=white,inner sep=1pt] at (axis cs:-4,-5) {$\mathcal U$};
\addplot[only marks,mark=o,mark size=2pt,color=black] coordinates {(3,0) (0,3) (17,-7) (-7,17)};
\node[font=\small,fill=white,inner sep=1pt] at (axis cs:11,-1.6) {Euler};
\node[font=\small,fill=white,inner sep=1pt] at (axis cs:-3,13) {Euler};
\node[font=\small,fill=white,inner sep=1pt] at (axis cs:8,10) {$a=b$};
\node[font=\footnotesize,anchor=south east] at (axis cs:16.5,-3.8) {$E_7$: $\eta=7$};
\node[font=\footnotesize,anchor=south west] at (axis cs:-6.5,16.5) {$E_7'$};
\nextgroupplot[title={Close-up: both parameter orderings},xmin=-.65,xmax=6.65,ymin=-.65,ymax=6.65,
 xtick={0,1,2,3,4,5,6},ytick={0,1,2,3,4,5,6}]
\fregions
\fcurves
\node[font=\small,fill=white,inner sep=1pt] at (axis cs:5.6,5.9) {$(+,+)$};
\node[font=\small,fill=white,inner sep=1pt] at (axis cs:5.4,1.3) {$(-,-)$};
\node[font=\small,fill=white,inner sep=1pt] at (axis cs:1.3,5.4) {$(-,-)$};
\node[font=\small,fill=white,inner sep=1pt] at (axis cs:5.5,-.4) {$\mathcal M$};
\node[font=\small,fill=white,inner sep=1pt] at (axis cs:-.4,4.5) {$\mathcal M$};
\node[font=\footnotesize,anchor=north east] at (axis cs:-.15,-.15) {$D$};
\addplot[only marks,mark=*,mark size=2pt,color=fpositive,mark options={draw=black}]
 coordinates {(0,0) (1,1) (3,0) (0,3) (6,0) (0,6)};
\addplot[only marks,mark=*,mark size=2pt,color=fopposite,mark options={draw=black}]
 coordinates {(1,0) (0,1)};
\addplot[only marks,mark=star,mark size=3pt,color=fnegative]
 coordinates {(1.875,.375) (.375,1.875)};
\addplot[only marks,mark=diamond*,mark size=2.5pt,color=gray]
 coordinates {(-.125,-.125) (.375,-.125) (3.25,-.125) (4.375,-.125) (-.125,.375) (-.125,3.25) (-.125,4.375)};
\addplot[only marks,mark=square*,mark size=2pt,color=fcomplex]
 coordinates {(2.366025403784439,.6339745962155614) (.6339745962155614,2.366025403784439)};
\addplot[only marks,mark=triangle*,mark size=2.5pt,color=black] coordinates {(1.5,1.5)};
\node[font=\small,anchor=south west] at (axis cs:0,0) {$O$};
\node[font=\small,anchor=south] at (axis cs:1,0) {$T_1$};
\node[font=\small,anchor=north west] at (axis cs:1,1) {$T_3$};
\node[font=\small,anchor=south west] at (axis cs:3,0) {$E_0=L_0$};
\node[font=\small,anchor=south east] at (axis cs:6,0) {$T_6$};
\node[font=\small,anchor=south] at (axis cs:1.875,.375) {$I$};
\node[font=\small,anchor=south west] at (axis cs:2.3660254,.6339746) {$B_6$};
\node[font=\small,anchor=north east] at (axis cs:.6339746,2.3660254) {$B_6'$};
\node[font=\small,align=center,draw=black,fill=white,inner sep=3pt,rounded corners=2pt] at (axis cs:4.65,4.3)
 {Lagrange $\beta=6$\\$\beta=4ab$\\$B_6'$: exchanged coordinates};
\draw[black,->] (axis cs:4.15,3.75) -- (axis cs:2.3660254,.6339746);
\node[font=\small,anchor=south west,fill=white,inner sep=1pt] at (axis cs:1.5,1.5) {$L_9$: $\beta=9$};
\node[font=\footnotesize,anchor=north] at (axis cs:.375,-.125) {$C_1$};
\node[font=\footnotesize,anchor=north] at (axis cs:4.375,-.125) {$C_3$};
\node[font=\footnotesize,anchor=north] at (axis cs:3.25,-.125) {$E_c$};
\node[font=\small,text=gray,fill=white,inner sep=1pt] at (axis cs:2.7,3.25) {$a=b$};
\node[font=\small,anchor=south west,fill=white,inner sep=1pt] at (axis cs:1.5,.85) {Lagrange};
\node[font=\small,text=fcomplex,fill=white,inner sep=1pt] at (axis cs:5.4,3.3) {$\mathcal P_1$};
\node[font=\small,text=fpositive,fill=white,inner sep=1pt] at (axis cs:5.8,.7) {$\mathcal P_3$};

\end{groupplot}
\end{tikzpicture}

\smallskip
{\footnotesize
\textbf{Generic background (leading coefficients, not a fixed-$e$ map):}\quad
\colorbox{fregionreal}{$(+,+)$}\quad
\colorbox{fregionnegative}{$(-,-)$}\quad
\colorbox{fregionopposite}{opposite signs}\quad
\colorbox{fregionmixed}{$\mathcal M$: $t_w=\mathrm{tr}_2$ changes sign}\par
\tikz[baseline=-.5ex]{\fill[fregionunknown] (0,0) rectangle (.4,.2);\fill[pattern=north east lines,pattern color=gray!55] (0,0) rectangle (.4,.2);}
$\mathcal U$: outside generic classification\quad
\textbf{Black configuration families:}\quad
\tikz[baseline=-.4ex]{\draw[black,line width=1.6pt] (0,0)--(.6,0);} Lagrange ($a+b=3$)\quad
\tikz[baseline=-.4ex]{\draw[black,line width=1.5pt,dash pattern=on 6pt off 2pt on 1pt off 2pt] (0,0)--(.8,0);} Euler ($a+2b=3$ and $2a+b=3$)\par
\textbf{Gray dashed:} equal stiffness $a=b$ ($t_1=t_2$).\quad
\textbf{Colored zero curves:} solid $\mathcal P_1$; dashed $\mathcal P_3$.\par
\textbf{Stability parameters $t_1,t_2$ on curves:}\quad
\textcolor{fopposite}{\rule{12pt}{2pt}} real, opposite signs\quad
\textcolor{fnegative}{\rule{12pt}{2pt}} real, both negative\quad
\textcolor{fpositive}{\rule{12pt}{2pt}} real, both positive\quad
\textcolor{fcomplex}{\rule{12pt}{2pt}} nonreal conjugate pair (complex hyperbolic)}
\vspace{-1pt}
\caption{Connection-zero curves and leading-sign diagram (equal axis scales).
The colored connection-zero curves are
$\mathcal P_1:(a-b)^2=a+b$ and
$\mathcal P_3:(a-b)^2=9(a+b)-18$.
The black Lagrange family has $a+b=3$, $\beta=4ab$, $0<\beta\le9$;
Euler has $(a,b)=(3+2\eta,-\eta)$, $0<\eta<7$, together with its
coordinate-exchanged branch. Boundary limits are drawn as well.
The common endpoint $E_0=L_0=(3,0)$ and its reflection lie on
$\mathcal P_3$, with $t_1=t_2\equiv2$; $L_9$ and $E_7$ do not lie on
either connection-zero curve. At the filled circular markers in the close-up,
one or both stability parameters equal \(2\) identically. Colors on the open
regions and curve segments indicate the real leading signs (or, in purple, a
nonreal conjugate pair) for fixed stiffness as \(e\uparrow1\); at isolated
marked points the marker rule supersedes the open-segment color.
Open circles in the overview mark excluded mass-boundary endpoints.
Tangency at \(C_1,C_3\) and their reflections follows from \eqref{eq:zero-critical-squares}.}
\label{fig:zero-curves}
\end{figure}
\end{landscape}

The sign pairs in Table~\ref{tab:map-symbols} are unordered. In a
background they describe leading coefficients; on a zero-curve segment
they describe the replacement parameters. In both cases $(a,b)$ is fixed
before $e\uparrow1$.

\begin{table}[!htbp]
\centering
\small
\caption{Key to the stability parameters in Figure~\ref{fig:zero-curves}.
The quantities described are $t_1=\mathrm{tr}_1$ and $t_2=\mathrm{tr}_2$,
the two stability parameters, not the full-matrix trace $S=t_1+t_2$.}
\label{tab:map-symbols}
\parbox{.94\textwidth}{For each reciprocal multiplier pair,
$t_j=\mathrm{tr}_j=\rho_j+\rho_j^{-1}$. In $\mathcal M$, label the
unbounded parameter $t_s=\mathrm{tr}_1$ and the bounded parameter
$t_w=\mathrm{tr}_2$. Every limit below fixes $(a,b)$ and varies $e$
towards $1$; it is not variation with orbital time.}\par\medskip
\begin{tabular}{>{\raggedright\arraybackslash}p{.16\textwidth}>{\raggedright\arraybackslash}p{.38\textwidth}>{\raggedright\arraybackslash}p{.35\textwidth}}
\toprule
Label & Meaning & Consequence or limitation\\
\midrule
$(+,+)$ & Two positive nonzero leading coefficients; both stability parameters $t_1,t_2$
 eventually tend to $+\infty$. & Two positive real reciprocal multiplier
 pairs; eventual HH.\\[5pt]
$(-,-)$ & Two negative nonzero leading coefficients; both stability parameters $t_1,t_2$
 eventually tend to $-\infty$. & Two negative real reciprocal multiplier
 pairs; eventual HH.\\[5pt]
$(+,-)$ or opposite signs & One of $t_1,t_2$ tends to $+\infty$, the other
 to $-\infty$. & One positive and one negative real reciprocal pair;
 eventual HH.\\[5pt]
Nonreal conjugate pair & $t_2=\overline{t_1}$ with
 $\operatorname{Im}t_1\ne0$, on the indicated curve segments. & A complex
 hyperbolic quartet; $t_1,t_2$ need not be exactly imaginary.\\[5pt]
$\mathcal M$: $t_w=\mathrm{tr}_2$ changes sign & $|\mathrm{tr}_1|=|t_s|\to\infty$. The other parameter $\mathrm{tr}_2=t_w$ stays bounded and changes sign infinitely often as $e\uparrow1$, at fixed $(a,b)$. & HH and HE windows occur arbitrarily close to $1$;
 the transition phases are not classified by this label.\\[5pt]
$a=b$ (gray dashed) & Equal stiffness: $t_1=t_2=T_a(e)$ exactly,
 from two identical scalar equations. & A symmetry boundary, not a
 further zero curve; Lagrange meets it at $L_9$, $\beta=9$.\\[5pt]
Exchange $a,b$ & Reflected points across $a=b$ have the same
 unordered pair $\{t_1,t_2\}$. & Both half-planes are drawn; no new
 stability type is created by reflection.\\[5pt]
$\mathcal U$: not classified here & $a\le-1/8$ and $b\le-1/8$. &
 Outside the generic theorem; the diagonal critical point is treated separately.\\[5pt]
H, E; HH, HE & H: a real reciprocal pair with $|t_j|>2$;
 E: a unit-circle pair with $|t_j|<2$. & HH means two H pairs;
 HE means one of each. The endpoints $t_j=\pm2$ are excluded.\\
\bottomrule
\end{tabular}
\end{table}

\enlargethispage{\baselineskip}
In the mixed-sector row, ``weak'' means bounded in this asymptotic
limit, not weakly unstable. The oscillation is asymptotically periodic
in $L=\log(1/(1-e))$, with period $2\pi/\sigma$ for its leading term;
no exact periodicity of $t_w$ is asserted. Its strict positive and
negative windows persist by the absolute error in \eqref{eq:mixed}.
The HH/HE distinction uses the thresholds $\pm2$, not the sign alone.

The labeled points are $O=(0,0)$, $T_1=(1,0)$, $T_3=(1,1)$,
$E_0=L_0=(3,0)$, $T_6=(6,0)$, and $I=(15/8,3/8)$.
The Lagrange points are $B_6=((3+\sqrt3)/2,(3-\sqrt3)/2)$ and
$L_9=(3/2,3/2)$. The ordered-side critical markers are
$C_1=(3/8,-1/8)$ and $C_3=(35/8,-1/8)$; the Euler crossing is
$E_c=(13/4,-1/8)$, corresponding to $\eta=1/8$. Their reflected markers have the same
role. The diagonal critical point is $D=(-1/8,-1/8)$.
In particular, a local critical exponent need not produce a logarithm
in the final leading stability parameter. On the two zero curves, changes from ordinary
nonzero power laws to an exact constant or a logarithmic square occur
at the marked isolated points; changes of sign or reality can occur
between entire colored segments. No additional zero curve is inferred
from either distinction.

\begin{table}[!htbp]
\centering
\small
\caption{Summary of fixed-parameter near-collision asymptotic laws for the
four-dimensional Newtonian system \eqref{eq:main} across $\mathcal D_{\rm MSS}$,
the equal-stiffness diagonal $a=b\ge-1/8$, and the zero curves
$\mathcal P_1,\mathcal P_3$ (generic axis and off-parabola Hardy-line points
such as $E_c$ are not classified here; the last row locates physical endpoints).
Here $k_j=\sqrt{1/4+2j}$, $\sigma=\sqrt{-1/4-2\lambda_w}$, $\eps=1-e$, and
$L=\log(1/\eps)$; coordinate exchange $(a,b)\mapsto(b,a)$ leaves $\{t_1,t_2\}$
invariant.}
\label{tab:classification-summary}
\begin{tabular}{>{\raggedright\arraybackslash}p{.22\textwidth}>{\raggedright\arraybackslash}p{.21\textwidth}>{\raggedright\arraybackslash}p{.31\textwidth}>{\raggedright\arraybackslash}p{.13\textwidth}}
\toprule
Parameter locus & Vanishing / first surviving scale & Leading stability parameters $\{t_1,t_2\}$ & Reference\\
\midrule
$\mathcal R$: $a,b>-1/8$, $a\ne b$, $ab\ne0$, $\Pi\ne0$ &
Generic; $D,E_{ww}\ne0$ &
$C_a\eps^{-k_a}(1+o(1))$, $C_b\eps^{-k_b}(1+o(1))$ (real, nonzero $C_j$) &
Thm.~\ref{thm:generic}\\[4pt]
$\mathcal M$: $\lambda_w<-1/8<\lambda_s$, $\lambda_s\ne0$ &
Generic mixed; $D,E_{++}\ne0$ &
$C_s\eps^{-k_s}(1+o(1))$ and $-2\operatorname{csch}^2(\pi\sigma)+2\coth^2(\pi\sigma)\cos(\sigma L+\arg A)+o(1)$ &
Thm.~\ref{thm:generic}\\[4pt]
Diagonal $a=b>-1/8$, $a\notin\{0,1\}$ &
Equal stiffness; scalar reduction &
$t_1=t_2=C(k)\eps^{-k}(1+o(1))$ ($<0$ on $(-1/8,1)\setminus\{0\}$, $>0$ for $a>1$) &
Prop.~\ref{prop:diagonal}\\[4pt]
$D=(-1/8,-1/8)$ &
Double critical scalar &
$t_1=t_2=-L^2/\pi^2(1+o(1))$ &
Prop.~\ref{prop:diagonal}\\[4pt]
$\mathcal P_1$: $d\in(0,1)$, incl.\ $C_1=(\tfrac38,-\tfrac18)$ &
$D=0$; $S=o(\eps^{-d})$, $P\sim K(d)\eps^{-2d}$ &
$\pm\sqrt{-K(d)}\,\eps^{-d}(1+o(1))$ (real, opposite signs; no $\log$ at $C_1$) &
Thm.~\ref{thm:pi-one}\\[4pt]
$\mathcal P_1$: $d>1$, $d\ne\tfrac32$, incl.\ $B_6$ ($\beta=6$) &
$D=0$; $K(d)>0$ &
$\pm i\sqrt{K(d)}\,\eps^{-d}(1+o(1))$ (conjugate pair; multiplier quartet) &
Thm.~\ref{thm:pi-one}\\[4pt]
$I=(\tfrac{15}8,\tfrac38)$ ($\mathcal P_1\cap\mathcal P_3$, $d=\tfrac32$, $v=\tfrac12$) &
$D=E_{ww}=0$; scalar factors $k_+=1,k_-=0$ &
$-\tfrac{512}{45\pi^2}\eps^{-1}(1+o(1))$ and $-L^2/\pi^2(1+o(1))$ &
Thms.~\ref{thm:pi-one}, \ref{thm:pi-three}\\[4pt]
$\mathcal P_3$: $v>0$, $v\notin\{\tfrac12,1,2\}$, incl.\ $C_3=(\tfrac{35}8,-\tfrac18)$ &
Exact scalar factors $k_\pm=|v\pm\tfrac12|$ &
$C(k_+)\eps^{-k_+}(1+o(1))$, $C(k_-)\eps^{-k_-}(1+o(1))$ (pure powers at $C_3$) &
Thm.~\ref{thm:pi-three}\\[4pt]
$O=(0,0)$, $T_3=(1,1)$, $E_0=L_0=(3,0)$ &
Both factors transparent &
$t_1=t_2\equiv2$ for every $0\le e<1$ ($M_e=I$ at $O$) &
Thms.~\ref{thm:pi-one}, \ref{thm:pi-three}, Prop.~\ref{prop:diagonal}\\[4pt]
$T_1=(1,0)$ ($d=1$) &
One factor transparent &
$t_1\equiv2$; $t_2=-\tfrac{12\pi^2}{25\sqrt2}\eps^{-1/2}(1+o(1))$ &
Thm.~\ref{thm:pi-one}\\[4pt]
$T_6=(6,0)$ ($v=2$) &
One factor transparent &
$t_1\equiv2$; $t_2=C(\tfrac52)\eps^{-5/2}(1+o(1))$ ($C(\tfrac52)>0$) &
Thm.~\ref{thm:pi-three}\\[4pt]
$L_9=(\tfrac32,\tfrac32)$, $E_7=(17,-7)$, $E_c=(\tfrac{13}4,-\tfrac18)$ &
Physical endpoints / Euler crossing &
$L_9$: equal stiffness $(+,+)$; $E_7$: excluded limit in $\mathcal M$; $E_c$: critical line off $\mathcal P_1\cup\mathcal P_3$ &
\S\ref{subsec:zero-geometry}, Prop.~\ref{prop:diagonal}\\
\bottomrule
\end{tabular}
\end{table}

\clearpage

\subsection{Connection zeros and collision operators}
\label{subsec:connection-spectral-scope}
Whereas the outer zero curves concern pairings of collision solutions,
the finite-$e$ antiperiodic degeneracy curves (studied, for example, in
\cite{HLS2014,HWZ2026}) vary the mass parameter with $e$: along
the two Lagrange antiperiodic branches, $\beta$ vanishes at orders $5/2$ and
$1/4$ in $1-e$ \cite[Theorem~1.2]{HWcurves}, whereas our connection
coefficients are evaluated at fixed stiffness. The location of both outer
zero curves above the Hardy threshold also carries a spectral interpretation.
For $\Lambda\ge-\Id/8$, consider $\mathcal L_\Lambda=-\partial_t^2-2J\partial_t+\Lambda/q_{\mathrm c}$
($q_{\mathrm c}=1-\cos t$) with quadratic form $\mathfrak l_\Lambda$ initially on
$C_c^\infty((0,2\pi);\C^2)$ (using the Hermitian $L^2(0,2\pi)$ inner product
throughout this paragraph). Setting $\phi=\sqrt{\sin(t/2)}$ and $z=e^{Jt}u$,
differentiation gives $-\phi''-\phi/(8q_{\mathrm c})=\phi/16$, and integration by parts
yields
\begin{equation}\label{eq:critical-form-reference}
 \mathfrak l_\Lambda[u]+\frac{15}{16}\|u\|^2
 =\int\phi^2|(z/\phi)'|^2\dd t
   +\int\frac{u^*(\Lambda+\Id/8)u}{q_{\mathrm c}}\dd t\ge0,
\end{equation}
so a Friedrichs realization exists throughout this closed region, with
critical form domain defined by closure rather than imposed as $H_0^1$.
Conversely, in a real eigendirection with eigenvalue $\lambda<-1/8$, the
gyroscopic form term vanishes, and sharpness of the one-dimensional Hardy
constant (the inverse-square coefficient being $2\lambda<-1/4$) followed by
dilation toward $0$ yields Rayleigh quotients unbounded below. While this
explains the natural boundary of semiboundedness, it does not substitute for
the connection calculation: at $(a,b)=(6,3)$, Proposition~\ref{prop:outer}
gives $D=0$ and $E_{ww}\ne0$, even though $q_{\mathrm c}\le2$ and
$\diag(6,3)\ge3\Id$ give
\[
 \mathfrak l_\Lambda[u]
 =\|z'\|^2-\|z\|^2+
 \int\frac{z^*e^{Jt}\diag(6,3)e^{-Jt}z}{q_{\mathrm c}}\dd t
 \ge\|z'\|^2+\tfrac12\|z\|^2
\]
on the smooth core and by closure. Thus a strong-line pairing can vanish even
when the collision operator has trivial kernel, making the separate $D,E$
contractions and quantitative errors essential to the Floquet argument.

\paragraph{The role of an invariant plane.}
The classification above applies to an identified invariant position plane
preserved by both stiffness and rotation once its normalization has been
verified; diagonalizing a higher-dimensional stiffness matrix does not in
general split the rotation coupling into such planes. The explicit zero curves
apply to such an invariant plane, whereas Hu and Ou's collision-index criteria
\cite{HuOu2016} apply to the full essential system under their collision
hypotheses.

\section{Exterior powers of the Newtonian return}\label{ext:section}
Let \(R=R^T\) and \(J=-J^T\) be real \(d\times d\) matrices, place the
collision at \(t=0\bmod 2\pi\), and let \(M\) be the period map based at
\(t=0\) (for \(e<1\)) in position and velocity for
\begin{equation}\label{ext:model}
 y''+2Jy'=(1-e\cos t)^{-1}Ry,\qquad 0\le e<1 .
\end{equation}
Because time reversal of a half orbit reverses the sign of \(J\), the two
resulting collision solutions must be paired at the same regular point, a
pairing that can vanish even when the growing eigendirections are simple and
their indicial roots are well separated. In the four-dimensional block
\eqref{eq:main} ($d=2$, Figure~\ref{fig:zero-curves}), the coordinate axes
$ab=0$ ($\det R=0$) are the inner-factor zeros $n_i=0$, while the parabolas
$\mathcal P_1$ and $\mathcal P_3$ exhibit cancellation of the top outer trace
pairing at distinct stiffnesses. Full-degree cancellation is a separate question
from cancellation of the top degree-one pairing. When $\min(a,b)>-1/8$, its
coefficient is $C_2=\lim_{e\uparrow1}\eps^{k_a+k_b}(P+2)$; if also $ab\ne0$,
Corollary~\ref{ext:friedrichs} identifies $C_2=0$ with a zero eigenvalue of the
collision Friedrichs operator. In higher dimension $d\ge4$, $R$ and $J$ need
not decouple into two-dimensional planes: the full asymptotic coefficient
$C_k=E_k(R)\prod_{i=1}^k(-2n_id_i)$ can vanish either through an inner-factor
zero (whenever a selected eigenvalue satisfies $r_i=0$) or through an outer
pairing zero, and the algebraic outer-cancellation curves generalize to the
real-analytic outer pairing zero loci $\{E_k(R)=0\}$ studied below.

Order the eigenvalues \(r_1\ge\cdots\ge r_d\) of \(R\), and for the
eigenvalues above \(-1/8\) write
\[
 \kappa_i=\sqrt{1/4+2r_i},\qquad p_i=\tfrac12+\kappa_i,\qquad
 S_j=\sum_{i=1}^j\kappa_i,\quad S_0=0,
\]
fixing a real orthonormal eigenbasis \(v_i\). For either sign in
\eqref{ext:model} (replacing \(J\) by \(\pm J\)), set \(e=1\) and pass to
balanced coordinates \(Z=(t^{-1/2}y,t^{1/2}y')\); in exterior degree \(k\),
select the singular solution with leading term \(t^{S_k}(v_1,p_1v_1)\wedge\cdots\wedge(v_k,p_kv_k)\)
at \(0^+\), undo the balance at \(t=\pi\), and call the resulting columns
\(X_+,X_-\). Writing \(B^{[k]}\) for the derivation induced by \(B\) on
exterior degree \(k\) and \(\bigwedge^k B\) for the induced map, define
\begin{align}
 T&=\operatorname{diag}(I,-I),&
 \Omega_\pm&=\begin{pmatrix}\pm2J&I\\-I&0\end{pmatrix},&
 E_k&=X_+^T\bigl(\textstyle\bigwedge^k(\Omega_+T)\bigr)X_-,\label{ext:pair}\\
 n_i&=\frac{2^{-p_i/2}\sqrt{\pi}\,\Gamma(\kappa_i)}
                 {\Gamma((p_i-1)/2)\Gamma((p_i+1)/2)},&
 d_i&=\frac{2^{(1-p_i)/2}\Gamma(3/2)\Gamma(\kappa_i)}
                 {\Gamma(p_i/2)\Gamma(1+p_i/2)},\nonumber
\end{align}
interpreting reciprocals at poles of a denominator by continuity.

\begin{theorem}[A separated group of growing indicial directions]\label{ext:main}
Assume \(1\le k\le d\), \(r_k>-1/8\), and, if \(k<d\), \(r_k>r_{k+1}\).
Setting \(\epsilon=1-e\), \(h=\sqrt{\epsilon}\),
\(D_h=\operatorname{diag}(\sqrt h I,I/\sqrt h)\), and \(M_c=D_h^{-1} M D_h\),
one has
\[
 \epsilon^{S_k}\operatorname{tr}(\textstyle\bigwedge^k M)
 \longrightarrow C_k=E_k\prod_{i=1}^k(-2n_i d_i),\qquad
 \|\textstyle\bigwedge^j M_c\|=O(\epsilon^{-S_j})\quad(1\le j\le k).
\]
If \(C_k\ne0\) and the multipliers are ordered by nonincreasing modulus, then
\(\epsilon^{S_k}\prod_{i\le k}|\mu_i|\to |C_k|\),
\(\lvert\mu_k\rvert\ge c_0\epsilon^{-\kappa_k}\), and
\(\lvert\mu_{2d+1-k}\rvert\le c_0^{-1}\epsilon^{\kappa_k}\). Moreover,
convergence and the upper bounds are uniform on compact sets satisfying the
strict hypotheses, and the last two bounds are uniform there whenever
\(\inf |C_k|>0\).
\end{theorem}

\begin{proof}
In the balanced collision variables, the indicial generator is
\(A_*=\left(\begin{smallmatrix}-I/2&I\\2R&I/2\end{smallmatrix}\right)\) and
the remainder in \(tZ'=(A_*+O(t))Z\) is analytic. Even when some of the
selected \(r_i\) coincide, \(S_k\) is the unique largest real part in degree
\(k\) and is algebraically simple, so the recurrence at \(S_k+j\) (\(j\ge1\))
uses \(((S_k+j)I-A_*^{[k]})^{-1}\) of norm \(O(1/j)\). An analytic majorant
for the coefficients yields a convergent series \(t^{S_k}(a+O(t))\) with
\(a=\bigwedge_{i\le k}(v_i,p_iv_i)\), uniformly locally on the chosen compact
set, which defines \(X_\pm\) even when individual growing solutions have
logarithmic resonances.

Put \(q=(1-e\cos t)^{1/2}\), \(c=1/\sqrt2\), \(d\tau=dt/q\), and
\(L=\int_0^\pi dt/q\). In \(V=(q^{-1/2}y,q^{1/2}y')\), the generators are
\[
 A_{\pm,e}=\begin{pmatrix}-q_t I/2&I\\ R&q_t I/2\mp2qJ\end{pmatrix},
 \qquad B_*=\begin{pmatrix}-cI/2&I\\ R&cI/2\end{pmatrix},
\]
whose difference has norm at most \(C(q+c-q_t)\) since
\(q_t=e\sin t/(2q)\in[0,c]\). Splitting the integral at \(t=\delta\) and
writing \(q^2=h^2+(1-h^2)2\sin^2(t/2)\) yields \(cL=\log(4\sqrt2/h)+o(1)\):
on \((0,\delta)\), replacing \(q\) by \((h^2+t^2/2)^{1/2}\) costs
\(O(\delta^2+h^2|\log h|)\), while on \((\delta,\pi)\) the limiting
integral of \(c\,\dd t/q\) is \(-\log\tan(\delta/4)\). Moreover, \(\int_0^Lq\,d\tau=\pi\) and
\(\int_0^Lq_t\,d\tau=\log(q(\pi)/h)\). Integrating \(dt/d\tau=q\) at each end
shows that \(t/h\to\sqrt2\sinh(c\tau)\) and \(q/h\to\cosh(c\tau)\) on fixed
initial intervals of length \(D\), whereas \(t\to4\arctan(e^{-cs})\) for
\(s=L-\tau\) on final intervals. Consequently, the integral of \(q+c-q_t\)
over \([D,L-D]\) vanishes in the successive limits \(h\downarrow0\),
\(D\to\infty\): for \(q\) this follows by subtracting the physical endpoint
times, while for \(c-q_t\) the limiting total is \(\log4\) (with the initial
end contributing \(cD-\log\cosh(cD)\to\log2\) and the outer end
contributing \(cD-\log(\sqrt2/q(4\arctan(e^{-cD})))\to\log2\), evaluated at
\(e=1\)).

The positive indicial vectors of \(B_*\) in the selected eigendirections are
\(b_i=(v_i,cp_iv_i)\) with rates \(c\kappa_i\). For \(s\ge0\), the constant
evolution in degree \(j\le k\) has norm at most \(C\exp(cS_js)\): after
orthogonally diagonalizing \(R\) and setting \(a=\inf\kappa_k>0\), the
\(2\times 2\) blocks with \(|\kappa_i|\ge a/2\) diagonalize with uniformly
bounded condition numbers on the compact set (setting
\(\kappa_i=i\sqrt{-1/4-2r_i}\) when \(r_i<-1/8\)), while for the remaining blocks
\(e^{sB_i}=\cosh(c\kappa_i s)I+\frac{\sinh(c\kappa_i s)}{c\kappa_i}B_i\),
where any \(1+s\) factor from a nearly critical block is absorbed by losing at
least \(ca/2\) against one of the \(j\) positive rates. The same argument
together with the gap after \(k\) gives exponential decay off the top line
in the normalized degree-\(k\) evolution, and Duhamel's formula combined with
the integral bound gives \(C\exp(cS_j(\tau_2-\tau_1))\) for the perturbed
evolution between any two ordered points (including the limiting profiles).

Let \(H_\pm\) map physical data from \(0\) to \(\pi\), and put
\(F_\pm=H_\pm D_h\). To establish the half-period limit
\begin{equation}\label{ext:half}
 h^{S_k}\textstyle\bigwedge^k F_\pm\longrightarrow
 X_\pm(\ell_1\wedge\cdots\wedge\ell_k),\qquad
 \ell_i=(n_i v_i^T,d_i v_i^T),
\end{equation}
replace the generator on the middle flight interval by \(B_*\): by Duhamel's
formula, the norm error after dividing by \(\exp(cS_k L)\) is at most
\(C\int_D^{L-D}(q+c-q_t)\,d\tau\), so at fixed \(D\) only the top projector
of \(B_*^{[k]}\) survives from the middle interval while the finite end maps
converge, and letting \(D\to\infty\) yields convergence of both projected end
maps (for example, differentiating \(e^{-cS_kD}O(0,-D)\bigwedge b_i\), where
\(O\) is the outer evolution, leaves only the integrable remainder at \(-D\),
and the inner row satisfies the dual bound). Thus the limiting map factors
through the one-dimensional top eigenspace. Setting \(x=t/h\) and
\(y=\sqrt h\,f\), unit balanced data correspond to \((f(0),f'(0))\), and in
the limit the equation along eigendirection \(i\) is \(f''=r_i f/(1+x^2/2)\),
whose unit even and odd solutions are
\({}_2F_1(-p_i/2,(p_i-1)/2;1/2;-x^2/2)\) and
\(x\,{}_2F_1((1-p_i)/2,p_i/2;3/2;-x^2/2)\). By the Gauss connection formula at
infinity \cite[\S15.8]{DLMF} (and continuity at integer exponent differences),
the coefficients of \(x^{p_i}\) are \(n_i\) and \(d_i\) in \eqref{ext:pair}.
In the \(V\)-frame, \(x\sim e^{c\tau}/\sqrt2\) yields inner coefficient
\(2^{(1-p_i)/2}b_i\ell_i\), whereas at the outer end \(t\sim4e^{-cs}\) and
\(q\sim t/\sqrt2\) give leading vector \(2^{1/4}4^{\kappa_i}b_i\) per
exterior factor (with relative \(O(t)\) error propagating to zero); hence
the outer-to-inner ratio is \((4\sqrt2)^{\kappa_i}\), so the inner-to-outer
ratio times \(h^{\kappa_i}\exp(c\kappa_i L)\) tends to one, and restoring
physical coordinates at \(\pi\) proves \eqref{ext:half} (with lower-degree
norm bounds following from the same flight estimate without top projection).

Reflecting the second half around \(\pi\) and differentiating the bilinear
Green pairing on each half yields
\[
 M_c=T F_-^{-1}T F_+,\qquad
 F_-^{-1}=\Omega_{-,h}^{-1}F_-^T\Omega_-,\qquad
 \Omega_{-,h}=D_h^T\Omega_- D_h .
\]
Because \(T\Omega_{-,h}^{-1}\to\left(\begin{smallmatrix}0&-I\\-I&0\end{smallmatrix}\right)\)
and \((\Omega_-T)^T=\Omega_+T\), substituting \eqref{ext:half} yields a
limiting map of rank at most one whose trace is \(E_k\) times the
determinant of the diagonal inner-pairing matrix \(\diag(-2n_i d_i)\)
(with lower-degree bounds following from the same assembly). When
\(C_k\ne0\), the scaled exterior spectral radius therefore converges to
\(|C_k|\), and dividing by the degree-\((k-1)\) upper bound gives the lower
estimate on \(|\mu_k|\); symplectic reciprocity with respect to \(\Omega_+\)
gives the reciprocal bound on \(|\mu_{2d+1-k}|\). An orthogonal change
of basis within any selected stiffness eigenspace multiplies both exterior
vectors by the determinant of the change of basis. Their pairing is
therefore independent of the chosen orthonormal eigenbasis.
\end{proof}

\begin{corollary}[The Friedrichs boundary condition]\label{ext:friedrichs}
If \(r_d>-1/8\) and \(\det R\ne0\), then \(C_d=0\) if and only if the
Friedrichs realization of \(-y''-2Jy'+(1-\cos t)^{-1}Ry\) in
\(L^2((0,2\pi);\mathbb R^d)\) has a zero eigenvalue. In its absence,
precisely \(d\) multipliers lie on either side of the unit circle near
collision, satisfying the uniform estimates of Theorem~\ref{ext:main} on
compact sets fulfilling these hypotheses.
\end{corollary}
\begin{proof}
At both endpoints the potential behaves as \(2R/t^2+O(1)\) in the distance to
that endpoint. By the one-dimensional Hardy inequality with constant \(4\)
and \(r_d>-1/8\), closing compactly supported smooth data yields the form
domain \(H_0^1\) (with the gyroscopic first derivative infinitesimally form
bounded by Cauchy--Schwarz). Because the \(d\) positive indicial solutions
have leading position powers \(p_i>1/2\) (with any logarithmic terms appearing
at higher powers) whereas any nonzero component in the complementary indicial
group has leading power below \(1/2\) (incompatible with \(y(t)=o(\sqrt t)\)
for \(H_0^1\) functions), the two selected midpoint planes coincide with the
Friedrichs planes, both Lagrangian since their Green pairing is conserved and
vanishes at the singular endpoint. By uniqueness of the top exterior
solution, the normalized wedges for the left and right physical planes at
\(\pi\) are \(X_+\) and \((\bigwedge^d T)X_-\), whose pairing determinant
\(E_d\) vanishes precisely when the planes intersect, producing a global weak
kernel solution (first on smooth compactly supported tests and then by
density). Finally, \(n_id_i\ne0\) whenever \(r_i\ne0\) in this strict
range by \eqref{ext:pair}.
\end{proof}

If an orthogonal involution \(Q\) commutes with \(R\) and anticommutes with
\(J\), choosing \(Qv_i=\eta_iv_i\) and conjugating the half flows by
\(\operatorname{diag}(Q,Q)\) reduces \eqref{ext:pair} to
\begin{equation}\label{ext:reflection}
 E_k=(\eta_1\cdots\eta_k)
       \det[U_i^T\Omega_+\operatorname{diag}(Q,-Q)U_j]_{i,j\le k},
 \qquad X_+=U_1\wedge\cdots\wedge U_k ,
\end{equation}
since the physical exterior column is decomposable (transporting the
decomposable leading wedge from \(t_0>0\) and letting \(t_0\downarrow0\),
where the \(O(t_0)\) error vanishes by the propagation estimate) and
exterior multiplication yields the determinant. In particular, a vanishing
diagonal pairing need not force the two-direction determinant to vanish.

\begin{proposition}[Real-analyticity of $E_k$ and generic near-collision instability]
\label{ext:generic}
Let $d\ge1$, fix a real skew-symmetric matrix $J=-J^T$ on $\R^d$, and for
$R\in\operatorname{Sym}(\R^d)$ order its eigenvalues as
$r_1\ge\cdots\ge r_d$.
\begin{enumerate}
\item For each $1\le k\le d$, let $\mathcal U_k$ be the open set of matrices
$R\in\operatorname{Sym}(\R^d)$ satisfying $r_k>-1/8$ and, if $k<d$,
$r_k>r_{k+1}$. Then $R\mapsto E_k(R)$ is a single-valued real-analytic function
on $\mathcal U_k$ (invariant under orthogonal conjugation commuting with $J$),
even across internal eigenvalue crossings among $r_1,\dots,r_k$.

\item Suppose $d=2m\ge2$ and $J^2=-I_d$ (so in a suitable orthonormal basis $J$
takes the canonical planar block form $\bigoplus_{j=1}^m\left(\begin{smallmatrix}0&1\\-1&0\end{smallmatrix}\right)$),
and set $\mathcal M_+=\{R\in\operatorname{Sym}(\R^d):\lambda_{\max}(R)>-1/8\}$.
Then the exceptional set
\[
 Z:=\mathcal M_+\setminus\{R\in\mathcal M_+:\ r_1>r_2,\ r_1\ne0,\ E_1(R)\ne0\}
\]
is relatively closed in $\mathcal M_+$ and has Lebesgue measure zero in
$\operatorname{Sym}(\R^d)$. For every $R\in\mathcal M_+\setminus Z$, the
period monodromy $M_e$ of \eqref{ext:model} satisfies
\[
 \liminf_{e\uparrow1}\,(1-e)^{\kappa_1}\rho(M_e)
 \ge\frac{|C_1(R)|}{2d}>0,\qquad \kappa_1=\sqrt{\tfrac14+2r_1}>0,
\]
where $\rho(M_e)$ denotes the spectral radius; in particular, the system is
spectrally unstable for all $e$ sufficiently close to $1$.
\end{enumerate}
\end{proposition}

\begin{proof}
For~(1), fix $R_0\in\mathcal U_k$. Because the top $k$ eigenvalues of $R$ are
strictly separated from $r_{k+1},\dots,r_d$ (when $k<d$) and bounded strictly
above $-1/8$, the Riesz spectral projector onto the $k$-dimensional top
invariant subspace $V_k(R)$ and the restricted symmetric operator
$P_k(R)=\tfrac12 I+(\tfrac14 I+2R|_{V_k(R)})^{1/2}$ depend real-analytically on
$R$ in a neighborhood $\mathcal V\subset\mathcal U_k$ of $R_0$. Choosing a
real-analytic orthonormal frame $e_1(R),\dots,e_k(R)$ of $V_k(R)$ on $\mathcal V$,
the exterior vector
\[
 a(R)=(e_1(R),P_k(R)e_1(R))\wedge\cdots\wedge(e_k(R),P_k(R)e_k(R))
\]
equals $\det(O)\bigwedge_{i=1}^k(v_i,p_iv_i)$ for any orthonormal eigenbasis
$v_1,\dots,v_k$ of $R|_{V_k(R)}$, where $O\in O(k)$ is the orthogonal change of
frame. Because the factor $\det(O)=\pm1$ is identical for the $+J$ and $-J$
collision equations, $a(R)$ spans the algebraically simple top eigenspace of
$A_*^{[k]}$ (with eigenvalue $S_k(R)=\tr(\frac14 I+2R|_{V_k(R)})^{1/2}$) and
varies real-analytically on $\mathcal V$. In the balanced Frobenius recurrence
of Theorem~\ref{ext:main}, the inverses $((S_k(R)+j)I-A_*^{[k]}(R))^{-1}$
($j\ge1$) are uniformly $O(1/j)$ on a complex neighborhood of $R_0$, so the
convergent series $t^{S_k(R)}(a(R)+O(t))$ and its analytic continuation to
$t=\pi$ produce holomorphic midpoint columns $X_\pm(R)$ on that complex
neighborhood. Because the sign $\det(O)$ squares to $1$ in \eqref{ext:pair},
$E_k(R)=X_+(R)^T(\bigwedge^k(\Omega_+T))X_-(R)$ is independent of the choice of
frame and defines a single-valued real-analytic function on $\mathcal U_k$,
invariant under orthogonal conjugation commuting with $J$.

For~(2), continuity of ordered eigenvalues and part~(1) make
$\{R\in\mathcal M_+:r_1>r_2,\,r_1\ne0,\,E_1(R)\ne0\}$ open in $\mathcal M_+$,
so its complement $Z$ is relatively closed in $\mathcal M_+$. Write
\[
 Z=(\mathcal M_+\setminus\mathcal U_1)\cup(\mathcal U_1\cap\{r_1=0\})
  \cup(\mathcal U_1^+\cap\{E_1=0\})\cup(\mathcal U_1^-\cap\{E_1=0\}),
\]
where $\mathcal U_1^+=\mathcal U_1\cap\{r_1>0\}$ and
$\mathcal U_1^-=\mathcal U_1\cap\{-1/8<r_1<0\}$. The repeated-top locus
$\mathcal M_+\setminus\mathcal U_1=\{R\in\mathcal M_+:r_1=r_2\}$ is a finite
union of smooth strata of codimension at least $2$ in $\operatorname{Sym}(\R^d)$
(a multiplicity pattern $m_1,\dots,m_p$ with $m_1\ge2$ has codimension
$\sum_i(m_i(m_i+1)/2-1)\ge2$), and $\mathcal U_1\cap\{r_1=0\}$ lies in the
algebraic hypersurface $\{\det R=0\}$; both therefore have Lebesgue measure
zero. Next, every $R\in\operatorname{Sym}(\R^d)$ can be written as
$Q\diag(r_1,\dots,r_d)Q^T$ with $Q\in SO(d)$ (flipping the sign of one column
if needed), so $\mathcal U_1^+$ and $\mathcal U_1^-$ are the continuous images
of $SO(d)\times\{r_1>0,\,r_1>r_2\ge\cdots\ge r_d\}$ and
$SO(d)\times\{-1/8<r_1<0,\,r_1>r_2\ge\cdots\ge r_d\}$, respectively; being
products of connected spaces, $\mathcal U_1^+$ and $\mathcal U_1^-$ are both
connected.

In an orthonormal basis putting $J$ into canonical $2\times2$ block form,
consider $R=\diag(a,b)$ when $d=2$ and $R=\diag(a,b)\oplus bI_{d-2}$ when
$d\ge4$, with $a>b>-1/8$. The system
\eqref{ext:model} decouples into $m$ two-dimensional $J$-planes, with the
unique largest eigenvalue $a$ in the first plane, so $E_1(R)$ coincides with
the degree-one outer pairing $D=\mathfrak b(U_s,U_s)$ of Proposition~\ref{prop:outer}
on $\diag(a,b)$ (compare \eqref{ext:reflection} with reflection $\Sigma=\diag(1,-1)$
and $\eta_1=1$). Taking $(a,b)=(1,1/2)$ places $R$ in $\mathcal U_1^+$ with
$k_a=3/2$, $k_b=\sqrt5/2$, so $k_a\pm k_b\notin\{1,3\}$ and $E_1(R)=D\ne0$ by
Proposition~\ref{prop:outer}. Taking $(a,b)=(-1/16,-3/32)$ places $R$ in
$\mathcal U_1^-$ with $0<k_b=1/4<k_a=1/\sqrt8<1/2$, so $0<k_a-k_b<k_a+k_b<1$
and again $E_1(R)=D\ne0$. Because $E_1$ is real-analytic and not identically
zero on each connected open set $\mathcal U_1^\pm$, its zero locus in
$\mathcal U_1^\pm$ has Lebesgue measure zero. Thus $Z$ has measure zero.
Finally, for $R\in\mathcal M_+\setminus Z$, since $r_1>-1/8$ and $r_1\ne0$, the
inner Gamma factor $n_1d_1$ in \eqref{ext:pair} is nonzero (as $\Gamma((p_1-1)/2)$
has a pole for $p_1>1/2$ only at $p_1=1$, i.e.\ $r_1=0$), so
$C_1(R)=-2n_1d_1E_1(R)\ne0$. Theorem~\ref{ext:main} with $k=1$ yields
$(1-e)^{\kappa_1}\tr M_e\to C_1(R)\ne0$, and the elementary bound
$\rho(M_e)\ge|\tr M_e|/(2d)$ completes the proof.
\end{proof}

\subsection{Planar \texorpdfstring{$N$}{N}-body central configurations}
\label{ext:nbody-section}

Consider a collision-free planar Newtonian central configuration $a_0=(a_{0,1},\dots,a_{0,N})\in(\R^2)^N$
of $N\ge3$ positive masses $m_1,\dots,m_N>0$ with center of mass at the origin,
satisfying $\nabla_m U(a_0)=-\lambda_c a_0$ for the positive Newtonian potential
$U(q)=\sum_{1\le i<j\le N}m_i m_j/|q_i-q_j|$ and multiplier $\lambda_c>0$, where
$\nabla_m$ denotes the gradient with respect to the mass inner product
$\langle u,v\rangle_m=\sum_{i=1}^N m_i\,u_i\cdot v_i$. Let $J_0$ act as
counterclockwise quarter-turn rotation on each $\R^2$ factor. Removing
translations and the homographic Kepler plane $\operatorname{span}\{a_0,J_0a_0\}$
leaves the essential shape space
\[
 W=\bigl\{u\in(\R^2)^N:\ \textstyle\sum_{i=1}^N m_i u_i=0,\quad
   \langle u,a_0\rangle_m=\langle u,J_0a_0\rangle_m=0\bigr\}
\]
of real dimension $d=2N-4$, which is preserved by both $J=J_0|_W$ (satisfying
$J^2=-I_d$) and the normalized essential shape stiffness
$R_{\mathrm{ess}}=I+\lambda_c^{-1}D\nabla_m U(a_0)|_W$. In a mass-orthonormal
basis of $W$, the essential linearized equation along the elliptic relative
equilibrium of eccentricity $0\le e<1$ has the form \eqref{ext:model} with
$R=R_{\mathrm{ess}}$ (shifting true anomaly by $\pi$ places collision at
$t=0\bmod 2\pi$ and conjugates the period return; see
\cite[\S2.1]{HuOu2016} and \cite[Corollary~3.4]{HWmultiplicity}).

Summing the pairwise edge Hessians in the orthogonal directions $v$ and $Jv$
gives, for every nonzero $v\in W$,
\begin{equation}\label{ext:rot-avg}
 \langle R_{\mathrm{ess}}v,v\rangle_m+\langle R_{\mathrm{ess}}Jv,Jv\rangle_m
 =2\|v\|_m^2+\frac{1}{\lambda_c}\sum_{1\le i<j\le N}
   \frac{m_i m_j}{|a_{0,i}-a_{0,j}|^3}|v_i-v_j|^2
 >2\|v\|_m^2,
\end{equation}
following the rotational Hessian argument of \cite{Pac87,Moe90} and
\cite[Corollary~3.4]{HWmultiplicity}. Ordering the
eigenvalues of $R_{\mathrm{ess}}$ as $r_1\ge\cdots\ge r_d$ and letting
$E\subset W$ be the span of $v_{N-2},\dots,v_d$ in a chosen ordered orthonormal
eigenbasis of $R_{\mathrm{ess}}$, we have
$\dim E=N-1$ and hence $\dim(E\cap JE)\ge 2(N-1)-(2N-4)=2$; choosing a nonzero
$v\in E\cap JE$ in \eqref{ext:rot-avg} yields $2r_{N-2}\|v\|_m^2>2\|v\|_m^2$, so
\begin{equation}\label{ext:half-above-one}
 r_1\ge r_2\ge\cdots\ge r_{N-2}>1>-\frac18.
\end{equation}
In particular, every collision-free planar Newtonian central configuration
automatically lies in the regime $\lambda_{\max}(R_{\mathrm{ess}})>1>-1/8$ of
Proposition~\ref{ext:generic}(2). Set $k_0=\#\{j:r_j>0\}\ge N-2\ge1$ and
$k_*=\#\{j:r_j>-1/8\}\ge k_0$. We call an integer $k\in\{1,\dots,k_*\}$
\emph{admissible} for $R_{\mathrm{ess}}$ if either $k=d$ or $r_k>r_{k+1}$, and
$0\notin\{r_1,\dots,r_k\}$. By \eqref{ext:half-above-one}, the index $k=k_0$ is
always admissible, since either $k_0=d$ or $r_{k_0}>0\ge r_{k_0+1}$, and every
selected eigenvalue is strictly positive.

\begin{corollary}[Near-collision instability criteria for planar $N$-body central configurations]
\label{ext:nbody}
Let $a_0$ be a collision-free planar Newtonian central configuration of $N\ge3$
positive masses with essential stiffness $R_{\mathrm{ess}}$ and eigenvalues
$r_1\ge\cdots\ge r_d$ ($d=2N-4$), and let $E_k(R_{\mathrm{ess}})$ be the
degree-$k$ exterior Green pairing of \eqref{ext:pair}.
\begin{enumerate}
\item \emph{Pointwise and locally uniform escape.}
Let $k\in\{1,\dots,k_*\}$ be any admissible index for $R_{\mathrm{ess}}$ such
that $E_k(R_{\mathrm{ess}})\ne0$. Then $C_k=E_k(R_{\mathrm{ess}})\prod_{i=1}^k(-2n_id_i)\ne0$.
Ordering the $2d$ Floquet multipliers of the essential period return $M_e$ by
nonincreasing modulus (counted with algebraic multiplicity), there exist
constants $c_0>0$ and $e_0\in(0,1)$ such that for all $e\in(e_0,1)$,
\[
 |\mu_k(e)|\ge c_0(1-e)^{-\kappa_k},\qquad
 |\mu_{2d+1-k}(e)|\le c_0^{-1}(1-e)^{\kappa_k},\qquad
 \kappa_k=\sqrt{\tfrac14+2r_k},
\]
with $\kappa_k>3/2$ whenever $k\le N-2$. In particular, the elliptic relative
equilibrium is spectrally unstable for all $e\in(e_0,1)$, without imposing any
lower bound on the unselected eigenvalues $r_{k+1},\dots,r_d$. Moreover, $c_0$
and $e_0$ may be chosen uniformly on any compact family of configurations on
which $k$ remains admissible with $\inf(r_k+1/8)>0$, $\inf(r_k-r_{k+1})>0$ (if
$k<d$), $\inf_{1\le i\le k}|r_i|>0$, and $\inf|E_k(R_{\mathrm{ess}})|>0$.

\item \emph{One-point criterion on connected real-analytic families.}
Let $\mathcal S$ be a connected real-analytic parameter manifold of normalized
collision-free planar central configurations of positive masses (meaning that
the masses and normalized positions depend real-analytically on $\mathcal S$)
along which a fixed integer $k\in\{1,\dots,d\}$ remains admissible. If
$E_k(R_{\mathrm{ess}})\ne0$ at a single member of $\mathcal S$, then its zero
locus is a proper closed real-analytic subset of $\mathcal S$ (of measure zero),
and on its open dense complement at least $k$ multiplier pairs escape as in
part~(1); in particular, near-collision spectral instability holds there, and
when $k=d$ the essential monodromy is completely hyperbolic for all $e$
sufficiently close to $1$.

\item \emph{Explicit algebraic criteria for complete hyperbolicity.}
Suppose either that $R_{\mathrm{ess}}\succeq I$, or that in some $J$-adapted
mass-orthonormal basis of $W$ one has the block lower bound
$R_{\mathrm{ess}}\succeq\bigoplus_{j=1}^{N-2}\diag(a_j,b_j)$ with $a_j,b_j>0$
and $\sqrt{1/4+2a_j}+\sqrt{1/4+2b_j}>3$ for every $j=1,\dots,N-2$ (which holds
in particular whenever $a_j,b_j>0$ and $a_j+b_j\ge3$). Then the singular
collision Friedrichs form is strictly positive on $H_0^1((0,2\pi);\C^d)$, so
$E_d(R_{\mathrm{ess}})\ne0$ and $C_d\ne0$, and the elliptic relative
equilibrium is completely hyperbolic near collision (all $d$ multiplier pairs
escape, with $|\mu_d(e)|\ge c_0(1-e)^{-\kappa_d}$ and
$\prod_{j=1}^d|\mu_j(e)|\sim|C_d|(1-e)^{-S_d}$, uniformly on compact families
satisfying these strict inequalities). Moreover, when $R_{\mathrm{ess}}\succeq I$,
complete hyperbolicity holds for every $0\le e<1$.
\end{enumerate}
\end{corollary}

\begin{proof}
For~(1), if $r_i>-1/8$, then $\kappa_i=\sqrt{1/4+2r_i}>0$ and $p_i=1/2+\kappa_i>1/2$.
In \eqref{ext:pair}, the numerators $\Gamma(\kappa_i)$ have argument strictly
greater than $0$, while $\Gamma((p_i+1)/2)$, $\Gamma(p_i/2)$, and
$\Gamma(1+p_i/2)$ have arguments strictly greater than $1/4$, so none of these
factors has poles or zeros. On the other hand, $\Gamma((p_i-1)/2)$ has argument
greater than $-1/4$ and therefore acquires a pole (making $n_i=0$) if and only
if $p_i=1$, i.e.\ $r_i=0$. Since $k$ is admissible,
$0\notin\{r_1,\dots,r_k\}$, so $n_id_i\ne0$ for every $1\le i\le k$ and
$E_k(R_{\mathrm{ess}})\ne0$ implies $C_k\ne0$. By Theorem~\ref{ext:main},
$\eps^{S_k}\prod_{i=1}^k|\mu_i(e)|\to|C_k|>0$ while
$\|\bigwedge^{k-1}M_c\|=O(\eps^{-S_{k-1}})$ implies
$\prod_{i=1}^{k-1}|\mu_i(e)|\le C\eps^{-S_{k-1}}$ (with empty product $1$ when
$k=1$). Dividing the first estimate by the second yields
$|\mu_k(e)|\ge c_0\eps^{-(S_k-S_{k-1})}=c_0\eps^{-\kappa_k}$ for all $e$
sufficiently close to $1$, and symplectic reciprocity gives the reciprocal
bound on $|\mu_{2d+1-k}(e)|$; when $k\le N-2$, \eqref{ext:half-above-one} gives
$r_k>1$ and hence $\kappa_k>3/2$. The uniformity assertion follows directly
from the uniform clause of Theorem~\ref{ext:main} because the inner factors
$n_id_i$ are continuous and nonvanishing on the stated compact set. Note that
Theorem~\ref{ext:main} uses only the partial-degree hypotheses on the top $k$
directions and does not require $r_d>-1/8$, allowing unselected eigenvalues at
or below $-1/8$.

For~(2), choosing locally on $\mathcal S$ a real-analytic mass-orthonormal
$J$-adapted frame on $W$ represents $J$ by its fixed canonical matrix and
$R_{\mathrm{ess}}$ as a real-analytic map into $\mathcal U_k$. By
Proposition~\ref{ext:generic}(1), the pullback $E_k\circ R_{\mathrm{ess}}$ is a
well-defined real-analytic function on $\mathcal S$ independent of the local
frame. Since $\mathcal S$ is connected and $E_k\circ R_{\mathrm{ess}}$ does not
vanish identically, its zero locus is a proper closed real-analytic subset of
$\mathcal S$ of empty interior and Lebesgue measure zero (in local coordinates),
and part~(1) yields the stated escape (and complete hyperbolicity when $k=d$)
throughout its open dense complement.

For~(3), consider the collision Friedrichs form
$\mathfrak l_{R_{\mathrm{ess}}}[u]=\int_0^{2\pi}(|u'|^2-2\Re(u^*Ju')+u^*R_{\mathrm{ess}}u/q_{\mathrm c})\,\dd t$
on $H_0^1((0,2\pi);\C^d)$ with $q_{\mathrm c}(t)=1-\cos t$. For $u\in H_0^1((0,2\pi);\C^d)$,
put $z=e^{Jt}u\in H_0^1((0,2\pi);\C^d)$, so
$|z'|^2=|u'|^2-2\Re(u^*Ju')+|u|^2$ because $J^*=-J$ and $J^*J=I_d$. Since
$|z(t)|^2\le t\int_0^t|z'|^2\,\dd s=o(t)$ as $t\downarrow0$ (and analogously as
$t\uparrow2\pi$) while $q_{\mathrm c}'/q_{\mathrm c}=O(t^{-1})$, the boundary terms vanish when
integrating $q_{\mathrm c}q_{\mathrm c}'(|z/q_{\mathrm c}|^2)'$ by parts, and Hardy's inequality ensures
integrability of every term; using $q_{\mathrm c}''=1-q_{\mathrm c}$ yields
\[
 \mathfrak l_{R_{\mathrm{ess}}}[u]
 =\int_0^{2\pi}q_{\mathrm c}^2\left|\left(\frac{z}{q_{\mathrm c}}\right)'\right|^2\dd t
  +\int_0^{2\pi}\frac{u^*(R_{\mathrm{ess}}-I)u}{q_{\mathrm c}}\,\dd t.
\]
If $R_{\mathrm{ess}}\succeq I$, then $\mathfrak l_{R_{\mathrm{ess}}}[u]\ge0$,
and equality forces $z=q_{\mathrm c}v_0$ for a constant $v_0\in\C^d$ with
$(R_{\mathrm{ess}}-I)e^{-Jt}v_0=0$ on $(0,2\pi)$ (first almost everywhere and
then by continuity). Writing $e^{-Jt}=\cos t\,I-\sin t\,J$ gives
$v_0,Jv_0\in\ker(R_{\mathrm{ess}}-I)$; if $v_0\ne0$, taking a nonzero real or
imaginary part $v\in W$ yields real essential vectors $v,Jv\in\ker(R_{\mathrm{ess}}-I)$,
contradicting the strict Pacella--Moeckel inequality \eqref{ext:rot-avg}. For
$0\le e<1$, replacing $q_{\mathrm c}$ by $q_e(t)=1-e\cos t>0$ (which still satisfies
$q_e''=1-q_e$ and $q_e'(0)=q_e'(2\pi)=0$) and evaluating the same identity on
any nontrivial Floquet eigenfunction $u$ with unit-modulus multiplier
$e^{i\theta}$ (so $z(2\pi)=e^{2\pi J}e^{i\theta}z(0)=e^{i\theta}z(0)$,
canceling all boundary terms) produces the identical contradiction, proving complete hyperbolicity for every
$0\le e<1$ when $R_{\mathrm{ess}}\succeq I$ (extending
\cite[Theorem~1.4]{HuOu2016} from $R_{\mathrm{ess}}\succ I$ to the equality
boundary $R_{\mathrm{ess}}\succeq I$).

If instead $R_{\mathrm{ess}}\succeq R_0:=\bigoplus_{j=1}^{N-2}\diag(a_j,b_j)$
with $(a_j,b_j)\in\Omega_+:=\{(a,b)\in(0,\infty)^2:\sqrt{1/4+2a}+\sqrt{1/4+2b}>3\}$
(strict concavity of $x\mapsto\sqrt{1/4+2x}$ on $[0,\infty)$ places every
positive pair with $a_j+b_j\ge3$ in $\Omega_+$), then
$\mathfrak l_{R_{\mathrm{ess}}}\ge\bigoplus_{j=1}^{N-2}\mathfrak l_{\diag(a_j,b_j)}$.
Fix $(a,b)\in\Omega_+$ and set $R_s=s\diag(a,b)$ for $s\in[1,S]$ with
$S\min(a,b)\ge3$. Every $R_s$ lies in $\Omega_+$: when $a\ne b$,
Proposition~\ref{prop:outer} gives $E_2(R_s)\ne0$ (since $k_{sa}+k_{sb}>3$),
whereas if $a=b$, then $sa>1$ and Proposition~\ref{prop:diagonal} gives
$C_2(R_s)=C(k_{sa})^2\ne0$ directly; in either case
Corollary~\ref{ext:friedrichs} excludes a zero eigenvalue of the Friedrichs
operator $\mathcal L_{R_s}$. By
Hardy's inequality ($1/q_{\mathrm c}\le C\,\operatorname{dist}(t,\{0,2\pi\})^{-2}$),
every $\mathfrak l_{R_s}$ is closed on the common form domain
$H_0^1((0,2\pi);\C^2)$ with compact resolvent (since $H_0^1\hookrightarrow L^2$);
furthermore, $\mathfrak l_{R_s}$ depends affinely on $s$ as a bounded quadratic
form on $H_0^1$ with uniformly equivalent shifted form norms across $[1,S]$, so
the lowest eigenvalue of $\mathcal L_{R_s}$ varies continuously in $s$ by the
min--max principle. At $s=S$, the gauged form satisfies
\[
 \mathfrak l_{R_S}[u]
 =\int_0^{2\pi}\left(|z'|^2-|z|^2+\frac{u^*R_Su}{q_{\mathrm c}}\right)\dd t
 \ge\int_0^{2\pi}\left(|z'|^2+\Bigl(\frac{3}{q_{\mathrm c}}-1\Bigr)|z|^2\right)\dd t
 \ge\frac12\|z\|_{L^2}^2,
\]
since $q_{\mathrm c}\le2$. Thus the lowest eigenvalue is strictly positive at $s=S$ and
cannot cross zero along $[1,S]$, so $\mathfrak l_{\diag(a,b)}$ is strictly
positive on $H_0^1((0,2\pi);\C^2)$, and form comparison gives strict positivity
of $\mathfrak l_{R_{\mathrm{ess}}}$. In either alternative $R_{\mathrm{ess}}\succ0$
(so $r_d>-1/8$ and $\det R_{\mathrm{ess}}>0$) and the Friedrichs kernel is
trivial, whence Corollary~\ref{ext:friedrichs} yields $E_d(R_{\mathrm{ess}})\ne0$,
$C_d\ne0$, and complete hyperbolicity near collision.
\end{proof}

\begin{corollary}[Generic complete hyperbolicity near collision on the strictly convex four-body component]
\label{ext:square-convex}
Normalize positive-mass collision-free planar four-body central configurations
modulo similarities by fixing total mass $\sum_{j=0}^3m_j=1$, center of mass at
the origin, and $q_1-q_0=(1,0)$, and let $\mathcal C_{\mathrm{sq}}$ be the
connected component of the nondegenerate manifold $\{\det R_{\mathrm{ess}}\ne0\}$
containing the equal-mass square. Then every configuration in
$\mathcal C_{\mathrm{sq}}$ is strictly convex with $R_{\mathrm{ess}}\succ0$,
and outside a proper closed real-analytic subset of measure zero in
$\mathcal C_{\mathrm{sq}}$, every configuration generates a completely
hyperbolic elliptic relative equilibrium near collision, with all four
multiplier pairs escaping ($|\mu_4(e)|\ge c_0(1-e)^{-\kappa_4}$ and
$\prod_{j=1}^4|\mu_j(e)|\sim|C_4|(1-e)^{-S_4}$).
\end{corollary}

\begin{proof}
Identify $\R^2\cong\C$ and take unit masses at the square vertices $q_j=i^j$
($j=0,1,2,3$), so $I=4$, $U=1+2\sqrt2$, and $\lambda_c=U/I=(1+2\sqrt2)/4$. The
four vectors $e_1,e_2,e_3,e_4\in\C^4$ defined by
\[
 (e_1)_j=\tfrac12(-1)^j,\quad e_2=ie_1,\qquad
 (e_3)_j=\tfrac12\bar q_j,\quad e_4=ie_3
\]
form a mass-orthonormal $J$-adapted basis of the essential shape space
$W=\{v\in\C^4:\sum_j v_j=0,\,\sum_j\bar q_j v_j=0\}$. The orthogonal symmetry
$(Tv)_j=-iv_{j+1\bmod 4}$ commutes with both $R_{\mathrm{ess}}$ and $J$, acting
as $J$ on $W_1=\operatorname{span}\{e_1,e_2\}$ and as $-I$ on
$W_2=\operatorname{span}\{e_3,e_4\}$, while the reflection
$(Sv)_j=\overline{v_{-j\bmod 4}}$ commutes with $R_{\mathrm{ess}}$,
anticommutes with $J$, and satisfies $Se_3=e_3$, $Se_4=-e_4$. Thus
$R_{\mathrm{ess}}$ is diagonal in the $J$-adapted basis $(e_1,e_2,e_3,e_4)$.
Evaluating the pairwise Hessian sum
$\langle(R_{\mathrm{ess}}-I)v,v\rangle=\lambda_c^{-1}\sum_{j<k}|q_j-q_k|^{-3}(3((v_j-v_k)\cdot n_{jk})^2-|v_j-v_k|^2)$,
where $n_{jk}=(q_j-q_k)/|q_j-q_k|$,
directly on $e_1,e_2,e_3,e_4$ yields the two $J$-adapted block eigenvalues
\[
 \left(\frac{1+4\sqrt2}{1+2\sqrt2},\,\frac{1+4\sqrt2}{1+2\sqrt2}\right)
 \quad\text{on }W_1,\qquad
 \left(\frac{3}{1+2\sqrt2},\,\frac{6\sqrt2}{1+2\sqrt2}\right)
 \quad\text{on }W_2.
\]
All four eigenvalues are strictly positive, with block sums
$2(1+4\sqrt2)/(1+2\sqrt2)>3$ on $W_1$ and $(3+6\sqrt2)/(1+2\sqrt2)=3$ on $W_2$.
Hence Corollary~\ref{ext:nbody}(3) applies at the equal-mass square (whose
hyperbolicity for all $0\le e<1$ was proved in \cite{HuOu2013}) and gives
$E_4(R_{\mathrm{ess}})\ne0$, yielding the quantitative escape rates and full
product asymptotic at the square.

On the normalized $4$-dimensional slice $S_m=\{q\in(\R^2)^4:\sum m_jq_j=0,\,q_1-q_0=(1,0)\}$
for $m$ in the positive mass simplex $\Delta_3^\circ$, the central
configuration map $F(q,m)=\nabla_m U(q)+(U(q)/I(q,m))q$ takes values in
$W(q,m)$, and by dilation and rotation equivariance its derivative at a
solution satisfies $D_qF(q_0,m_0)v=\lambda_c R_{\mathrm{ess}}v_W$, where
$v\mapsto v_W$ is the linear isomorphism projecting $T_{q_0}S_{m_0}$ onto
$W(q_0,m_0)$ along $\operatorname{span}\{q_0,J_0q_0\}$ (which meets
$T_{q_0}S_{m_0}$ trivially because $q_{0,1}-q_{0,0}=(1,0)\ne0$). By the
real-analytic implicit function theorem, the nondegenerate locus
$\{\det R_{\mathrm{ess}}\ne0\}$ is a three-dimensional real-analytic manifold
over $\Delta_3^\circ$ on which $(m,q,R_{\mathrm{ess}})$ depend
real-analytically. Because $\det R_{\mathrm{ess}}\ne0$ along the connected
component $\mathcal C_{\mathrm{sq}}$ and $R_{\mathrm{ess}}\succ0$ at the square,
inertia invariance yields $R_{\mathrm{ess}}\succ0$ throughout
$\mathcal C_{\mathrm{sq}}$. Moreover, every configuration in
$\mathcal C_{\mathrm{sq}}$ remains strictly convex: passing continuously from a
strictly convex four-body configuration to a nonconvex one requires at least
three bodies to become collinear. No collision-free planar four-body central
configuration can have exactly three bodies collinear, because the normal
component of the central-configuration balance at those three bodies is supplied
solely by the fourth body and gives them equal normal acceleration, forcing
them to be equidistant from the fourth body, which is impossible on a line.
At any nondegenerate collinear four-body configuration on the normalized slice
$q_1-q_0=(1,0)$, reflection across the horizontal axis fixes the configuration
and preserves the masses, so local uniqueness in the implicit function theorem
forces all nearby nondegenerate solutions on the slice to remain fixed by
reflection and hence collinear; thus collinear configurations cannot connect to
noncollinear ones inside $\{\det R_{\mathrm{ess}}\ne0\}$. Since
$\mathcal C_{\mathrm{sq}}$ is connected and contains the strictly convex
square, every member of $\mathcal C_{\mathrm{sq}}$ is strictly convex. In
particular, $k=d=4$ is admissible everywhere on $\mathcal C_{\mathrm{sq}}$, and
Corollary~\ref{ext:nbody}(2) completes the proof. (On any mass-parametrized
global nondegenerate branch extending $\mathcal C_{\mathrm{sq}}$ over
$\Delta_3^\circ$, the exceptional set pulls back to a proper closed
real-analytic subset of measure zero in mass space.)
\end{proof}

\begin{remark}[Comparison with the Hu--Ou collision index and an open problem]
\label{ext:comparison}
We compare Theorem~\ref{ext:main}, Proposition~\ref{ext:generic}, and
Corollaries~\ref{ext:friedrichs}, \ref{ext:nbody}, and
\ref{ext:square-convex} with the collision-index theory of Hu and Ou
\cite{HuOu2016}. In \cite{HuOu2016}, the authors introduced the
singular collision orbit $l_+$ at $e=1$ and its orbit-based nondegeneracy
\cite[Definition~3.2]{HuOu2016}, proved divergence of the periodic Morse index
when the essential stiffness drops strictly below the collision threshold
$-1/8$, established a near-collision hyperbolicity criterion for nondegenerate
minimizing central configurations satisfying the collision-nondegeneracy
condition \cite[Theorem~1.3]{HuOu2016}, and proved
all-eccentricity hyperbolicity for strong minima corresponding to
$R_{\mathrm{ess}}\succ I$ \cite[Theorem~1.4]{HuOu2016} (following their
all-eccentricity hyperbolicity result for the equal-mass square in
\cite{HuOu2013}). Above the threshold $-1/8$ (with $\det R_{\mathrm{ess}}\ne0$),
Corollary~\ref{ext:friedrichs} proves that triviality of the singular
Friedrichs kernel is equivalent to nonvanishing of the full-degree asymptotic
coefficient $C_d$, yielding complete hyperbolicity without requiring
$R_{\mathrm{ess}}\succ0$ together with the explicit lower escape bound
$|\mu_d(e)|\ge c_0(1-e)^{-\kappa_d}$, the full product asymptotic
$\prod_{j=1}^d|\mu_j(e)|\sim|C_d|(1-e)^{-S_d}$, and uniformity on compact
families; in particular, Corollary~\ref{ext:nbody}(3) extends
\cite[Theorem~1.4]{HuOu2016} to the equality boundary
$R_{\mathrm{ess}}\succeq I$, while Corollary~\ref{ext:square-convex}
supplements \cite{HuOu2013} with quantitative near-collision escape rates,
full product asymptotics, and generic complete hyperbolicity on the
nondegenerate strictly convex component $\mathcal C_{\mathrm{sq}}$. At or below the threshold $-1/8$ (strictly
below which the periodic Morse index diverges and complete hyperbolicity can
fail along oscillatory windows, as in the mixed sector of
Theorem~\ref{thm:generic}), Corollary~\ref{ext:nbody} operates on any
admissible upper group under $E_k(R_{\mathrm{ess}})\ne0$, requiring neither
$\det R_{\mathrm{ess}}\ne0$ nor any lower bound on the unselected eigenvalues
$r_{k+1},\dots,r_d$, and supplying explicit lower power-law escape rates
uniformly on compact sets.

For $N=3$, the nonvanishing criterion of Corollary~\ref{ext:nbody}(1) is
verified across both physical families by Section~\ref{subsec:zero-geometry}:
among Lagrange points with $r_1>r_2$, $E_1$ vanishes only at the isolated
parameter $\beta=6$ (where $E_2\ne0$), and at the equal-stiffness endpoint
$\beta=9$ (where $r_1=r_2$ is not separated for $k=1$) the full-degree
pairing $E_2$ remains nonzero. On
the strictly concave four-body kite family, \cite[Section~6]{HWconcave} uses
both first- and second-degree exterior pairing tests ($E_1$ and $E_2$) to
establish a uniform near-collision instability interval. For general $N\ge3$, it remains an
open problem whether the simultaneous vanishing locus
$\bigcap_k\{E_k(R_{\mathrm{ess}})=0\}$, taken over all admissible indices $k$,
is empty on the space of collision-free planar Newtonian central configurations
of positive masses, or whether every connected real-analytic
central-configuration stratum admits at least one point with some admissible
$E_k\ne0$.
\end{remark}

\subsection*{Declaration of generative AI and AI-assisted technologies in the manuscript preparation process}
During the preparation of this work, the authors used generative AI tools to
assist with language editing, symbolic algebra, and figure preparation. After
using these tools, the authors reviewed and edited the manuscript as needed and
take full responsibility for the content of the publication.


{\small\medskip\noindent
Xijun Hu and Li Wu\\
School of Mathematics, Shandong University, Jinan 250100, P. R. China\\
\href{mailto:xjhu@sdu.edu.cn}{\texttt{xjhu@sdu.edu.cn}}\quad
\href{mailto:vvvli@sdu.edu.cn}{\texttt{vvvli@sdu.edu.cn}}\par}

\begin{thebibliography}{99}
\bibitem{Bennett1965}
A.~Bennett,
Characteristic exponents of the five equilibrium solutions in the elliptically
restricted problem,
\emph{Icarus} \textbf{4} (1965), 177--187.
\href{https://doi.org/10.1016/0019-1035(65)90060-6}{doi:10.1016/\allowbreak 0019-1035(65)90060-6}.

\bibitem{BKV2020}
B.~Boldizs\'ar, T.~Kov\'acs and J.~Vany\'o,
A new perturbative solution to the motion around triangular Lagrangian
points in the elliptic restricted three-body problem,
\emph{Celestial Mechanics and Dynamical Astronomy} \textbf{133} (2021), article 23.
\href{https://doi.org/10.1007/s10569-021-10018-8}{doi:10.1007/\allowbreak s10569-021-10018-8}.

\bibitem{Danby1964}
J.~M.~A. Danby,
Stability of the triangular points in the elliptic restricted problem of three
bodies,
\emph{The Astronomical Journal} \textbf{69} (1964), 165--172.

\bibitem{DLMF}
\emph{NIST Digital Library of Mathematical Functions},
National Institute of Standards and Technology,
Sections~5.5, 15.4, 15.6, and~15.8,
\url{https://dlmf.nist.gov/}.

\bibitem{Gascheau1843}
G.~Gascheau,
Examen d'une classe d'\'equations diff\'erentielles et application \`a un cas
particulier du probl\`eme des trois corps,
\emph{Comptes Rendus Hebdomadaires des S\'eances de l'Acad\'emie des Sciences}
\textbf{16} (1843), 393--394.

\bibitem{HLS2014}
X.~Hu, Y.~Long and S.~Sun,
Linear stability of elliptic Lagrangian solutions of the planar
three-body problem via index theory,
\emph{Archive for Rational Mechanics and Analysis} \textbf{213} (2014), 993--1045.
\href{https://doi.org/10.1007/s00205-014-0749-6}{doi:10.1007/\allowbreak s00205-014-0749-6}.

\bibitem{HuOu2013}
X.~Hu and Y.~Ou,
An estimation for the hyperbolic region of elliptic Lagrangian solutions in the
planar three-body problem,
\emph{Regular and Chaotic Dynamics} \textbf{18} (2013), 732--741.
\href{https://doi.org/10.1134/S1560354713060129}{doi:10.1134/\allowbreak S1560354713060129}.

\bibitem{HuOu2016}
X.~Hu and Y.~Ou,
Collision index and stability of elliptic relative equilibria in planar
\(n\)-body problem,
\emph{Communications in Mathematical Physics} \textbf{348} (2016), 803--845.
\href{https://doi.org/10.1007/s00220-016-2695-7}{doi:10.1007/\allowbreak s00220-016-2695-7}.

\bibitem{HS2010}
X.~Hu and S.~Sun,
Morse index and stability of elliptic Lagrangian solutions in the planar
three-body problem,
\emph{Advances in Mathematics} \textbf{223} (2010), 98--119.
\href{https://doi.org/10.1016/j.aim.2009.07.017}{doi:10.1016/\allowbreak j.aim.2009.07.017}.

\bibitem{HWmultiplicity}
X.~Hu and L.~Wu,
Floquet multiplicities and Krein signatures of elliptic relative equilibria,
\href{https://arxiv.org/abs/2611.40162}{arXiv:2611.40162} (2026).

\bibitem{HWcurves}
X.~Hu and L.~Wu,
The linear stability diagram of the elliptic Lagrange triangle,
\href{https://arxiv.org/abs/2611.40170}{arXiv:2611.40170} (2026).

\bibitem{HWconcave}
X.~Hu and L.~Wu,
\emph{Circular spectral instability and elliptic instability regimes for strictly concave four-body relative equilibria},
arXiv preprint (2026).

\bibitem{HWmaxwell}
X.~Hu and L.~Wu,
\emph{Mass thresholds and near-circular stability windows for elliptic Maxwell rings},
arXiv preprint (2026).

\bibitem{HWZ2026}
X.~Hu, L.~Wu and A.~Zhu,
Strict separation of antiperiodic degeneracy curves for elliptic Euler
and Lagrangian solutions,
\href{https://arxiv.org/abs/2611.01719v1}{arXiv:2611.01719v1} (2026).

\bibitem{IY2008}
Y.~Ilyashenko and S.~Yakovenko,
\emph{Lectures on Analytic Differential Equations},
Graduate Studies in Mathematics \textbf{86}, American Mathematical
Society, Providence, RI, 2008. ISBN 978-0-8218-3667-5.

\bibitem{Long2002}
Y.~Long,
\emph{Index Theory for Symplectic Paths with Applications},
Progress in Mathematics \textbf{207}, Birkh\"auser, Basel, 2002.

\bibitem{MS2008}
R.~Mart\'inez and A.~Sam\`a,
Asymptotic behaviour of the stability parameter for a family of
singular-limit Hill's equation,
\emph{Journal of Differential Equations} \textbf{245} (2008), 3869--3897.
\href{https://doi.org/10.1016/j.jde.2008.04.003}{doi:10.1016/\allowbreak j.jde.2008.04.003}.

\bibitem{MSSdiagram}
R.~Mart\'inez, A.~Sam\`a and C.~Sim\'o,
Stability diagram for 4D linear periodic systems with applications to homographic solutions,
\emph{Journal of Differential Equations} \textbf{226} (2006), 619--651.
\href{https://doi.org/10.1016/j.jde.2006.01.014}{doi:10.1016/\allowbreak j.jde.2006.01.014}.

\bibitem{MSS2006}
R.~Mart\'inez, A.~Sam\`a and C.~Sim\'o,
Analysis of the stability of a family of singular-limit linear periodic
systems in \(\R^4\). Applications,
\emph{Journal of Differential Equations} \textbf{226} (2006), 652--686.
\href{https://doi.org/10.1016/j.jde.2005.09.012}{doi:10.1016/\allowbreak j.jde.2005.09.012}.

\bibitem{MeyerSchmidt}
K.~R. Meyer and D.~S. Schmidt,
Elliptic relative equilibria in the $N$-body problem,
\emph{Journal of Differential Equations} \textbf{214} (2005), 256--298.
\href{https://doi.org/10.1016/j.jde.2004.09.006}{doi:10.1016/\allowbreak j.jde.2004.09.006}.

\bibitem{Moe90}
R.~Moeckel,
On central configurations,
\emph{Mathematische Zeitschrift} \textbf{205} (1990), 499--517.
\href{https://doi.org/10.1007/BF02571259}{doi:10.1007/\allowbreak BF02571259}.

\bibitem{Pac87}
F.~Pacella,
Central configurations of the $N$-body problem via equivariant Morse theory,
\emph{Archive for Rational Mechanics and Analysis} \textbf{97} (1987), 59--74.
\href{https://doi.org/10.1007/BF00279846}{doi:10.1007/\allowbreak BF00279846}.

\bibitem{Rob2002}
G.~E. Roberts,
Linear stability of the elliptic Lagrangian triangle solutions in the
three-body problem,
\emph{Journal of Differential Equations} \textbf{182} (2002), 191--218.
\href{https://doi.org/10.1006/jdeq.2001.4089}{doi:10.1006/\allowbreak jdeq.2001.4089}.

\bibitem{Routh1875}
E.~J. Routh,
On Laplace's three particles, with a supplement on the stability of steady
motion,
\emph{Proceedings of the London Mathematical Society} \textbf{s1-6} (1875), 86--97.
\href{https://doi.org/10.1112/plms/s1-6.1.86}{doi:10.1112/\allowbreak plms/s1-6.1.86}.

\bibitem{Tschauner1971}
J.~Tschauner,
Die Bewegung in der N\"ahe der Dreieckspunkte des elliptischen
eingeschr\"ankten Dreik\"orperproblems,
\emph{Celestial Mechanics} \textbf{3} (1971), 189--196.
\href{https://doi.org/10.1007/BF01228032}{doi:10.1007/\allowbreak BF01228032}.

\bibitem{WZ}
J.~Wang and Q.~Zhou,
Precise analytic boundaries and positive symplectic paths in the stability diagrams of elliptic relative equilibria,
\href{https://arxiv.org/abs/2611.21172v1}{arXiv:2611.21172v1} (2026).

\bibitem{Wasow1965}
W.~Wasow,
\emph{Asymptotic Expansions for Ordinary Differential Equations},
Pure and Applied Mathematics \textbf{XIV}, Interscience Publishers, New York, 1965.

\bibitem{ZL2017}
Q.~Zhou and Y.~Long,
Maslov-type indices and linear stability of elliptic Euler solutions of the
three-body problem,
\emph{Archive for Rational Mechanics and Analysis} \textbf{226} (2017), 1249--1301.
\href{https://doi.org/10.1007/s00205-017-1154-8}{doi:10.1007/\allowbreak s00205-017-1154-8}.

\end{thebibliography}
\end{document}